\documentclass[11pt,reqno,a4paper]{amsart}
\usepackage[T1]{fontenc}
\usepackage{lmodern,amsmath,amscd,amssymb,amsthm}
\usepackage{tikz,newunicodechar}
\newunicodechar{‑}{\mbox{-}}
\usepackage[hmargin=27mm,vmargin=25mm]{geometry}
\usepackage[colorlinks=true,citecolor=blue,linkcolor=blue,urlcolor=black]{hyperref}

\newtheorem{theorem}{Theorem}[section]
\newtheorem{proposition}[theorem]{Proposition}
\newtheorem{lemma}[theorem]{Lemma}
\newtheorem{corollary}[theorem]{Corollary}
\newtheorem{conjecture}[theorem]{Conjecture}
\newtheorem{remark}[theorem]{Remark}
\numberwithin{equation}{section}
\allowdisplaybreaks[1]
\newcommand{\RP}{\mathbb{RP}}
\newcommand{\tw}{\mathbin{\widetilde\times}}
\newcommand{\Rm}{\mathrm{Rm}}
\title[Positive scalar curvature 3-manifolds]
{On the classification of 3-manifolds admitting positive scalar curvature}
\author{Jiangcheng You}
\address{School of Mathematical Sciences, University of Science and Technology of China, Hefei, China}
\email[Jiangcheng You]{yjcmp@mail.ustc.edu.cn}
\author{Heng Zhang}
\address{School of Mathematical Sciences, University of Science and Technology of China, Hefei, China}
\email[Heng Zhang]{hengz@mail.ustc.edu.cn}
\subjclass[2020]{Primary 53C21; Secondary 57K30, 53C27}
\keywords{Positive scalar curvature, open 3-manifolds, spherical decomposition, minimal disks, Dirac operators}
\date{November 19, 2026}
\hypersetup{pdftitle={On the classification of 3-manifolds admitting positive scalar curvature},
	pdfauthor={Jiangcheng You and Heng Zhang},
	pdfsubject={On the classification of 3-manifolds admitting positive scalar curvaturee},
	pdfkeywords={positive scalar curvature, open 3-manifolds, spherical decomposition, minimal disks, Dirac operators}}
\begin{document}
	\begin{abstract}
		We classify the connected open 3-manifolds admitting a complete
		metric of positive scalar curvature. In the orientable case these
		are the connected sums of spherical space forms, $S^2\times S^1$,
		$\mathbb{R}^3$ and $S^1\times\mathbb{R}^2$ along countable graphs,
		with locally finite attaching balls in each summand. The nonorientable
		case adds the twisted $S^2$-bundle over the circle, the total space of
		the nontrivial real plane bundle over the circle, and the complements of projective lines in
		a closed discrete family of fibers of $\RP^2\times J$,
		where $J=\mathbb{R}$ or $S^1$.  The additional manifolds for nonnegative scalar
		curvature are the closed flat 3-manifolds and the total spaces
		of real line bundles over the torus or the Klein bottle.
	\end{abstract}
	\maketitle
	
	\section{Introduction}\label{sec:intro}

	The Kneser--Milnor theorem decomposes a closed orientable 3-manifold
	as a finite connected sum of prime manifolds \cite{Milnor62}. By Perelman's geometrization
	theorem, cutting each irreducible summand along a finite, possibly
	empty family of incompressible tori gives geometric pieces
	\cite{BBBMP10}. Hamilton proved that a closed 3-manifold admitting
	a metric of nonnegative Ricci curvature is diffeomorphic to a quotient
	of $S^3$, $S^2\times\mathbb R$, or $\mathbb R^3$ by a group
	acting freely by isometries of the standard metric
	\cite[Theorem~1.2]{Ham86}. For complete open 3-manifolds of
	nonnegative Ricci curvature $\operatorname{Ric}_g\geq 0$, Liu proved that the manifold is
	diffeomorphic to $\mathbb R^3$ or its universal cover splits
	isometrically as $\Sigma^2\times\mathbb R$, where $\Sigma$ has
	nonnegative Gaussian curvature \cite[Theorem~2]{Liu13}. Replacing $\operatorname{Ric}_g\geq 0$ 
	by nonnegative scalar curvature condition $R_g\ge0$ leaves more room for topology at infinity. Infinite
	connected sums occur even with a uniform positive lower bound
	on $R_g$. If only $R_g>0$ is required, the open solid torus
	$S^1\times\mathbb R^2$ admits complete metrics as well.

	Yau posed the classification problem for complete 3-manifolds
	of positive scalar curvature in \cite[Problem~27]{Yau82}.
	In the closed orientable case, this problem has been completely
	resolved: a closed connected orientable 3-manifold $M$
	admits a metric of positive scalar curvature if and only if
	it has a decomposition
	\begin{equation}\label{eq:intro-classification}
		M \cong \mathop{\#}_{v\in V(G)} M_v,
		\qquad
		M_v \cong S^3/\Gamma_v
		\quad\text{or}\quad S^2\times S^1,
	\end{equation}
	with $G$ a finite connected graph.
	Here the connected sum is taken
	along $G$, and each $\Gamma_v$ is a finite group acting freely
	by orientation-preserving isometries on the round 3-sphere.
	Necessity follows from the obstruction results of Schoen--Yau
	and Gromov--Lawson together with Perelman's geometrization theorem,
	and sufficiency from the positive scalar curvature connected-sum
	construction \cite{SY79,SY82,GL80,GL83,BBBMP10}; see also
	\cite[Theorem~5]{Kotschick17}.
	
	For connected orientable open 3-manifolds, the existence of
	a complete metric of uniformly positive scalar curvature,
	$R_g\geq c>0$, is equivalent to admitting a decomposition
	\eqref{eq:intro-classification}, now allowing $G$ to be a
	countable locally finite connected graph.
	Bessi\`eres--Besson--Maillot \cite[Theorem~1.1]{BBM11}
	established the classification under the additional assumption
	of bounded geometry,
	\begin{equation}\label{eq:intro-BG}
		|\Rm_g|\leq\Lambda,\qquad
		\operatorname{inj}_g\geq\Lambda^{-1}
	\end{equation}
	for some $\Lambda>0$, in which case only finitely many
	diffeomorphism types are needed among the spherical summands.
	Gromov \cite[\S3.10.2]{Gro23} and Wang \cite{Wan25}
	later removed the bounded geometry assumption.
	
	The decomposition \eqref{eq:intro-classification} also follows
	from suitable quadratic lower bounds on scalar curvature.
	Let $(M,g)$ be a complete connected orientable 3-manifold
	with $R_g>0$ and for some $p\in M$ and $C>0$
	\[
	R_g(x)\geq \frac{C}{d_g(p,x)^2}
	\]
	outside a compact set.
	Balacheff, Gil Moreno de Mora Sard\`a and Sabourau
	\cite[Theorem~1.3]{BGS25} proved \eqref{eq:intro-classification} holds for $C>64\pi^2$.
	Chen \cite[Theorem~1.5]{Chen26} sharpened $C$ to
	$C>2/3$, that is, for 
	$0<C<2/3$, the open solid torus $S^1\times\mathbb R^2$
	admits a metric of positive scalar curvature but there is no decomposition
	\eqref{eq:intro-classification}.
	
	We now turn to positive scalar curvature without any prescribed
	quantitative lower bound at infinity. Two questions, due to Wang
	and Gromov respectively, provide basic models for this problem.

	\begin{conjecture}[Wang {\cite{Wan24a,Wan24b}}]\label{conj:wang}
		If $M$ is a contractible 3-manifold and admits a complete metric of nonnegative scalar curvature, then $M \cong \mathbb R^3$
	\end{conjecture}
	
	\begin{conjecture}[Gromov {\cite[\S3.10.2]{Gro23}}]\label{conj:gromov}
		If $M$ is an open handlebody of genus $\gamma$, and admits a complete metric of nonnegative scalar curvature, then $\gamma \leq 1$. 
	\end{conjecture}

	In the first case the fundamental group is trivial, and it is
	the topology at infinity that distinguishes $\mathbb R^3$. Wang proved
	Conjecture \ref{conj:wang} for contractible manifolds of genus $1$ \cite{Wan24a}
	and for those with trivial fundamental group at infinity \cite{Wan24b}.
	Chodosh--Lai--Xu
	\cite{CLX26} proved Conjectures \ref{conj:wang} and \ref{conj:gromov}, under the additional assumption of bounded geometry condition \eqref{eq:intro-BG}. Their method uses the maximal weak inverse mean curvature flow to
	control the topology of exhausting domains.
	
	Harmonic functions provide another approach. Yan--Zhu
	\cite{YanZ26} replaced condition \eqref{eq:intro-BG} by Ricci lower bound
	\begin{align*}
		\operatorname{Ric}_g\geq Kg,\qquad K\leq0,
	\end{align*}
	and, in the nonparabolic case, the condition that the minimal
	positive Green function $G(p,\cdot)$ vanish at infinity. Using $\mu$-bubbles, Lott established Conjecture \ref{conj:gromov} under
	a quantitative area growth assumption, allowing nonnegative scalar
	curvature only outside a compact set \cite{Lot26}.
	
	Recently, the authors \cite{YouZ26} proved
	Conjectures~\ref{conj:wang} and~\ref{conj:gromov} without additional hypothesis. Our proof combined level set estimates
	for Dirichlet Green functions with Hadamard's variational formula for
	their Robin constants. This leads us to further consider the complete classification of 3‑manifolds with nonnegative scalar curvature.
	
	An exhaustion by handlebodies raises a further question. Motivated by their work, Chodosh--Lai--Xu \cite[\S1.2]{CLX26} asked which open
	3-manifolds exhausted by solid tori admit complete metrics of
	nonnegative scalar curvature and bounded geometry. As a test case,
	they considered an increasing union $M=\bigcup_{i\ge1}\Omega_i$ of
	compact solid tori, where $\Omega_i$ is embedded in
	$\operatorname{int}\Omega_{i+1}$ as a closed tubular neighborhood of
	a curve obtained by tying a local trefoil knot into a core of
	$\Omega_{i+1}$; see \cite[Figure~2]{CLX26}. This construction is
	repeated at every stage, so none of the intervening regions
	$\Omega_{i+1}\setminus\operatorname{int}\Omega_i$ is diffeomorphic
	to $T^2\times[0,1]$. They asked whether this particular manifold
	admits such a metric. The corresponding question appears in Chodosh's ICM report
	\cite[Conjecture~10.9]{Cho26}:
	
	\begin{conjecture}[Chodosh--Lai--Xu]\label{conj:solid-tori}
		Let $M$ be a noncontractible open 3-manifold exhausted by compact
		solid tori. If $M$ admits a complete metric of nonnegative
		scalar curvature and satisfies the bounded geometry condition
		\eqref{eq:intro-BG}, then $M$ is diffeomorphic to
		$S^1\times\mathbb R^2$.
	\end{conjecture}

	This work began with Conjecture~\ref{conj:solid-tori}, which we
	prove without the bounded geometry condition. The method leads
	to a more general counterpart, Theorem \ref{thm:relative-layers}, for the regions between
	successive tori in an exhaustion by compact domains with a single
	torus boundary.

	\begin{theorem}\label{thm:relative-layers}
		Let $X$ be a connected orientable open 3-manifold. Suppose that the
		complement of the interiors of a locally finite family of pairwise
		disjoint closed balls in $X$ embeds as a closed domain in a complete
		oriented 3-manifold without boundary and with positive scalar
		curvature. Let $V_i\subset\operatorname{int}V_{i+1}$, $i\ge0$, be
		an exhaustion of $X$ by connected compact domains, each with a single
		torus as boundary. Assume that some compact set $K\subset V_0$ is
		contained in no connected compact domain in $X$ bounded by a single
		2-sphere. Then for each sufficient large $i$ there is a finite
		connected sum $Q_i$ of spherical space forms and copies of
		$S^2\times S^1$, with $Q_i=S^3$ allowed, such that
		\begin{align*}
			V_{i+1}\setminus\operatorname{int}V_i
			\cong (T^2\times[0,1])\mathbin{\#} Q_i .
		\end{align*}
	\end{theorem}

	The analysis of the ends and a locally finite decomposition along
	spheres reduce the orientable classification to
	Theorem~\ref{thm:relative-layers}. To state our orientable classification result, Theorem~\ref{thm:main}, we fix some definitions. We begin with a countable connected graph $G$, possibly finite,
	allowing loops and multiple edges. At each vertex $v$, we choose a
	connected 3-manifold $X_v$ and a locally finite family of pairwise
	disjoint smooth closed balls in $X_v$, one for each incident half-edge.
	Each edge is then realized by removing the interiors of its two assigned
	balls and joining their boundary spheres by $S^2\times[0,1]$. We say the result a
	\emph{connected sum along $G$}; see \cite[\S1]{Scott77} or
	\cite[\S2.1]{BBMM}.

	\begin{theorem}[Orientable classification]\label{thm:main}
		An orientable 3-manifold admits a complete metric of positive
		scalar curvature if and only if it is diffeomorphic to an oriented
		connected sum along a countable connected graph with vertex
		manifolds in the list
		\begin{equation}\label{eq:models}
			S^3/\Gamma,\qquad S^2\times S^1,\qquad
			\mathbb R^3,\qquad S^1\times\mathbb R^2 .
		\end{equation}
		Here $\Gamma$ is a finite group of isometries acting freely and
		preserving the orientation of the round 3-sphere. For closed
		manifolds the list reduces to finite connected sums of spherical
		space forms and copies of $S^2\times S^1$.
	\end{theorem}
	
	For the classification for
	nonorientable manifold, we write $S^2\tw S^1$ for the nontrivial $S^2$-bundle
	over $S^1$ and $V^-$ for the total space of the nontrivial real plane
	bundle over $S^1$. We fix a projective line
	$\ell\subset\RP^2$, and for Given $J=\mathbb R$ or $S^1$ and a closed
	discrete subset $D\subset J$, we put
	\begin{equation}\label{eq:projective}
		P(J,D)=(\RP^2\times J)\setminus
		\bigcup_{t\in D}(\ell\times\{t\}).
	\end{equation}
	The empty set is allowed, and $D$ is finite when $J=S^1$. Each
	deleted projective line has a
	nonorientable normal plane bundle and gives an end with Klein bottle
	cross-section.
	
	\begin{samepage}
		\begin{corollary}[Nonorientable classification]\label{cor:nonorientable}
			A nonorientable 3-manifold admits a complete metric of positive
			scalar curvature if and only if it is diffeomorphic to a connected sum
			along a countable connected graph, with either gluing sign on the
			spheres, whose vertex manifolds belong to \eqref{eq:models} or to
			\begin{align*}
				S^2\tw S^1,\qquad V^-,\qquad P(J,D).
			\end{align*}
			In the closed case the additional closed summands are $S^2\tw S^1$
			and $\RP^2\times S^1$.
		\end{corollary}
	\end{samepage}
	
	\begin{corollary}\label{cor:cover}
		A nonorientable 3-manifold admits a complete metric of positive
		scalar curvature if and only if its orientation double cover does.
	\end{corollary}
	
	Li and Zhang proved Corollary~\ref{cor:cover} for closed manifolds
	\cite[Theorem~5.1]{LiZhang}. In the open case, the 2-sided
	projective planes in the quotient can occur in infinite locally
	finite families. Corollary~\ref{cor:irreducible-open} identifies
	the irreducible open manifolds in both classifications. Here a 3-manifold
	is irreducible if every embedded 2-sphere bounds a ball.
	
	Kazdan's deformation theorem and the classification of complete flat
	3-manifolds give the following complete classification for the 3-manifold admits a complete metric of nonnegative scalar curvature.
	\par\nopagebreak[4]
	\begin{corollary}[Nonnegative scalar curvature]\label{cor:nonnegative}
		A 3-manifold admits a complete metric of nonnegative scalar
		curvature if and only if it admits a complete metric of positive scalar
		curvature, as classified in Theorem \ref{thm:main} and Corollary \ref{cor:nonorientable}, or is diffeomorphic to one of the
		following manifolds.
		\begin{enumerate}
			\item A closed flat 3-manifold.
			\item The total space of a real line bundle over $T^2$ or over a Klein bottle.
		\end{enumerate}
		In these two additional cases every complete metric of nonnegative
		scalar curvature is flat.
	\end{corollary}

	\subsection*{Outline of the proof}
	
	We describe the proof of Theorem \ref{thm:main}. By \cite[\S3.10.2(B)]{Gro23} in Gromov's lecture note, if a 3-manifold $M$ admits a complete metric
	with positive scalar curvature, then all finitely generated subgroups in $\pi_1(M)$ are virtually free. It follows that embedded 2-spheres span
	$H_2(M;\mathbb Q)$.
	To cut $M$ along spheres, however, we must choose them locally
	finitely which is one of the main difficulties in the proof. For open manifolds this is a genuine condition on the
	topology at infinity \cite{Scott77,Maillot07,Maillot08}.
	
	We first give a criterion for the existence of such a sphere
	system in Proposition~\ref{prop:local-spheres}. For a compact
	set $K\subset M$, let $B_K(\mathbb Q)\subset H_2(M;\mathbb Q)$
	be the subspace spanned by classes of spheres disjoint from $K$.
	It is enough to prove that $B_K(\mathbb Q)$ has finite codimension
	for every $K$. We choose a knot in a compact neighborhood of $K$
	and pass to a suitable cover of $M$. The exterior $E$ of one lift
	has freely indecomposable fundamental group $\Pi=\pi_1(E)$.
	Proposition~\ref{prop:one-drilled-cover} gives
	\[
	\dim_{\mathbb Q}\bigl(H_2(M;\mathbb Q)/B_K(\mathbb Q)\bigr)
	\leq \dim_{\mathbb Q}H_2(\Pi;\mathbb Q).
	\]
	Thus we need to prove that
	$\dim_{\mathbb Q}H_2(\Pi;\mathbb Q)<\infty$.
	
	We use harmonic potentials to study the ends of the knot exterior.
	On a domain with compact boundary, we prescribe one value at the
	boundary and another toward a chosen end. In our previous work
	\cite{YouZ26}, we use the variation of
	the Robin constant along an exhaustion to controll the Green levels. Here our main idea is also varying the constant
	values at the other ends in the Dirichlet minimization. Varying
	both the domain and the potential gives a separating sphere or,
	if there is no such sphere, a finite union $F$ of tori with
	$\int_F H^2\,dA$ arbitrarily small
	(see, Proposition~\ref{prop:end-separators}), where $H$ is the mean
	curvature. The boundary Dirac
	inequality of Lemma~\ref{lem:complete-boundary-index}, applied
	with flat twists, bounds the dimension of the span of end-frontier classes
	modulo sphere classes (Proposition~\ref{prop:end-frontier-bound}).
	Proposition~\ref{prop:multiple-tori} then shows that only finitely many
	torus unions in the nested sequences constructed in the proof of
	Proposition~\ref{prop:drilled-finite-type} are disconnected.
	
	To prove Theorem~\ref{thm:relative-layers}, we use least-area meridian
	disks and their limiting laminations to establish
	Proposition~\ref{prop:relative-meridians}: for all sufficiently large
	$i$, a meridian disk of $V_{i+1}$ meets $\partial V_i$ in exactly one
	circle. The portion of the disk outside $V_i$ is an annulus joining
	meridians of successive tori. A regular neighborhood of this annulus and the
	two tori has a third torus boundary. The remaining piece is a
	knot exterior. For any of these knots that does not bound a disk,
	a finite quotient separates the longitude from the subgroup
	generated by the meridian. Comparing the boundary indices across
	unions of consecutive regions (see, Subsection \ref{subsec:boundary-index-comparison}) shows that all but finitely many
	of these knots bound embedded disks. Thus, we obtain that for all sufficiently
	large $i$,
	\[
	V_{i+1}\setminus\operatorname{int}V_i
	\cong (T^2\times[0,1])\mathbin{\#}Q_i
	\]
	for closed 3-manifolds $Q_i$.
	
	Proposition~\ref{prop:drilled-boundary-piece} provides an irreducible
	capped component $Z$ containing $\partial E$,
	with $\pi_1(Z)\cong\Pi$ and finitely many ends.
	By the use of Theorem~\ref{thm:relative-layers} and irreducibility, we prove 
	that each end has a neighborhood diffeomorphic to
	$T^2\times[0,\infty)$, see Proposition~\ref{prop:drilled-finite-type}. Truncating these neighborhoods leaves a
	compact manifold homotopy equivalent to $Z$. The Hopf surjection
	$H_2(Z;\mathbb Q)\twoheadrightarrow H_2(\Pi;\mathbb Q)$ therefore
	gives $\dim_{\mathbb Q}H_2(\Pi;\mathbb Q)<\infty$, and we obtain
	the locally finite sphere system in $M$ as required.
	
	Cutting $M$ along the sphere system supplied by
	Proposition~\ref{prop:local-spheres}, whose classes span $H_2(M;\mathbb Q)$,
	and capping each resulting boundary sphere with a $3$-ball gives components
	$X$ with $H_2(X;\mathbb Q)=0$ by \eqref{eq:capping-homology}. Each noncompact component is one-end and can be exhausted by compact domains bounded by 
	sphere or torus. In the case of sphere exhaustion, it is $\mathbb R^3$ with
	spherical summands. In the case of torus exhaustion,
	Theorem~\ref{thm:relative-layers} gives
	$S^1\times\mathbb R^2$ with spherical summands. 
	
	\subsection*{Organization of the paper}
	
	Section~\ref{sec:general-spheres} gives the criterion for a locally
	finite sphere system and constructs the knot exterior used to verify
	it. Section~\ref{sec:end-harmonic} constructs the separating harmonic
	levels. Section~\ref{sec:dirac} proves the boundary index inequality
	and its applications to ends and incompressible tori.
	In Section~\ref{sec:meridian}, we prove Theorem~\ref{thm:relative-layers}
	and Conjecture~\ref{conj:solid-tori} without the bounded
	geometry assumption.
	Section~\ref{sec:complementary-ends} determines the ends of the knot
	exterior, identifies the capped components, and constructs complete
	metrics on connected sums. Section~\ref{sec:classification} proves
	the classification result.
	
	\section{Locally finite systems of spheres}\label{sec:general-spheres}
	Let $M$ be a connected orientable 3-manifold, possibly with
	boundary, $k$ be a field. We denote  the subspace
	of $H_2(M;k)$ spanned by the classes of embedded 2-spheres in
	$\operatorname{int}M$ by $S(M;k)$. For each compact set $K\subset M$, let
	$B_K(k)\subset S(M;k)$ be the subspace spanned by the classes of
	embedded 2-spheres in
	$\operatorname{int}M$ disjoint from $K$.
	
	\subsection{Spherical homology classes}
	
	We begin with the fact that the classifying map for the universal cover of \(M\) induces a surjection on second homology, and
	\begin{equation}\label{eq:hopf-spheres}
		S(M;k)=\ker\bigl(H_2(M;k)\longrightarrow H_2(\pi_1(M);k)\bigr).
	\end{equation}
	Indeed, the integral Hopf exact sequence \cite[Ch.~II, \S5]{Brown82}
	and the universal coefficient theorem identify the kernel over $k$
	with the span of the classes of maps from $S^2$, since the classifying
	map induces an isomorphism on integral $H_1$.To see that
	embedded spheres suffice,
	enclose the image of such a map in a compact connected submanifold
	$C$. In $\pi_2(C)$ the inverse image of $S(M;k)$ under the composite
	Hurewicz and inclusion maps is $\pi_1(C)$-invariant. If the given map
	lay outside this subgroup, \cite[Theorem~I.9 and Remark~I.10]{Jaco} would give an embedded
	sphere outside it, since $C$ is orientable. This contradicts the
	definition of $S(M;k)$.
	
	When $M$ is open and admits a complete metric of positive scalar
	curvature, \cite[\S3.10.2(B)]{Gro23} in Gromov's lecture note states that every finitely generated
	subgroup of $\pi_1(M)$ is virtually free.
	For every finitely generated subgroup $G\leq\pi_1(M)$, by transfer map we derives
	$H_2(G;\mathbb Q)\hookrightarrow H_2(F;\mathbb Q)=0$,
	where $F\leq G$ is free of finite index. Since group homology commutes with filtered direct limits \cite[Ch.~V, \S5, Exercise~3(a)]{Brown82}, we have $H_2(\pi_1(M);\mathbb Q)=0$, and \eqref{eq:hopf-spheres} implies $S(M;\mathbb Q)=H_2(M;\mathbb Q)$.
	
	We say a \emph {sphere system} means that a locally finite family of pairwise
	disjoint embedded 2-spheres in the interior of a manifold. We would use the
	following surgery on spheres. 
	
	\begin{lemma}\label{lem:sphere-surgery}
		Let $\mathcal A$ and $\mathcal B$ be two sphere systems in $M$. We can
		replace each $F\in\mathcal B$ by finitely many spheres so that all
		the resulting spheres, together with $\mathcal A$, form a sphere
		system. For any covering $p:\widehat M\to M$, choose an
		oriented component $\widehat F$ of $p^{-1}(F)$. Let
		$\widehat F_1,\ldots,\widehat F_r$ be the spheres obtained by lifting
		the surgeries on $F$ to $\widehat F$, with the orientations induced by
		$\widehat F$. Then
		\begin{align}\label{eq:homology_assertion}
			[\widehat F]=\sum_{j=1}^r[\widehat F_j]
			\qquad\text{in }H_2(\widehat M;\mathbb Z).
		\end{align}
	\end{lemma}
	
	\begin{proof}
		We first isotope $\mathcal B$ to make the two systems transverse.
		For each $A\in\mathcal A$, let $\Gamma_A$ be the finite family of
		intersection circles on $A$, and choose
		$x_A\in A\setminus\bigcup_{\gamma\in\Gamma_A}\gamma$.
		Each $\gamma\in\Gamma_A$ bounds a unique disk
		$D_\gamma\subset A\setminus\{x_A\}$, and these disks are nested or disjoint.
		
		We choose a locally finite family of pairwise disjoint compact bicollars
		$N_A=A\times[-1,1]$, with $A=A\times\{0\}$ and
		\begin{align*}
			N_A\cap\bigcup_{F\in\mathcal B}F
			=\bigcup_{\gamma\in\Gamma_A}\gamma\times[-1,1].
		\end{align*}
		For each $\gamma\in\Gamma_A$, choose $0<t_\gamma<1$ so that
		$t_\delta<t_\gamma$ whenever $D_\gamma\subsetneq D_\delta$.
		Starting with the innermost circles in $N_A$, remove
		$\gamma\times(-t_\gamma,t_\gamma)$ and cap the two boundary circles
		with $D_\gamma\times\{-t_\gamma\}$ and $D_\gamma\times\{t_\gamma\}$,
		as in \cite[proof of Theorem~1.1]{Hat3M}. For nested disks, the caps
		of the larger disk lie closer to $A$ on both sides. The caps are
		therefore disjoint, and rounding the corners gives pairwise disjoint
		spheres, all disjoint from $\mathcal A$.
		
		Each $F\in\mathcal B$ meets only finitely many $N_A$, with finitely many
		surgeries in each. Since each surgery splits one sphere into two, $F$
		gives rise to finitely many spheres. Each compact $K\subset M$ meets
		only finitely many members of $\mathcal B$ and finitely many $N_A$,
		each containing finitely many caps. Hence the resulting family is
		locally finite.
		
		For \eqref{eq:homology_assertion}, we fix a covering \(p:\widehat M\to M\) and an oriented lift \(\widehat F\) of \(F\in\mathcal B\). Suppose that surgery along a lift of \(\gamma\) splits a sphere \(\widehat S\) into \(\widehat S_1\) and \(\widehat S_2\); orient the latter two so that, away from the caps, their orientations agree with that of \(\widehat S\). Let \(\widehat T_\gamma\) denote the lift of the ball \(D_\gamma\times[-t_\gamma,t_\gamma]\) containing the lifted annulus. Since the unchanged parts of the spheres cancel, before rounding the corners we have, for a suitable orientation of \(\widehat T_\gamma\),
		\begin{align*}
			\partial\widehat T_\gamma=\widehat S_1+\widehat S_2-\widehat S
		\end{align*}
		as oriented chains. The initial isotopy and the rounding of corners preserve homology, hence, summing over the surgeries starting from
		$\widehat F$ gives $[\widehat F]=\sum_{j=1}^r[\widehat F_j]$ in
		$H_2(\widehat M;\mathbb Z)$.
	\end{proof}

	\begin{proposition}\label{prop:local-spheres}
		$S(M;k)$ is spanned by the classes of a sphere system if and only if
		$B_K(k)$ has finite codimension in $S(M;k)$ for every compact
		$K\subset M$. If $S(M;k)=H_2(M;k)$, these conditions are also
		equivalent to the existence of a sphere system such that every
		component $X$ obtained by cutting along it and capping the new
		boundary spheres satisfies $H_2(X;k)=0$.
	\end{proposition}
	
	\begin{proof}
		Suppose a sphere system spans $S(M;k)$. For a compact set $K$,
		let $F_1,\ldots,F_r$ be the spheres of this system that meet $K$.
		Then $[F_1],\ldots,[F_r]$ span $S(M;k)/B_K(k)$.
		
		Conversely, since $M$ has countable CW type, we may choose a
		sequence $h_1,h_2,\ldots$ spanning $S(M;k)$. To construct a locally
		finite sphere system, we fix a compact exhaustion
		$Q_1\subset Q_2\subset\cdots$ of $M$ and inductively choose compact sets
		$K_n$ and finite families $\mathcal F_n$ of disjoint spheres.
		The induction starts with $K_0=\varnothing$ and a choice of $K_1$
		satisfying $Q_1\subset\operatorname{int}_M K_1$.
		
		At step $n$, the sets $K_n$ and $K_{n+1}$ have already been chosen.
		Let $A_n=\langle[F]:F\in\mathcal F_j,\ j<n\rangle$.
		Our induction hypothesis is $S(M;k)=A_n+B_{K_n}(k)$, which holds
		for $n=0$.
		Since $B_{K_{n+1}}(k)$ has finite codimension, we can choose
		finitely many spheres disjoint from $K_n$ whose classes generate
		$B_{K_n}(k)/B_{K_{n+1}}(k)$. By the induction hypothesis, we can
		also express $h_{n+1}$ modulo $A_n$ as a finite linear combination
		of classes of spheres disjoint from $K_n$. We now apply
		Lemma~\ref{lem:sphere-surgery} successively in
		$\operatorname{int}M\setminus K_n$ to obtain a finite disjoint
		family $\mathcal F_n$ whose span contains all these classes.
		Then $h_{n+1}\in A_{n+1}$ and
		$S(M;k)=A_{n+1}+B_{K_{n+1}}(k)$.
		Choose $K_{n+2}$ so that its relative interior contains
		$K_{n+1}$, $Q_{n+2}$, and $\bigcup\mathcal F_n$.
		
		Note that each sphere in $\mathcal F_n$ lies in $
		\operatorname{int}_M K_{n+2}\setminus K_n
		$. Thus the union of $\mathcal F_n$ with even $n$ forms a sphere system, and it also holds for odd $n$. We now apply Lemma~\ref{lem:sphere-surgery} to even $n$ system and  odd $n$ system to obtain a sphere system spanning $S(M;k)$.
		
		For the last assertion, we remove disjoint, locally finite open
		bicollars of a sphere system $\mathcal S$, and denote the remaining
		components by $Y_v$. Let $X_v$ be obtained from $Y_v$ by capping all
		new boundary spheres with balls. Since $H_1(S^2;k)=0$, the
		Mayer--Vietoris sequence derives
		\[
		\bigoplus_v H_2(Y_v;k)\twoheadrightarrow H_2(M;k).
		\]
		The kernel is generated by $[F^+]-[F^-]$, where $F^\pm$ are the
		two boundary copies of $F\in\mathcal S$, both oriented consistently
		with $F$. Killing $[F]$ therefore kills both boundary classes,
		as does capping $F^+$ and $F^-$. Hence
		\begin{equation}\label{eq:capping-homology}
			H_2(M;k)\big/\langle[F]:F\in\mathcal S\rangle
			\cong\bigoplus_v H_2(X_v;k).
		\end{equation}
		Since singular chains have compact support and $\mathcal S$ is
		locally finite, the same argument applies to an infinite system.
		When $S(M;k)=H_2(M;k)$, \eqref{eq:capping-homology} proves the last
		assertion.
	\end{proof}
	
	\subsection{Covers of the cut components}
	
	\begin{lemma}\label{lem:cover-of-piece}
		Let $P$ be a component obtained by cutting $M$ along a sphere
		system $\mathcal S$, and let $\widehat P$ be obtained by capping
		the new boundary spheres of $P$ with balls.
		\begin{enumerate}
			\renewcommand{\labelenumi}{\textup{(\arabic{enumi})}}
			\renewcommand{\theenumi}{\arabic{enumi}}
			\item\label{item:cover-of-piece-structure}
			The inclusion $P\hookrightarrow M$ induces an injective map
			$\pi_1(P)\to\pi_1(M)$. The connected covering $\widetilde M\to M$
			corresponding to $\pi_1(P)$ contains a homeomorphic lift of $P$,
			which we identify with $P$. The inclusion
			$P\hookrightarrow\widetilde M$ induces an isomorphism
			$\pi_1(P)\cong\pi_1(\widetilde M)$, and the closure $C$
			of each component of $\widetilde M\setminus P$ meets $P$ in
			exactly one sphere.
			\item\label{item:cover-of-piece-map}
			There is a continuous map $r:\widetilde M\to\widehat P$ with
			$r|_P=\operatorname{id}_P$ that sends each $C$ into the
			capping ball $B_C$ attached along $C\cap P$.
		\end{enumerate}
	\end{lemma}
	
	\begin{proof}
		Cutting $M$ along $\mathcal S$ gives a graph of groups with
		trivial edge groups. Its Bass--Serre tree $T$ has a vertex $v$
		above $P$ with stabilizer $\pi_1(P)$
		\cite[Ch.~I, \S5]{Serre80}.
		If $g\in\pi_1(P)$ fixes a vertex $w\ne v$, then $g$ fixes the
		path from $v$ to $w$, hence an edge, so $g=1$.
		Since $\pi_1(P)$ fixes $v$, distance from $v$ is well defined on
		$\pi_1(P)\backslash T$. Each vertex other than $[v]$ has a unique
		edge towards $[v]$, so $\pi_1(P)\backslash T$ is a tree rooted
		at $[v]$.
		
		The vertex $[v]$ corresponds to the chosen lift of $P$.
		Each $C$ corresponds to a branch of $\pi_1(P)\backslash T$
		and meets $P$ in one sphere. We deduce that the pieces in $C$ are simply
		connected, because their vertex stabilizers in $\pi_1(P)$ are
		trivial. Notice that  pieces are joined along spheres over a branch
		of $\pi_1(P)\backslash T$. By van Kampen Theorem, we have $C$ is
		simply connected. The inclusion $P\hookrightarrow\widetilde M$
		therefore induces $\pi_1(P)\cong\pi_1(\widetilde M)$, which proves
		\textup{(\ref{item:cover-of-piece-structure})}.
		
		For \textup{(\ref{item:cover-of-piece-map})}, we extend identity map
		on $P$ across a collar of $C\cap P$ inside each $C$, using
		radial contraction into $B_C$ and
		send the rest of $C$ to center of $B_C$.
		Collars can be chosen locally finitely, so $r$ is continuous. This completes the proof.
	\end{proof}

	\begin{lemma}\label{lem:move-balls}
		Assume that $\mathcal D$ is a locally finite collection of pairwise disjoint smooth closed balls in $\operatorname{int} M$, and that $F\subset M$ is a closed set avoiding every ball in $\mathcal D$. Given any closed nowhere dense set $A\subset M$, one can find an ambient isotopy $(h_t)_{0\le t\le 1}$ of $M$ starting at the identity. This isotopy fixes $F$ pointwise and ensures $h_1(D)\cap A=\varnothing$ for all $D\in\mathcal D$. Equivalently, the inverse isotopy moves $A$ off all the original balls while fixing $F$ pointwise.
	\end{lemma}
	
	\begin{proof}
		For each $D\in\mathcal D$, associate an open neighborhood $U_D\subset M\setminus F$ of $D$ such that the resulting family $\{U_D\}_{D\in\mathcal D}$ is pairwise disjoint and locally finite. Since $A$ is closed and nowhere dense, there exists a small smooth closed ball $B_D\subset\operatorname{int}D\setminus A$. In ball coordinates on $D$, we shrink $D$ toward a point of $\operatorname{int}B_D$ until its image lies in $B_D$. By isotopy extension, this construction yields an ambient isotopy $h_t^D$ supported in $U_D$.
		
		Since the supports are disjoint and locally finite, the formula
		\begin{align*}
			h_t(x)=
			\begin{cases}
				h_t^D(x), & x\in U_D \text{ for some } D\in\mathcal D,\\
				x, & x\notin\bigcup_{D\in\mathcal D}U_D
			\end{cases}
		\end{align*}
		defines an ambient isotopy of $M$. We have $h_t|_F=\operatorname{id}_F$
		for all $t\in[0,1]$ and $h_1(D)\subset B_D\subset M\setminus A$ for
		every $D\in\mathcal D$.
	\end{proof}
	
	\subsection{A knot exterior in a covering space}\label{subsec:drill}
	
	\begin{proposition}\label{prop:one-drilled-cover}
		Let $M$ be a connected orientable open 3-manifold, and 
		$K\subset M$ be compact. Then there exist a connected covering
		map $\rho:N\to M$ and a smooth embedded solid torus $V\subset N$
		with the following properties. Setting
		$
		E=N\setminus\operatorname{int}V$ and
		$\Pi=\pi_1(E)
		$, we have
		\begin{enumerate}
			\renewcommand{\labelenumi}{\textup{(\arabic{enumi})}}
			\renewcommand{\theenumi}{\arabic{enumi}}
			\item\label{item:one-drilled-core}
			The core of $V$ is null-homotopic in $N$.
			
			\item\label{item:one-drilled-boundary}
			The boundary torus $\partial E=\partial V$ is incompressible
			in $E$.
			
			\item\label{item:one-drilled-group}
			The group $\Pi$ is freely indecomposable.
			
			\item\label{item:one-drilled-homology}
			For every field $k$,
			\[
			\dim_k\bigl(S(M;k)/B_K(k)\bigr)
			\leq \dim_k H_2(\Pi;k).
			\]
		\end{enumerate}
	\end{proposition}
	
	\begin{proof}
		\emph{Choice of the knot.}
		We enclose $K$ in the interior of a compact connected domain.
		If a boundary component has a compression disk outside
		the domain, we adjoin a regular neighborhood of that disk.
		Notice that each essential compression decreases the nonnegative integer
		$\sum_F\max\{2g(F)-1,0\}$ by one or two,
		where $F$ ranges over the boundary components. After finitely many
		compressions, by 
		\cite[Theorem~3.1]{Hat3M}, we obtain a compact domain $C$ whose positive-genus
		boundary components are $\pi_1$-injective in
		$M\setminus\operatorname{int}C$.
		We cap the boundary spheres of $C$ to obtain $\widehat C$,
		whose boundary has no spheres and no projective planes.
		Applying Myers's theorem \cite[Theorem~1.1]{Myers93} to a circle in a ball in $\widehat C$,
		we get a null-homotopic knot $c$ whose exterior in $\widehat C$
		is irreducible and boundary-irreducible.
		To place $c$ in $\operatorname{int}C$, we apply
		Lemma~\ref{lem:move-balls} to move the capping balls off $c$.
		The inverse isotopy moves $c$ into $\operatorname{int}C$, where
		we choose a tubular neighborhood $\nu c$.
		Since $\pi_1(C)\to\pi_1(\widehat C)$ is an isomorphism, $c$ is
		null-homotopic in $C$.
		
		Put $M_0=M\setminus\operatorname{int}\nu c$. The components of
		$\partial C$ are $\pi_1$-injective on both sides in $M_0$.
		The incompressibility of $\partial\nu c$ in
		$C\setminus\operatorname{int}\nu c$ and the $\pi_1$-injectivity of every
		component of $\partial C$ on both sides, together with
		\cite[Ch.~I, \S5.2, Theorem~11 and Corollary~3]{Serre80}
		for the decomposition of $M_0$ along $\partial C$, give
		\begin{align*}
			P=\pi_1(\partial\nu c)\ \hookrightarrow\
			\pi_1(C\setminus\operatorname{int}\nu c)\ \hookrightarrow\
			A=\pi_1(M_0).
		\end{align*}
		In particular $P\cong\mathbb Z^2$. We take the basepoint on
		$\partial\nu c$. For the inclusion $j:M_0\hookrightarrow M$
		and any field $k$, we claim that
		\begin{equation}\label{eq:one-drilled-spheres}
			j_*S(M_0;k)\subset B_K(k).
		\end{equation}
		Take a sphere in \(M_0\) transverse to \(\partial C\). Since \(\partial C\)
		is \(\pi_1\)-injective in \(M_0\), every intersection circle bounds a disk
		in \(\partial C\). Doing surgery on innermost disks of this type lets us
		write the class of the sphere as a sum of classes represented by spheres on
		the two sides of \(\partial C\). Any sphere lying in
		\(C\setminus\operatorname{int}\nu c\) bounds a ball in
		\(\widehat C\setminus\operatorname{int}\nu c\). If we remove the capping
		balls contained in that ball, the class of the sphere becomes a sum of
		spherical boundary classes of \(C\). The boundary spheres just obtained, as
		well as the spheres outside \(C\), avoid \(K\). This establishes
		\eqref{eq:one-drilled-spheres}.
		
		\emph{The effect of filling on homology.}
		Filling $\nu c$ induces a surjection $p:A\to G=\pi_1(M)$ whose
		kernel is normally generated by a meridian $\mu\in P$.
		Since $c$ is null-homotopic, we also have $p(P)=1$.
		In the commutative diagram
		\begin{align*}
			\begin{CD}
				H_2(M_0;k) @>{j_*}>> H_2(M;k)\\
				@V{h_0}VV @VV{h}V\\
				H_2(A;k) @>{p_*}>> H_2(G;k)
			\end{CD}
		\end{align*}
		the maps $h_0$ and $h$ are the Hopf surjections.
		The map $j_*$ is onto: the next map in the homology sequence
		of $(M,M_0)$,
		$H_2(M;k)\to H_2(M,M_0;k)\cong k$,
		is intersection with the null-homologous core $c$ and therefore
		vanishes. By \eqref{eq:hopf-spheres} and
		\eqref{eq:one-drilled-spheres}, we have
		$j_*(\ker h_0)\subset B_K(k)$.
		Thus lifting a class in $\ker p_*$ through $h_0$ and applying
		$j_*$ gives a well-defined class modulo $B_K(k)$.
		Since $j_*$ is onto, we obtain a surjection
		\begin{equation}\label{eq:knot-homology}
			\ker\bigl(H_2(A;k)\xrightarrow{p_*}H_2(G;k)\bigr)
			\longrightarrow S(M;k)/B_K(k).
		\end{equation}
		
		We write $A$ as an increasing union of finitely generated subgroups
		$L_n$ containing $P$. In the Bass--Serre tree of a Grushko
		decomposition of $L_n$, $P\cong\mathbb Z^2$ fixes a unique vertex.
		Indeed, the Kurosh subgroup theorem puts the noncyclic freely
		indecomposable group $P$ in a conjugate of one factor, and
		uniqueness follows because edge stabilizers are trivial
		\cite{Stallings65}, \cite[Ch.~I, \S5.5]{Serre80}.
		Let $I_n$ be the stabilizer of this vertex. Kurosh's theorem also
		places every freely indecomposable subgroup of $L_n$ containing
		$P$ in $I_n$. Thus $L_n=I_n*D_n$.
		Applying Kurosh's theorem to $I_n\subset L_{n+1}$ gives
		$I_n\subset I_{n+1}$.
		In any free splitting of $I=\bigcup_n I_n$, all the $I_n$ fix
		the unique vertex fixed by $P$. Hence $I$ fixes that vertex
		and is freely indecomposable.
		
		Write $\langle\!\langle\,\cdot\,\rangle\!\rangle_L$ for normal
		closure in $L$. Since $\mu\in I_n$, 
		$G_n=L_n/\langle\!\langle\mu\rangle\!\rangle_{L_n}$ is
		$(I_n/\langle\!\langle\mu\rangle\!\rangle_{I_n})*D_n$.
		The map $L_n\to G_n$ is the identity on $D_n$, so  direct
		sum formula for the second homology of a free product implies
		\begin{align*}
			\ker\bigl(H_2(L_n;k)\to H_2(G_n;k)\bigr)
			\subset \operatorname{im}\bigl(H_2(I_n;k)\to H_2(L_n;k)\bigr).
		\end{align*}
		Since group homology commutes with filtered direct limits and
		$G=\varinjlim G_n$, we derive
		\begin{equation}\label{eq:one-drilled-kernel}
			\ker p_*
			\subset \operatorname{im}\bigl(H_2(I;k)\to H_2(A;k)\bigr).
		\end{equation}
		
		\emph{Choice of the cover.}
		Our construction begins with the connected cover \(\rho:N\to M\) associated to \(R=p(I)\). We then define \(V\) as the lift of \(\nu c\) through a specific lift of the basepoint. Because \(c\) is null-homotopic, each lift of \(\nu c\) maps homeomorphically onto \(\nu c\), and its core is likewise null-homotopic. This observation establishes \textup{(\ref{item:one-drilled-core})}.
		
		The surjectivity of \(p\) guarantees that \(\rho^{-1}(M_0)\) is connected, with its fundamental group given by \(H=p^{-1}(R)\). Owing to the inclusion \(P\subset\ker p\), the set \(H\backslash A\) indexes the boundary tori of \(\rho^{-1}(M_0)\). To obtain \(E\), we fill all these boundary tori except \(\partial V\). If \(\partial V\) were also filled, the resulting space would be \(N\). Applying Van Kampen's theorem yields
		\begin{equation}\label{eq:one-meridian-group}
			\Pi=H/\langle\!\langle a\mu a^{-1}:a\in A\setminus H
			\rangle\!\rangle_H,\qquad
			\Pi/\langle\!\langle\mu\rangle\!\rangle_\Pi=R.
		\end{equation}
		
		We next show that $I\to\Pi$ and $H_2(I;k)\to H_2(\Pi;k)$
		are injective. Put $H_n=H\cap L_n$.
		In the Kurosh decomposition of $H_n$ arising from $L_n=I_n*D_n$,
		the double coset $H_nI_n$ gives the factor $I_n$, since
		$I_n\subset H_n$. For $a\in L_n\setminus H$, the double coset
		$H_naI_n$ is distinct from $H_nI_n$.
		The retraction of $H_n$ onto $I_n$ that kills all other factors
		and free generators therefore kills $a\mu a^{-1}$.
		Consequently, the map $I_n\to\Pi_n$ has a left inverse, where
		\begin{align*}
			\Pi_n=H_n/\langle\!\langle a\mu a^{-1}:a\in L_n\setminus H
			\rangle\!\rangle_{H_n}.
		\end{align*}
		The left inverse also gives injectivity on second homology.
		The maps $I_n\to\Pi_n$ commute with the transition maps.
		By \eqref{eq:one-meridian-group}, $\Pi=\varinjlim\Pi_n$.
		Filtered direct limits preserve injections and commute with
		group homology, so both $I\to\Pi$ and
		$H_2(I;k)\to H_2(\Pi;k)$ are injective.
		Under the identification $\pi_1(\partial E)\cong P$, the
		inclusion $\partial E\hookrightarrow E$ induces
		$P\hookrightarrow I\hookrightarrow\Pi$.
		This proves \textup{(\ref{item:one-drilled-boundary})}.
		
		Now we prove \textup{(\ref{item:one-drilled-group})}.
		Since $I$ is freely indecomposable, it lies in a conjugate
		of one factor, which we label $\Pi_1$. The projection
		$q:\Pi\to\Pi_2$ kills $I$ and hence $\mu$ and then \eqref{eq:one-meridian-group} implies that $q$ factors
		through $R$. The quotient map $\Pi\to R$ sends $I$ onto $R$,
		while $q$ maps $\Pi$ onto $\Pi_2$. We therefore derive
		$\Pi_2=q(\Pi)=q(I)=1$, which proves that $\Pi$ is freely
		indecomposable $\Pi=\Pi_1*\Pi_2$.
		
		For the homology estimate, \eqref{eq:knot-homology} implies
		a surjection $\ker(p_{*}) \to S(M;k)/B_K(k)$, and
		\eqref{eq:one-drilled-kernel} places $\ker(p_{*})$  in the image
		of $H_2(I;k)\to H_2(A;k)$. Thus we
		derive
		\[
		\dim_k\bigl(S(M;k)/B_K(k)\bigr)
		\leq \dim_k H_2(I;k)
		\leq \dim_k H_2(\Pi;k).
		\]
		Our choices of $\rho$ and $V$ do not depend on $k$, so we prove \textup{(\ref{item:one-drilled-homology})}.
		
		Finally, a complete Riemannian metric $g$ on $M$ pulls back
		to a complete metric $\rho^*g$ on $N$. The domain $E$ is
		closed in $N$ and has smooth boundary; the intrinsic length
		metric induced by $\rho^*g$ on $E$ is therefore complete.
	\end{proof}
	
	\section{Separating surfaces near an end}\label{sec:end-harmonic}
	
	Let $(D,g)$ be a connected orientable 3-manifold with nonempty smooth compact
	boundary $B$, complete for its intrinsic distance. Fix an end $e$ of
	$D$. We say that a closed embedded surface separates $B$ from $e$ if
	every path from $B$ to a sufficiently small neighborhood of $e$ meets
	the surface. We take $H=\operatorname{div}_S n$ on a surface $S$ with
	unit normal $n$ being the mean curvature, and $\Delta=\operatorname{div}\nabla$ being the Laplacian. In this section, our main goal is to prove Proposition \ref{prop:end-separators} by using Lemma \ref{lem:movable-boundary}.
	
	\begin{proposition}\label{prop:end-separators}
		Suppose that $R_g\geq0$, that $D$ is a closed codimension-zero
		submanifold of the interior of an orientable 3-manifold $Y$,
		and that $Y\setminus\operatorname{int}D$ is connected.
		\begin{enumerate}
			\item Suppose that every closed connected orientable surface
			embedded in $Y$ separates $Y$. Then either there exists an embedded
			sphere in $\operatorname{int}D$ separating $B$ from $e$, or, for
			every $\delta>0$, there exists an embedded torus
			$T\subset\operatorname{int}D$ such that $T$ separates $B$ from $e$
			and
			\[
			\int_T (R_g+|A|^2)\,dA<\delta.
			\]
			
			\item Suppose that every embedded sphere in $Y$ separates $Y$.
			Then either there exists an embedded sphere in $\operatorname{int}D$
			separating $B$ from $e$, or, for every $\delta>0$, there exists
			a finite disjoint union $T\subset\operatorname{int}D$ of embedded
			tori such that $T$ separates $B$ from $e$ and
			\[
			\int_T (R_g+|A|^2)\,dA<\delta.
			\]
		\end{enumerate}
		In both statements, $A$ denotes the second fundamental form of $T$.
	\end{proposition}
	
	\begin{remark}
		In either statement of Proposition~\ref{prop:end-separators}, the separating surface $S$ can be chosen so
		that $Y\setminus S$ has exactly two connected components, each
		having $S$ as its frontier in $Y$.
		And $T$ chosen above satisfies
		\[
		\int_T H^2\,dA<2\delta.
		\]
	\end{remark}
	
	For a one-ended complete orientable manifold with finite first Betti number, we proved the existence of connected separators of genus at most
	one under nonparabolicity and $R_g\geq0$
	\cite[Theorem~1.5]{YouZ26}. The proof idea in that work is varying the Robin constant
	of a Dirichlet Green function along an exhaustion. In this work, the end $e$
	must be distinguished from the other ends, and the curvature of the
	separating tori also need to be estimated. We prescribe the value of a
	potential at $B$ and near $e$, and minimize its Dirichlet energy over the
	constant values on other components. The choice of the
	outer boundary in Subsection \ref{sec:cotob} yields \eqref{eq:variational-Hf}, which controls the outer boundary
	contributions in the distributional level set formulas
	\eqref{eq:var-dw} and \eqref{eq:var-dp}.
	The level integrals of $|\nabla u|^2$ that we use have been studied for
	Green functions in \cite{MW23,CM25} and for capacitary potentials in
	\cite{Oro25a,Oro25b,ChenFu26}. 
	
	\subsection{Choice of the outer boundary}\label{sec:cotob}
	
	\begin{lemma}\label{lem:movable-boundary}
		For every compact $K\subset D$ and $0<\varepsilon\le1$, there exist a
		smooth compact submanifold $\Omega\subset D$ with
		$B\cup K\subset\operatorname{int}_D\Omega$ and a function
		$u\in H^1_{\mathrm{loc}}(D)\cap C^0(D)$ with the following properties.
		\begin{enumerate}
			\renewcommand{\labelenumi}{\textup{(\arabic{enumi})}}
			\item\label{item:movable-minimizer}
			The function $u$ minimizes $\mathcal D(v)=\int_D|\nabla v|^2\,dV$
			over $\mathcal A_\Omega$.
			\item\label{item:movable-regularity}
			$0\le u\le1$, $u|_\Omega\in C^\infty(\Omega)$, and
			$\Delta u=0$ in $\operatorname{int}\Omega$.
			\item\label{item:movable-boundary-estimates}
			On $\Sigma=\partial\Omega\setminus B$ there is a positive function
			$W\in C^\infty(\Sigma)$ such that
			\begin{equation}\label{eq:variational-Hf}
				\int_\Sigma W^2\,dA\le4\varepsilon,\qquad
				H|\partial_n u|\ge\frac{|\partial_n u|^3}{2W}-W^2
				\quad\text{on }\Sigma,
			\end{equation}
			where $n$ is the outward unit normal of $\Omega$.
		\end{enumerate}
		For a smooth compact $Q\subset D$ with $B\subset\operatorname{int}_D Q$,
		wo denote $C_e(Q)$ be the component of $D\setminus Q$ containing a neighborhood
		of $e$ and set
		\begin{align*}
			\mathcal A_Q=\{v\in H^1_{\mathrm{loc}}(D):\
			\operatorname{Tr}_Bv=1,\quad
			\nabla v=0\ \text{a.e. on }D\setminus Q,\quad
			v=0\ \text{on }C_e(Q)\}.
		\end{align*}
	\end{lemma}
	
	\begin{proof}
		Let $c_*=\inf_Q\inf_{v\in\mathcal A_Q}\mathcal D(v)$. By truncation and
		enlargement, we take a smooth compact $U$ with
		$B\cup K\subset\operatorname{int}_D U$ and $v_0\in\mathcal A_U$ with
		$0\le v_0\le1$ and $\mathcal D(v_0)\le c_*+\varepsilon$.
		Write $S=\partial U\setminus B$. Smoothing and cutting off
		$-\tfrac12\operatorname{dist}(\cdot,U)$ \cite[Theorem~1]{AFLR07} gives
		$k\in C^\infty(D)$ with $|\nabla k|\le1$, $k\to-\infty$ at infinity,
		and $k=L>1+\operatorname{area}(S)/\varepsilon$ near $U$.
		For $0<t<1$ put $W_t=(k-t)^{-1}$ on $\{k>t\}$ and $W_t=+\infty$
		elsewhere. Choose smooth $h\le0$ supported in a collar of $S$ where
		$k=L$, with $\|h\|_1\le\varepsilon$ and $W_tH_S+h<0$ on $S$ for all $t$.
		
		Given \(Q\) satisfying \(\{k\ge0\}\subset\operatorname{int}_D Q\), we consider the problem of minimizing
		\begin{equation}\label{eq:variation-functional}
			\mathcal F_t(E,v)=\int_{\operatorname{int}D}W_t\,dP(E)
			+\int_{E\setminus U}h\,dV+\mathcal D(v)
		\end{equation}
		among sets \(E\) of finite perimeter in \(\operatorname{int}D\) with
		\(U\subset E\subset\{k>t\}\) up to null sets, and \(v\in\mathcal A_Q\) satisfying \(0\le v\le1\) and \(\nabla v=0\) off \(E\) (cf.~\cite{ACKS01,TZ12}).
		
		The direct method from \cite[Ch.~3]{AFP00} is applicable here. Indeed, the strong \(L^2(Q)\) convergence of \(\chi_{E_j}\) and the weak \(H^1_{\mathrm{loc}}\) convergence of \(v_j\) are sufficient to preserve the gradient constraint. The minimal value \(m(t)\) is nondecreasing. Moreover, we have the bound \(c_*-\varepsilon\le m(t)\le c_*+2\varepsilon\), which follows from \(\mathcal D(v)\ge c_*\) and a comparison with the pair \((U,v_0)\). 
		
		By testing \(m(t-s)\) against a minimizer at time \(t\) and exploiting the identity \(\partial_tW_t=W_t^2\), one obtains the inequality \(\int W_t^2\,dP(E)\le m'(t)\) at every point where \(m'\) exists. Given that \(\int_0^1m'(t)\,dt\le3\varepsilon\), there exists a regular value \(t\) of \(k\) and a corresponding minimizer \((E,u)\) satisfying \(\int W^2\,dP(E)\le4\varepsilon\), where \(W=W_t\).
		
		Consider the complement \(F=D\setminus E\), and let \(\mathcal C\) denote the set of values attained by \(u\) on the finitely many components of \(\{k<t\}\). Because \(\nabla u\) vanishes on \(F\), the coarea formula yields the measure identity
		\begin{align*}
			P(F)=P(G_\lambda)+P(F\setminus G_\lambda)
		\end{align*}
		for almost every \(\lambda>0\), where \(G_\lambda=F\cap\{\operatorname{dist}(u,\mathcal C)>\lambda\}\) \cite[\S4, Proposition~3 and Remark~2]{ACMM01}. Adjoining \(G_\lambda\) to \(E\) while keeping \(u\) fixed implies \(P(G_\lambda)=0\), consequently, \(|G_\lambda|=0\). Another use of the coarea formula reveals that the level sets \(F_c=F\cap\{u=c\}\), for \(c\in\mathcal C\), partition \(F\) with additive perimeters. Comparing with \(E\cup(F_c\cap B_r(x))\) and invoking isoperimetric inequalities leads to the estimate \(v_c(r)^{2/3}\le C v_c'(r)\), with \(v_c(r)=|F_c\cap B_r(x)|\). This deduces the lower
		bound \(v_c(r)\ge c_0r^3\). The bound is uniform over small interior balls
		on which \(\sup W/\inf W\) stays bounded.
		
		Pick a component \(T\) of \(\{k=t\}\), and let \(F_c\) be chosen so that
		the \(\{k<t\}\) half-collar of \(T\) lies in \(F_c\). On the other side
		\(W\asymp\operatorname{dist}(\cdot,T)^{-1}\), and the \(W^2\) estimate
		therefore yields \(P(F_c;B_{2s}(y))=o(s^2)\), uniformly for \(y\in T\).
		Relative isoperimetry in turn gives
		\(|B_{2s}(y)\setminus F_c|=o(s^3)\). Any other exterior value near \(T\)
		is ruled out by the density bound at radius \(s/8\).
		
		Now we suppose that \(x\in\operatorname{supp}(\chi_E\,dV)\) approaches
		\(T\), and set \(s=\operatorname{dist}(x,T)\). After rescaling
		\(B_{s/4}(x)\) to \(B_1\), we define $v(r)=|E\cap B_r|$. Then \(v(1)=o(1)\). Also, we derive \(h=0\) near
		\(T\), while the coefficient of the Dirichlet term in \eqref{eq:variation-functional} becomes
		\(4/(sW(x))=O(1)\). We now compare \(u\) with
		\((E\setminus B_r,u-\eta^2(u-c))\), where \(\eta=1\) on \(B_r\),
		\(\eta=0\) outside \(B_R\), and \(|\nabla\eta|\le(R-r)^{-1}\).
		By Young's inequality, the resulting increase of the Dirichlet
		energy is at most
		\[
		4\int (u-c)^2|\nabla\eta|^2
		\le \frac{4v(R)}{(R-r)^2}.
		\]
		Combining minimality with the relative isoperimetric inequality, we get
		\begin{align}\label{eq:vr}
			v(r)^{2/3}
			\le C\left(v'(r)+\frac{v(R)}{(R-r)^2}\right)   
		\end{align}
		for a.e. \(r<R\le1\). Iterating \eqref{eq:vr} along the radii
		\(r_j=(1+2^{-j})/2\) deduces
		\[
		v(r_{j+1})\le C8^jv(r_j)^{3/2}.
		\]
		Since \(v(1)=o(1)\), this iteration forces \(v(1/2)=0\), which
		contradicts \(x\in\operatorname{supp}(\chi_E\,dV)\). Hence \(E\) is
		separated from \(\{k=t\}\).
		
		Let \(Z=\operatorname{supp}(\chi_F\,dV)\) and
		\(O=D\setminus Z\). By the lower density bound \(v_c(r)\ge c_0r^3\), the
		relative isoperimetric upper bounds and the regularity of the
		level sets, we know \(Z\) and \(F\) differ by a null set.
		Consequently, we get \(O=E\) up to a null set. Once \(E\) is fixed, by truncation, we could remove the
		constraint \(0\le v\le1\), and thus \(\Delta u=0\) in
		\(O\setminus B\). Comparison with the harmonic replacement \(z\), we deduce
		\[
		\int_{B_r}|\nabla(u-z)|^2\le Cr^2.
		\]
		Using Morrey's lemma, we derive
		\(u\) is continuous. Therefore \(u\) is locally constant
		on \(Z\), and its value there is a single constant \(c\in\mathcal C\). On smooth inner supports of \(O\), we know \(WH+\partial_nW+h\ge0\) by the
		outward comparison. In particular, contact with \(S\) is excluded, and the
		mean curvature of these supports is bounded below. Consider the double of
		\((Q,Z\cap Q)\), smoothed away from the frontier. White's estimates
		\cite[Theorems~7.1, 8.2 and 11.2(ii)]{White16} imply \(\Delta\rho\le C\)
		in the viscosity sense whenever \(\rho=\operatorname{dist}(\cdot,Z)>0\) is
		small. On a tube around \(Z\cap\{u=c\}\), the barrier
		\(A(1-e^{-L'\rho})\), \(L'>C\), gives \(|u-c|\le C\rho\); interior
		estimates then yield \(|\nabla u|\le C\)
		(cf.~\cite[proof of Proposition~5.11]{DLPV18}). If we cut \(u\) down to
		\(c\) on \(B_r\) using a cutoff in \(B_{2r}\), the cost is \(O(r^3)\).
		Thus \(E\) almost minimizes perimeter in \(Wg\), with error \(O(r^3)\).
		The frontier is \(C^{1,\alpha}\) whenever
		\(0<\alpha<1/4\) in dimension three follows from \cite[Theorem~1.1]{Simmons22}. Moreover, we get \(u\) remains
		\(C^{1,\alpha}\) up to this frontier \cite[Corollary~8.36]{GT01}.
		
		We take \(\Omega=\overline O\), and write \(a=|\partial_n u|\) on
		\(\Sigma\). Note that the inclusion
		\(B\cup K\subset\operatorname{int}_D U\subset O\) is exactly what we are
		required. At normal speed \(\phi\), Dirichlet variation is
		\(-\int_\Sigma a^2\phi\,dA\). We derive \(WH+\partial_nW+h=a^2\)
		weakly on \(\Sigma\) from stationarity in
		\eqref{eq:variation-functional}. Smoothness deduces from Schauder estimates for
		this equation and \(\Delta u=0\). The constant on
		\(C_e(\Omega)\supset C_e(Q)\) is zero, hence
		\(u\in\mathcal A_\Omega\subset\mathcal A_Q\). Fixed-set minimality now
		gives \textup{(\ref{item:movable-minimizer})}. Since
		\(\Sigma\subset\{k>t\}\), the restriction \(W|_\Sigma\) is smooth and
		positive, and
		\[
		\int_\Sigma W^2\,dA=\int W^2\,dP(E)\le4\varepsilon.
		\]
		Finally, \(|\nabla W|\le W^2\) and \(h\le0\) imply
		\(Ha\ge a^3/W-Wa\). From Young's inequality
		\(Wa\le a^3/(3W)+2W^2/3\) we get the pointwise bound in
		\eqref{eq:variational-Hf}.
	\end{proof}

	\subsection{Topology and curvature of the levels}
	
	\begin{proof}[Proof of Proposition~\ref{prop:end-separators}]
		With $K$ taken to contain a fixed collar of $B$,
		Lemma~\ref{lem:movable-boundary} provides $\Omega,u$.
		We now extend $u$ by one to $Y\setminus\operatorname{int}D$. We claim that
		both $\{u>s\}$ and $\{u<s\}$
		are connected for a regular value $s\in(0,1)$ in $\Omega$ distinct from the
		constant values on $D\setminus\Omega$. Indeed, if a component
		of $\{u>s\}$ misses $Y\setminus\operatorname{int}D$, truncating $u$
		to $s$ on this component preserves membership in $\mathcal A_\Omega$
		and lowers Dirichlet energy. Similarly, if a component of $\{u<s\}$ is disjoint from $C_e(\Omega)$, we can raise $u$ to $s$ on that component likewise lowers
		Dirichlet energy within $\mathcal A_\Omega$. Both modifications
		contradict minimizing property in
		Lemma~\ref{lem:movable-boundary} (\ref{item:movable-minimizer}). Each component of
		$L_s=\{u=s\}$ lies in the common boundary of $\{u>s\}$ and $\{u<s\}$. If $L_s$ has two or more components, one can cross any chosen
		component once and return through another by a path in these two sets.
		Thus, in this case, no individual component separates $Y$.
		
		Consequently, under hypothesis~(1) all regular levels are connected,
		while under either hypothesis a spherical component must coincide
		with the entire level. If that happens, the level itself is the
		required sphere. We may therefore assume that every component of
		every regular level has genus at least one.
		
		Fix a regular level \(L_s=\{u=s\}\). At
		regular points let \(\nu=\nabla u/|\nabla u|\) be the unit normal to \(L_s\). Define
		\begin{align*}
			w(s)&=\int_{L_s} |\nabla u|^2\,dA,\qquad
			p(s)=\int_{L_s}\partial_\nu |\nabla u|\,dA,\\
			m(s)&=\frac12\int_{L_s}
			\left(\frac{|\nabla^2u|^2}{|\nabla u|^2}+R_g\right)dA-2\pi\chi(L_s).
		\end{align*}
		The nonnegativity of \(m\) is immediate from \(R_g\geq0\) and
		\(\chi(L_s)\leq0\). It is convenient to extend \(w,p,m\) to
		\(\mathbb R\) by setting them equal to zero outside \([0,1]\).
		On a boundary component \(S\subset\partial\Omega\), put
		\(c_S=u|_S\) and \(q_S=\partial_n u\). Notice that the distributional derivatives satisfy
		\begin{align}
			dw&=p\,ds-\sum_S\left(\int_S q_S |\nabla u|\,dA\right)\delta_{c_S},
			\label{eq:var-dw}\\
			dp&\geq m\,ds+\sum_S\left(\int_S H|\nabla u|\,dA\right)\delta_{c_S}.
			\label{eq:var-dp}
		\end{align}
		Indeed, equation~\eqref{eq:var-dw} follows from integrating the divergence of
		$\psi(u) |\nabla u|\nabla u$ and applying coarea. For \eqref{eq:var-dp}, we apply
		Stern's inequality \cite{Ste22} in the boundary form of
		Hirsch, Miao and Tsang \cite[Proposition~2.2]{HMT23} to the nonconstant
		components of $\{a\leq u\leq b\}\subset\Omega$, taking $a,b$ regular
		and distinct from the boundary values. At the top level $|\nabla u|H_\nu=-\partial_\nu |\nabla u|$,
		and at the bottom level the outward normal is $-\nu$. Thus
		\begin{align}\label{eq:p(b)-p(a)}
			p(b)-p(a)\geq\int_a^b m(s)\,ds+
			\sum_{a<c_S<b}\int_S H|\nabla u|\,dA .
		\end{align}
		Taking $a<0<1<b$, we know $m\in L^1$ and \eqref{eq:p(b)-p(a)}
		then implies \eqref{eq:var-dp} by monotonicity.
		
		Set $\Sigma=\partial\Omega\setminus B$.
		The fixed collar and $0\leq u\leq1$ deduce a uniform bound on $|\nabla u|$ along
		$B$ by boundary gradient estimate. Combing  integrating \eqref{eq:var-dp}
		with \eqref{eq:variational-Hf}, we obtain
		\begin{align*}
			\int_0^1 m\,ds+\frac12\int_\Sigma\frac{|\nabla u|^3}{W}\,dA
			\leq C_B+4\varepsilon, 
			\qquad
			\int_\Sigma(H|\nabla u|)^-\,dA\leq4\varepsilon .
		\end{align*}
		By H\"older's inequality, we derive
		\begin{align*}
			\int_\Sigma |\nabla u|^2\,dA
			\leq \left(\int_\Sigma |\nabla u|^3/W\,dA\right)^{2/3}
			\left(\int_\Sigma W^2\,dA\right)^{1/3}
			=O(\varepsilon^{1/3}).
		\end{align*}
		Consequently, on $(-1,1)$ the sum of the absolute masses of the
		atoms in \eqref{eq:var-dw} is $O(\varepsilon^{1/3})$, and
		$(dp)^-((-1,1))\leq4\varepsilon$. The total variation of $dp$ on
		$\mathbb R$ is bounded independently of $\varepsilon$ because $dp$
		has total mass zero and its additional negative mass at $1$ is bounded.
		
		Take $\varepsilon_j\downarrow0$ and use the subscript $j$ for the
		corresponding functions. Since $p_j=0$ below zero, compactness in
		$BV$ gets a subsequence converging in $L^1(-1,1)$ and almost
		everywhere to a bounded function $p$. Equation~\eqref{eq:var-dw}
		and the bound on the atoms deduce uniform convergence on $(-1,1)$ of
		the right continuous representatives of $w_j$ to
		\begin{align*}
			w(s)=\int_{-1}^s p(t)\,dt .
		\end{align*}
		Since $p_j=0$ on $(-1,0)$, we have $w=0$ on $(-1,0]$. Moreover,
		$(dp_j)^-((-1,1))\leq 4\varepsilon_j$ and $p_j\to p$ in $L^1(-1,1)$,
		so $w''=dp\geq0$ on $(-1,1)$.

		On a regular level $L_s$, the equation $\Delta u=0$ gives
		$\partial_\nu|\nabla u|=-H|\nabla u|$. Decomposing the Hessian into
		its tangential, mixed, and normal components, we obtain
		\begin{align}\label{eq:the_Hessian_identity}
			\frac{|\nabla^2u|^2}{|\nabla u|^2}
			= |A|^2+2\bigl|\nabla_{L_s}\log|\nabla u|\bigr|^2+H^2 .
		\end{align}
		Suppose the torus conclusion of Proposition~\ref{prop:end-separators}
		fails. Let us first consider a regular level $L_s$ consisting entirely
		of tori. Recall that $L_s$ separates $B$ from $e$ and that,
		under hypothesis~(1), it is connected. Our assumption therefore
		implies that
		\begin{align*}
			\int_{L_s}(R_g+|A|^2)\,dA\geq\eta
		\end{align*}
		for some $\eta>0$ independent of $j$ and $s$. In view of
		\eqref{eq:the_Hessian_identity} and the definition of $m_j$,
		we have $m_j(s)\geq\eta/2$ in this case.
		
		For the remaining regular levels, the Euler characteristic alone
		gives a positive lower bound for $m_j$. Indeed, since we have
		already ruled out spherical components, each such level has at
		least one component of genus at least two, and hence
		$\chi(L_s)\leq-2$. Combining the two cases, we obtain
		\begin{align*}
			m_j(s)\geq d,\qquad d=\min\{\eta/2,4\pi\},
		\end{align*}
		for almost every $s\in(0,1)$. Recall also that the negative part
		of the boundary term in \eqref{eq:var-dp} has mass at most
		$4\varepsilon_j$ on $(0,1)$. We can thus pass to the limit in
		\eqref{eq:var-dp} to conclude that $w''\geq d\,ds$ on $(0,1)$. Convexity across
		zero gives $w'_+(0)\geq w'_-(0)=0$, and hence there holds
		\begin{align*}
			w(s)\geq \frac d2\,s^2,\qquad 0<s<1.
		\end{align*}
		
		Equation \eqref{eq:the_Hessian_identity}, $|A|^2\geq H^2/2$ and Cauchy--Schwarz yield
		\begin{align*}
			m_j(s)\geq \frac{3p_j(s)^2}{4w_j(s)},
		\end{align*}
		as in \cite[Lemma~0.4]{Xu26}. On each compact subinterval of $(0,1)$,
		$w_j$ converges uniformly to $w>0$ and $p_j\to w'$ almost everywhere. Therefore, we apply Fatou's lemma in \eqref{eq:var-dp}, and derive
		\begin{align*}
			w''\geq \frac{3(w')^2}{4w}\,ds .
		\end{align*}
		By the distributional chain rule, $w^{1/4}$ is convex on $(0,1)$
		\cite[proof of Lemma~0.7]{Xu26}. It extends continuously to zero
		with value zero. Comparing $w^{1/4}$ with its chord on $[0,1/2]$
		gives $w(s)^{1/4}\leq 2s\,w(1/2)^{1/4}$, and thus
		\begin{align*}
			w(s)\leq 16w(1/2)s^4,\qquad 0<s<1/2.
		\end{align*}
		This contradicts the quadratic lower bound as $s\downarrow0$. The proposition follows.
	\end{proof}

	\section{Boundary Dirac operators and incompressible tori}\label{sec:dirac}
	
	\subsection{The boundary inequality}
	
	In this section, we work on an oriented Riemannian 3-manifold $X$ with compact
	boundary, and fix a spin structure on $X$ \cite[Ch.~VII]{Kirby89} together
	with a flat Hermitian bundle with unitary holonomy. On a boundary
	component $S$ with taken unit normal $\nu$, the intrinsic Dirac
	operator $B$ acts on the full surface spinor bundle with this twist. We identify surface
	spinors with the restrictions of the ambient spinors, using Clifford
	multiplication $v\mapsto c(\nu)c(v)$. Write
	$H=\operatorname{div}_S\nu$ for the sum of the principal curvatures
	and $B_H=B-H/2$. For a self-adjoint elliptic operator $A$ on $S$, we put
	$P_A=\mathbf 1_{(-\infty,0)}(A)$ on $L^2(S)$ and define
	\begin{align*}
		I(B,H)
		&=\operatorname{ind}\bigl(P_B\colon\operatorname{ran}P_{B_H}
		\longrightarrow\operatorname{ran}P_B\bigr)
		-\tfrac12\dim_{\mathbb C}\ker B .
	\end{align*}
	The map sends a spinor $u$ in negative spectral of $B_H$
	to its negative spectral part for $B$. It is Fredholm because the two
	spectral projections have the same principal symbol
	\cite[proof of Theorem~7.20]{BB12}. The surface chiral index is zero
	for a flat unitary twist \cite[Ch.~III, \S13]{LM89}. Hence $\dim\ker B$
	is even and $I(B,H)$ is an integer. 
	If $B_H$ is invertible, then the complementary projections have opposite relative
	indices \cite[Proposition~3.1]{ASS94}. Since
	$P_{-B}=1-P_B-\mathbf 1_{\{0\}}(B)$, we obtain
	\begin{equation}\label{eq:index-reverse}
		I(-B,-H)=-I(B,H).
	\end{equation}
	
	\begin{lemma}\label{lem:complete-boundary-index}
		Let $X$ be complete, 
		$R_g\geq0$ and $B_H$ be invertible. Then
		with outward unit normals, 
		\begin{align*}
			\sum_{S\subset\partial X}I(B,H)\leq0 .
		\end{align*}
		On a component $S$ where the twist is the complexification of an
		oriented flat real bundle $V$ of rank four,
		\begin{align}\label{eq:index_w2}
			I(B,H)\equiv \langle w_2(V),[S]\rangle\pmod 2 .
		\end{align}
	\end{lemma}
	
	\begin{proof}
		We write $D$ for the twisted Dirac operator on $X$ and
		$\mathcal H_A=P_A H^{1/2}(\partial X)$ for the space of allowed traces.
		In the inward conormal convention of B\"ar and Ballmann, obviously, $B$ is
		adapted to $D$ since $c(-\nu)^{-1}c(v)=c(\nu)c(v)$ for
		$v\in T\partial X$. From the chiral index formula, we know that the $+i$ and $-i$ eigenspaces of $c(\nu)$ on $\ker B$ have equal
		dimension. Moreover, if $L$ is a graph of a unitary
		isomorphism between them, then $\ker B=L\oplus c(\nu)L$ holds
		orthogonally. The Atiyah--Patodi--Singer boundary condition
		\cite{APS75} with null space $L$, namely $\mathcal H_B\oplus L$,
		realizes a self-adjoint realization of $D$
		\cite[Theorems~4.11--4.12 and Remark~4.13]{BB16}.
		
		For $\delta>0$, $D_{\mathcal H_B\oplus L}+i\delta$ is invertible.
		For every smooth spinor $\psi$ compactly supported in $\operatorname{int}X$, we have
		\begin{align*}
			\|(D\pm i\delta)\psi\|^2=\|D\psi\|^2+\delta^2\|\psi\|^2,
		\end{align*}
		so $D\pm i\delta$ are coercive at infinity. Comparing
		$\mathcal H_{B_H}$ with $\mathcal H_B\oplus L$ by the relative
		index formula \cite[Theorem~8.14 and (73)]{BB12}, we deduce
		\begin{align*}
			\operatorname{ind}(D+i\delta)_{\mathcal H_{B_H}}
			&=\operatorname{ind}\bigl(P_B|_{\operatorname{ran}P_{B_H}}\bigr)
			-\dim L
			=\sum_{S\subset\partial X} I(B,H).
		\end{align*}
		
		For a smooth compactly supported spinor $\psi$ with trace
		$u=\psi|_{\partial X}$, the integrated Schr\"odinger--Lichnerowicz
		formula \cite[(13)]{HMZ01}, \cite[(27)]{BB16} reads
		\begin{align*}
			\|D\psi\|^2
			=\|\nabla\psi\|^2+\int_X\frac14 R_g|\psi|^2\,dV
			-\langle B_Hu,u\rangle_{\partial X}.
		\end{align*}
		Green's formula bounds the cross term in $\|(D+i\delta)\psi\|^2$
		by $\delta\|u\|^2_{L^2(\partial X)}$. Since
		$\partial X$ is compact and $B_H$ is invertible, there is a $\eta>0$
		such that $B_H\leq-\eta$ on $\operatorname{ran}P_{B_H}$.
		For $u\in\mathcal H_{B_H}$ and $0<\delta<\eta$, from 
		$R_g\geq0$, we deduce
		\begin{align*}
			\|(D+i\delta)\psi\|^2
			\geq\delta^2\|\psi\|^2+(\eta-\delta)\|u\|^2_{L^2(\partial X)}.
		\end{align*}
		By graph-norm density \cite[Theorem~4.10]{BB16}, 
		$\|(D+i\delta)\psi\|\geq\delta\|\psi\|$ holds on the full domain
		of $(D+i\delta)_{\mathcal H_{B_H}}$. Hence
		$\ker((D+i\delta)_{\mathcal H_{B_H}})=0$ and
		$\sum_{S\subset\partial X}I(B,H)\leq0$.
		
		On a component $S$ with twist $V\otimes_{\mathbb R}\mathbb C$,
		$P_B$ and $P_{B_H}$ commute on the quaternionic structure, so
		$\operatorname{ind}(P_B|_{\operatorname{ran}P_{B_H}})$ is even.
		Noting that $V$ is oriented and its rank is even, by the mod-two index formula, see
		\cite[Proposition~10.1]{AmmannGinoux}, we get \eqref{eq:index_w2}.
	\end{proof}
	
	On closed Riemannian surface $S$, flat unitary twist of
	complex rank $q$ satisfies
	\begin{equation}\label{eq:boundary-rank-bound}
		I(B,H)\leq qC(S,h)\qquad\text{if }\|H\|_\infty\leq h,
	\end{equation}
	where $C(S,h)$ is independent of the holonomy. We write
	$E=\operatorname{ran}P_{B_H}\cap\ker P_B$ and $\Lambda=1+h/2$.
	By definition, we have $I(B,H)\leq\dim E$. Each $u\in E$ is smooth since
	$u=(P_{B_H}-P_B)u$ and $P_{B_H}-P_B$ gains one derivative.
	If $\mathbf 1_{[0,\Lambda]}(B)u=0$, then we get
	\begin{align*}
		\langle B_Hu,u\rangle\geq(\Lambda-h/2)\|u\|^2 .
	\end{align*}
	Since $u\in\operatorname{ran}P_{B_H}$, this forces $u=0$.
	Thus we derive that $\mathbf 1_{[0,\Lambda]}(B)$ is injective on $E$.
	
	Write $N_A(J)=\operatorname{rank}\mathbf 1_J(A)$. Since
	$B^2=\nabla^*\nabla+R_S/4$ and the twisted spinor bundle has rank
	$2q$, from heat kernel domination \cite[Theorem~3.1]{HSU80}, we derive, for $t>0$, there holds
	\begin{align*}
		\dim E\leq N_{B^2}([0,\Lambda^2])
		\leq 2q\,e^{t(\Lambda^2-\frac14\min_S R_S)}
		\operatorname{Tr}(e^{t\Delta_S}),
		\qquad \Delta_S=\operatorname{div}_S\nabla .
	\end{align*}
	Taking $t=1$ we get \eqref{eq:boundary-rank-bound}.
	
	When $R_g>0$, we arrange invertibility of $B_H$ by perturbing $g$
	in a collar of $S$. To this end, let $x$ be the signed distance from $S$, increasing
	in direction of $\nu$, and pick a cutoff function $\zeta$
	supported in the collar and equal to $1$ near $S$. We consider
	conformal metric $g_b=(1+bx\zeta/4)^4g$ for $|b|$ sufficient small. Immediately we get
	\begin{align*}
		g_b|_{TS}=g|_{TS},\qquad H_{g_b}=H+b,\qquad
		B_{H+b}=B_H-b/2 .
	\end{align*}
	For a fixed twist, $B_{H+b}$ is invertible precisely when
	$b\notin 2\operatorname{spec}(B_H)$. Now suppose that we are given a locally finite family of disjoint
	compact surfaces. We choose pairwise disjoint collars and carry out
	the above construction on each of them. Since exceptional
	values of $b$ form a discrete set for every $S$, we may take $b$
	on each collar so as to ensure invertibility while keeping $|b|$
	sufficient small to preserve positive scalar curvature and any
	prescribed strict upper bound on $\|H\|_{L^2(S)}$. We may further
	require that the resulting metric be uniformly bilipschitz to $g$,
	so that completeness is also preserved.
	
	\subsection{Frontiers of end neighborhoods}\label{subsec:boundary-classes}
	
	Let $X$ be a connected oriented $3$-manifold and let
	$\alpha\in H^2(X;\mathbb F_2)$ vanish on $S(X;\mathbb F_2)$.
	We first show that $\alpha=w_2(V)$ for some flat oriented
	$3$-plane bundle $V\to X$. When $X$ is closed, this can be deduced from the theorem of Kronheimer and Mrowka
	\cite[Theorem~1.6]{KronheimerMrowka} (see also \cite{KM10}).
	
	Suppose next that $X$ is compact with nonempty boundary.
	Let $r:DX\to X$ be the folding map from the oriented double.
	By the argument leading to \eqref{eq:hopf-spheres}, we know that
	$r_*[F]\in S(X;\mathbb F_2)$ for all embedded spheres $F\subset DX$.
	Hence $\langle r^*\alpha,[F]\rangle=\langle\alpha,r_*[F]\rangle=0$.
	Applying the closed case to $DX$, we get a flat oriented
	$3$-plane bundle $\widetilde V\to DX$ with
	$w_2(\widetilde V)=r^*\alpha$.
	On either copy of $X$, we have $w_2(\widetilde V|_X)=\alpha$
	since $r|_X=\operatorname{id}_X$.
	
	Finally, suppose that $X$ is noncompact. We take an exhaustion
	$K_1\subset K_2\subset\cdots$ of $X$ by compact connected
	submanifolds and fix a base point in $K_1$. By the compact case,
	each $K_n$ admits a flat oriented $3$-plane bundle with holonomy
	$\rho_n:\pi_1(K_n)\to\mathrm{SO}(3)$ and
	$w_2(\rho_n)=\alpha|_{K_n}$.
	
	Now we derive a compatible family of representations by compactness.
	Fix $m$. Let $i_{mn}:K_m\hookrightarrow K_n$ be inclusion
	for $n\geq m$. We know 
	$w_2(\rho_n\circ(i_{mn})_*)=\alpha|_{K_m}$ by naturality.
	Recall that the representations with this prescribed second Stiefel--Whitney
	class form a closed subset of 
	$\operatorname{Hom}(\pi_1(K_m),\mathrm{SO}(3))$.

	Thus we can pass to a diagonal subsequence along which
	$\rho_n\circ(i_{mn})_*$ converges for all $m$. The limits agree
	under restriction. Hence, they define a representation
	$\rho:\pi_1(X)\to\mathrm{SO}(3)$ with
	$w_2(\rho)|_{K_m}=\alpha|_{K_m}$ for all $m$.
	It follows from universal coefficient theorem that $w_2(\rho)=\alpha$, since every $2$-cycle in $X$ is supported in some $K_m$.
	
	We add a trivial line to $V$ in order to apply the parity formula \eqref{eq:index_w2} to the frontiers
	of end neighborhoods. We obtain a
	flat oriented bundle of rank four with $w_2(\mathbb R\oplus V)=\alpha$.
	
	\begin{proposition}\label{prop:end-frontier-bound}
		Let $(X,g)$ be a connected oriented Riemannian $3$-manifold with
		compact, possibly empty, boundary. Assume that $R_g>0$ and that
		$g$ is complete with the boundary included. If
		$U_1,\ldots,U_m\subset\operatorname{int}X$ are pairwise disjoint
		closed end neighborhoods with smooth compact frontiers, then
		\begin{align}\label{eq:end-frontier-bound}
			\dim_{\mathbb F_2}\operatorname{span}
			\bigl\{[\partial U_i]\bmod S(X;\mathbb F_2):1\leq i\leq m\bigr\}
			\leq C_X .
		\end{align}
		Here $C_X$ depends only on the induced metric on $\partial X$ and
		an upper bound for $|H|$ there. If $\partial X=\varnothing$, we
		may take $C_X=0$.
	\end{proposition}

	\begin{proof}
		After relabeling, we may assume that $[\partial U_1],\ldots,[\partial U_r]$
		project to a basis of the span of the frontier classes in
		$H_2(X;\mathbb F_2)/S(X;\mathbb F_2)$. Thanks to the
		universal coefficient theorem, we can then choose an
		$\alpha\in H^2(X;\mathbb F_2)$ that vanishes on $S(X;\mathbb F_2)$
		and satisfies $\langle\alpha,[\partial U_i]\rangle=1$ for
		$1\leq i\leq r$. According to Subsection~\ref{subsec:boundary-classes},
		this class is represented as $\alpha=w_2(V)$ for some flat oriented
		$3$-plane bundle $V$. We set $E=\mathbb R\oplus V$ and twist by
		$E\otimes_{\mathbb R}\mathbb C$, the real bundle $E$ then has rank
		four and satisfies $w_2(E)=\alpha$.
		
		We now put $M=X\setminus\bigcup_{i=1}^r\operatorname{int}U_i$.
		On each component of $\partial M$, apply the collar perturbation
		with $|b|<1$ to make $B_H$ invertible, while preserving completeness,
		positive scalar curvature, and the induced boundary metric. Using the
		outward normal of $M$, we define $B$ and $H$ on $\partial M$ and set
		$J_i=\sum_{S\subset\partial U_i}I(B,H)$. Applying
		Lemma~\ref{lem:complete-boundary-index} to $U_i$ and using
		\eqref{eq:index-reverse}, we obtain $J_i\geq0$. By
		\eqref{eq:index_w2}, there holds
		\begin{align*}
			J_i\equiv\langle w_2(E),[\partial U_i]\rangle
			=\langle\alpha,[\partial U_i]\rangle=1\pmod 2 .
		\end{align*}
		Consequently, $J_i\geq1$ for each $i$.
		
		We next apply Lemma~\ref{lem:complete-boundary-index} to $M$.
		Together with \eqref{eq:index-reverse} on $\partial X$, this derives
		\begin{align*}
			r\leq\sum_{i=1}^r J_i
			\leq-\sum_{S\subset\partial X}I(B,H)
			=\sum_{S\subset\partial X}I(-B,-H).
		\end{align*}
		If $\partial X=\varnothing$, we deduce that the last sum is zero, and hence $r=0$.
		Otherwise, we set $h=1+\|H_{\partial X,g}\|_\infty$, where $g$ is
		the original metric. Since $|b|<1$, the perturbed mean curvature
		satisfies $\|H\|_{L^\infty(\partial X)}\leq h$. Applying
		\eqref{eq:boundary-rank-bound} with $q=4$ now derives
		\eqref{eq:end-frontier-bound}.
	\end{proof}
	
	\subsection{Flat twists on a torus}\label{subsec:dirac-characters}
	Let $U$ be an oriented torus with induced metric $g$ and mean
	curvature $H$ for a chosen unit normal. Since $\pi_1(U)$ is abelian, we know that
	every flat unitary bundle on $U$ splits into flat line bundles. It suffices to consider one
	character at a time by additivity of the boundary index.
	
	We fix the odd spin structure, which is periodic in both directions
	\cite[Lemma~2.3]{AH06}. For a basis $(\alpha,\beta)$ of
	$H_1(U;\mathbb Z)$, write $\chi=(s,t)\in(\mathbb R/\mathbb Z)^2$
	for the character with $\chi(\alpha)=e^{2\pi i s}$ and
	$\chi(\beta)=e^{2\pi i t}$. Thus $1=(0,0)$ is the trivial character.
	We denote the twisted Dirac operator by $B_{s,t}$ and set
	$I_U(\chi)=I_U(s,t)=I(B_{s,t},H)$. Then we may state the crucial properties of $I_U$ as below. For the uniform
	estimate below, write $g=e^{2f}g_0$, where $g_0$ is flat and
	$\operatorname{inj}(U,g_0)=1/2$.
	
	\begin{lemma}\label{lem:torus-characters}
		The function $I_U$ is bounded and Borel measurable, and it is
		locally constant wherever $B_{s,t}-H/2$ is invertible.
		Moreover, $I_U(\bar\chi)=I_U(\chi)$ for every $\chi$, and
		$I_U(\chi)\equiv\delta_{\chi,1}\pmod 2$ for $\chi^2=1$.
		If $\alpha \neq 0$ is shortest for $g_0$, then
		there is a universal $c>0$ such that
		\begin{equation}\label{eq:torus-quarter-gap}
			\operatorname{dist}(s,\mathbb Z)\geq\tfrac14,\quad
			\|H\|_{L^2(U,g)}<c
			\quad\Longrightarrow\quad
			\ker(B_{s,t}-H/2)=0,\qquad I_U(s,t)=0 .
		\end{equation}
	\end{lemma}
	\begin{proof}
		We write $B=B_{s,t}$ and $B_H=B-H/2$. For proving local constancy,
		we need account for the jump of $P_B$ at $\chi=1$. We move the spectral cutoff away from zero
		to see how $-\tfrac12\dim_{\mathbb C}\ker B$ compensates for this jump.
		
		Near any $\chi_0=(s_0,t_0)$ we can realize the twists by a smooth
		family of flat connections on a fixed line bundle. Thus
		$B-B_{s_0,t_0}$ is a bounded endomorphism that depends continuously
		on $\chi$ in operator norm. Thus we could take $a>0$ with
		$\pm a\notin\operatorname{spec}B\cup\operatorname{spec}B_H$
		for all $\chi$ near $\chi_0$. Set
		\begin{align*}
			Q_A=\mathbf 1_{(-\infty,-a)}(A),\qquad
			k=\operatorname{ind}\bigl(Q_B\colon\operatorname{ran}Q_{B_H}
			\longrightarrow\operatorname{ran}Q_B\bigr).
		\end{align*}
		Since $\operatorname{rank}(P_A-Q_A)=N_A([-a,0))$ for $A=B,B_H$,
		the pair $(Q_{B_H},Q_B)$ is Fredholm. Both projections vary
		continuously in norm, so $k$ is locally constant
		\cite[Proposition~2.2 and Lemmas~3.2--3.3]{Lesch05}.
		
		Using additivity of the relative index \cite[Theorem~3.4(c)]{ASS94}, we obtain
		\begin{align*}
			I_U(\chi)
			&=k+N_{B_H}([-a,0))-N_B([-a,0))
			-\tfrac12\dim_{\mathbb C}\ker B\\
			&=k+N_{B_H}([-a,0))-\tfrac12N_B((-a,a)).
		\end{align*}
		Notice that $N_{B_H}([-a,0))$ is locally bounded, 
		lower semicontinuous, and locally constant wherever $B_H$ is
		invertible. Thus we prove the regularity of $I_U$.
		We derive the global bound by compactness of character torus.
		
		The quaternionic structure
		on surface spinors, see \cite[proof of Theorem~9.1]{AmmannGinoux},
		tensored with conjugation on the twisting line, intertwines
		$B_{s,t}$ and $B_{-s,-t}$ and likewise interchanges their shifts by $-H/2$.
		Thus $I_U(\bar\chi)=I_U(\chi)$. If $\chi^2=1$, this structure
		commutes with $P_B$ and $P_{B_H}$, so their relative index is even. Therefore the parity of $I_U$ at a real character is determined by
		$-\tfrac12\dim_{\mathbb C}\ker B$. For computing, we let $D_0$
		be the Dirac operator for $g_0$ with the same twist. In local
		parallel frames of the twisting line, by
		conformal covariance \cite[Proposition~1.3.10]{Ginoux09}, we get
		\begin{align*}
			B(e^{-f/2}u)=e^{-3f/2}D_0u
		\end{align*}
		under the canonical identification of the spinor bundles.
		Since $D_0^2=\nabla^*\nabla$, its kernel consists of parallel
		spinors. The odd spin structure has trivial holonomy for $g_0$,
		so $\dim_{\mathbb C}\ker B=\dim_{\mathbb C}\ker D_0=2\delta_{\chi,1}$.
		This proves the parity assertion.
		
		Next we prove \eqref{eq:torus-quarter-gap}, we assume that $\alpha$ is a
		shortest nonzero lattice vector and $\operatorname{dist}(s,\mathbb Z)
		\geq1/4$. We need to keep $B-vH/2$ invertible for $0\leq v\leq1$,
		when $\|H\|_{2,g}$ is small. It suffices to
		find a universal $C$ such that
		\begin{equation}\label{eq:torus-dirac-estimate}
			\|\psi\|_{4,g}\leq C\|B\psi\|_{4/3,g}
		\end{equation}
		By H\"older.
		
		For $\psi=e^{-f/2}u$, there hold $\|\psi\|_{4,g}=\|u\|_{4,g_0}$ and
		$\|B\psi\|_{4/3,g}=\|D_0u\|_{4/3,g_0}$. Therefore we may work with
		$g_0$. Each Fourier frequency $\xi$ of $D_0$ satisfies
		$|\langle\xi,\alpha\rangle|=2\pi|m-s|$ for some $m\in\mathbb Z$. Then we can deduce that
		$|D_0|\geq2\pi\operatorname{dist}(s,\mathbb Z)\geq\pi/2$ from $|\alpha|_{g_0}=1$.
		
		We use the Sobolev trace inequality on $Z=(U,g_0)\times[0,\infty)$ to get \eqref{eq:torus-dirac-estimate}.
		Take $w\in H^1(Z)$ as a section of the pulled-back twisted spinor
		bundle. Because $\operatorname{inj}(U,g_0)=1/2$, we can cover
		$U\times\{0\}$ by Euclidean half balls of fixed radius with uniformly bounded overlap. The Sobolev trace inequality, applied in parallel
		frames on each half-ball and summed over the cover, derives $\|w(0)\|_4^2\leq C\|w\|_{H^1(Z)}^2$ with $C$ independent of the conformal class and the twist. For almost every $r$, there holds
		$\|\nabla_Uw\|_2=\|D_0w\|_2\geq(\pi/2)\|w\|_2$.
		Therefore, we estimate
		\begin{align*}
			\|w(0)\|_4^2\leq C\int_0^\infty
			\bigl(\|\partial_r w\|_2^2+\|D_0w\|_2^2\bigr)\,dr .
		\end{align*}

		For a smooth twisted spinor $u$ on $U$, we now take the
		extension $w(r)=e^{-r|D_0|}u$ following \cite[(43)]{BB12}.
		The gap $|D_0|\geq\pi/2$ ensures exponential decay, so we can
		omit the cutoff. Integrating each eigenmode, we obtain
		\begin{align*}
			\|u\|_4^2
			\leq C\int_0^\infty 2\bigl\||D_0|e^{-r|D_0|}u\bigr\|_2^2\,dr
			=C\bigl\||D_0|^{1/2}u\bigr\|_2^2 .
		\end{align*}
		Thus $A=|D_0|^{-1/2}$ maps $L^2$ to $L^4$ with norm at most
		$\sqrt C$. The same bound holds
		from $L^{4/3}$ to $L^2$ by self-adjointness and duality.
		Since $\operatorname{sgn}(D_0)$ is unitary on $L^2$, the factorization
		$D_0^{-1}=A\operatorname{sgn}(D_0)A$ implies
		$\|u\|_4\leq C\|D_0u\|_{4/3}$ and hence
		\eqref{eq:torus-dirac-estimate}.
		
		Now we return to $g$, and let $\psi\in\ker(B-vH/2)$ with $0\leq v\leq1$.
		Thanks to \eqref{eq:torus-dirac-estimate} and H\"older's inequality, we obtain
		\begin{align*}
			\|\psi\|_{4,g}\leq C\|B\psi\|_{4/3,g}
			\leq \frac{Cv}{2}\|H\|_{2,g}\|\psi\|_{4,g}.
		\end{align*}
		Set $c=2/C$. If $\|H\|_{2,g}<c$, then $B-vH/2$ is invertible
		for every $v\in[0,1]$. Its negative spectral projection varies
		continuously in norm, so $I(B,vH)$ is constant in $v$.
		Since $\ker B=0$, we conclude that $I_U(\chi)=I(B,0)=0$.
	\end{proof}
	
	In particular, from Lemma~\ref{lem:torus-characters}, we know that, there holds
	$\sum_{\chi^2=1}I_U(\chi)\equiv1\pmod 2$, and this sum is independent
	of the spin structure. Since changing the spin structure translates
	$(s,t)$ by an element of $\{0,\tfrac12\}^2$ and hence permutes
	the real characters \cite[proof of Proposition~10.1]{AmmannGinoux}.
	
	We also need local constancy almost
	everywhere on prescribed circles $C_1,\ldots,C_\ell$ for the comparison of averages. We can arrange this, ensuring invertibility on a prescribed finite set $F$.
	Indeed, the set
	\begin{align*}
		\bigl\{(s,t,b):\ker(B_{s,t}-(H+b)/2)\ne0\bigr\}
	\end{align*}
	is closed by norm-resolvent continuity, and its fiber over $(s,t)$
	is the discrete set $2\operatorname{spec}(B_{s,t}-H/2)$.
	
	We apply Fubini's theorem with Lebesgue measure in $b$, counting
	measure on $F$ and arc length on each $C_j$. The collar perturbation $H\mapsto H+b$
	derives invertibility on $F$ and off a closed null set on each $C_j$ for almost every
	sufficient small $b$. Then we deduce that index $I_U$ is
	bounded and locally constant off this null set from Lemma~\ref{lem:torus-characters}. It is therefore
	Riemann integrable on each $C_j$.
	
	Suppose $(0,0),(0,\tfrac12)\in F$. Lemma~\ref{lem:torus-characters} reads $I_U(0,0)$ and $I_U(0,\tfrac12)$
	have opposite parity. The local constancy derives that each value occurs on
	an interval of positive length. Then we obtain the following
	\begin{align*}
		\operatorname*{ess\,sup}_t I_U(0,t)
		-\operatorname*{ess\,inf}_t I_U(0,t)\geq1 .
	\end{align*}

	\subsection{Disjoint incompressible tori}\label{subsec:incompressible-tori}
	
	Throughout this subsection, let $(E,g)$ be a connected oriented
	$3$-manifold whose boundary $T=\partial E$ is an incompressible torus.
	We assume that $R_g>0$ and that $g$ is complete with $T$ included.
	We further assume that every embedded sphere in
	$\operatorname{int}E$ separates $E$, and that for every such sphere
	the component of $E\setminus S$ disjoint from $T$ is simply connected.
	
	Next, let $W\subset E$ be a connected closed domain with finitely
	generated fundamental group, whose boundary consists of $T$ together
	with a finite family $\mathcal B$ of tori that are incompressible in
	$E$. For each component $D$ of $\overline{E\setminus W}$, we require that each component $D$ of
	$\overline{E\setminus W}$ contains a neighborhood of an end $e_D$
	of $E$ which no embedded sphere in $\operatorname{int}E$ separates
	from $T$.
	
	\begin{proposition}\label{prop:multiple-tori}
		Let $T_1,\ldots,T_r\subset\operatorname{int}W$ be disjoint tori
		incompressible in $E$, and $W\setminus\bigcup_i T_i$ connected. Denote $\mathcal B\cup\{T_1,\ldots,T_r\}$ by $\mathcal T$. Then there is a universal
		$\varepsilon>0$ such that
		\begin{align*}
			\int_U H^2\,dA<\varepsilon\quad\text{for every }U\in\mathcal T
			\qquad\Longrightarrow\qquad r\le C_T ,
		\end{align*}
		where $C_T$ depends only on $g|_T$ and an upper bound for $|H|$ on $T$.
	\end{proposition}
	
	\begin{proof}
		We cut $W$ along the $T_i$ to obtain a connected manifold $Y$, and then  Lemma~\ref{lem:complete-boundary-index} applies on a finite
		cover of $Y$. 
		
		We fix a spin structure on $E$. For each $U\in\mathcal B$, we take the outward normal of
		$W$ along $U$, and for each $T_i$ we choose one of the two normals.
		For $U\in\mathcal T$, let $\widehat U\to U$ be the connected cover
		corresponding to $2\pi_1(U)$. Set $\varepsilon=c^2$, with $c$ as in
		\eqref{eq:torus-quarter-gap}. Since the collar perturbation of
		Subsection~\ref{subsec:dirac-characters} shifts $H$, and also its
		pullback, by the same constant, we can arrange invertibility for all
		real characters on $U$ and on $\widehat U$ while keeping
		$\|H\|_{L^2(U)}<c$.
		
		For the chosen normal and its lift, we put
		\begin{align*}
			j(S)=\sum_{\chi^2=1} I_S(\chi),\qquad S=U,\widehat U .
		\end{align*}
		An immediate result from Subsection~\ref{subsec:dirac-characters} is that, $j(S)$ is odd.
		Since changing the spin structure permutes the real characters
		\cite[proof of Proposition~10.1]{AmmannGinoux}, so $j(S)$ is unchanged.
		The two indices we seek are $j(\widehat U)$ and $2j(U)$.
		
		\smallskip
		\noindent\emph{The finite cover.}
		In a connected finite cover $p:X\to Y$, we mark any subset of the
		components of $\partial X\setminus p^{-1}(T)$. We join each marked
		torus to a lift of $T$ by an arc with interior in $\operatorname{int}X$.
		The mod-two dual $\omega_X\in H^2(X;\mathbb F_2)$ of these arcs
		evaluates to one on the marked tori and zero on the others over
		$\mathcal T$, as seen on interior parallels.
		
		Let $S$ be an embedded sphere in $\operatorname{int}Y$. Since the
		tori in $\mathcal T$ are incompressible, the simply connected side
		of $S$ in $E$ contains none of the sets $U\in\mathcal T$. This side
		therefore lies in $Y$, and it lifts homeomorphically to $X$.
		Consequently, we deduce that every lift of $S$ has even intersection with each arc.
		
		In order to see that $\omega_X$ vanishes on all spherical classes, recall
		from \cite[Proposition~3.12]{Hat3M}, applied in compact submanifolds
		of $\operatorname{int}Y$, we derive that embedded spheres generate $\pi_2(Y)$
		as a $\pi_1(Y)$-module. Since $p_*$ is an isomorphism on $\pi_2$,
		the lifts of these spheres, together with changes of base point,
		generate $\pi_2(X)$. 
		
		First take $X=Y$ and mark all components of $\partial Y\setminus T$.
		By Subsection~\ref{subsec:boundary-classes}, there exists a flat oriented $3$-plane bundle $V_0$, such that $\omega_Y=w_2(V_0)$. On each marked torus, we know that, the holonomies of a basis are, up to conjugacy, half-turns about orthogonal
		axes \cite[p.~355, calculation preceding Lemma~7.14]{KM10}.
		Thus the restrictions over each $T_i$ are isomorphic as flat bundles,
		so $V_0$ glues to a flat bundle on $W$. Its holonomy $\rho$ maps
		each $\pi_1(U)$ onto a Klein four-group with kernel $2\pi_1(U)$.
		
		By Malcev's theorem \cite[Theorem~VII]{Malcev}, the finitely generated
		linear group $\rho(\pi_1(W))$ has a finite quotient $q$ injective on
		each of these Klein $4$-groups. Let $p:\widetilde Y\to Y$ be the connected
		regular cover defined by $\ker(q\circ\rho\circ\iota_*)$, where
		$\iota:Y\to W$ reglues the cuts. If $d=\deg p$, each boundary copy
		of $U\in\mathcal T$ has $d/4$ lifts, all isomorphic to $\widehat U$
		over $U$.
		
		\smallskip
		\noindent\emph{Prescribing the indices.}
		Now take $X=\widetilde Y$ and mark the lifts on which we want
		$j(\widehat U)$. To obtain $2j(U)$ on each remaining lift over
		$\mathcal T$, attach $F\times S^1$ as in \cite[Definition~7.13]{KM10},
		where $F=T^2\setminus\operatorname{int}D^2$. We glue by an
		orientation-reversing diffeomorphism taking the circle factor to
		$2\alpha$, with $\alpha$ a shortest lattice vector as in
		\eqref{eq:torus-quarter-gap}. We choose simple closed curves
		$a,b\subset\operatorname{int}F$ meeting transversely once.
		On the resulting manifold $Z$, let $\omega$ be dual modulo two to
		the arcs defining $\omega_{\widetilde Y}$ together with $b\times\{1\}$
		in each attached piece.
		
		The attaching tori are $\pi_1$-injective on both sides, hence in $Z$
		\cite[Ch.~II, Lemma~7.4]{Brown82}. For a map $S^2\to Z$ transverse
		to these tori, we know that each preimage circle therefore maps to a null-homotopic
		loop in its torus. We pinch these circles as in the proof of
		\cite[Proposition~3.12]{Hat3M}, and then split the class into spherical classes
		in the pieces. Since $\pi_2(F\times S^1)=0$ and
		$\omega|_{\widetilde Y}=\omega_{\widetilde Y}$,  we derive that $\omega$ vanishes
		on spheres. By Subsection~\ref{subsec:boundary-classes}, there holds $\omega=w_2(V)$
		for a flat oriented $3$-plane bundle $V$ on $Z$.
		
		On $\widetilde Y$ we use $\mathcal V=((\mathbb R\oplus V)\otimes
		\mathbb C)|_{\widetilde Y}$.
		On a marked lift the Klein $4$-group derives all four real characters,
		hence $j(\widehat U)$. On an attached piece, the holonomy of $S^1$
		is a half-turn since $\langle\omega,[a\times S^1]\rangle=1$. The holonomies of $\pi_1(F)$ commute with this
		half-turn and preserve its axis as a line. Hence we deduce that the commutator
		$\partial F$ fixes the axis pointwise.
		On the attaching torus we obtain, as in \cite[pp.~355--356]{KM10},
		\begin{align*}
			\mathcal V|_{\widehat U}\cong
			\mathbf 1^{\oplus 2}\oplus\psi\oplus\psi^{-1},
			\qquad \psi(2\alpha)=-1 .
		\end{align*}
		
		Now we pass to the direct image under $\widehat U\to U$, following
		\cite[pp.~151--152]{GL83}. Under this unitary identification of spinors, B and \(B_H\) are intertwined with the associated operators on U, which ensures that \(I(B,H)\) is preserved. Every trivial line bundle induces the regular representation of \(\pi_1(U)/2\pi_1(U)\), thereby yielding a contribution of \(j(U)\).
		Since $\pi_1(U)$ is abelian, $2\alpha$ acts by $-1$ on the direct
		images of $\psi^{\pm1}$. The characters of these two direct images
		have first phase $1/4$ or $3/4$, even after translation to the odd
		spin structure. By \eqref{eq:torus-quarter-gap}, their shifted
		operators are invertible and their indices vanish. Consequently, the
		total contribution is $2j(U)$.
		
		\smallskip
		\noindent\emph{The boundary inequality.}
		Both $\widetilde Y$ and each $D$ are complete with boundary. First
		we  show $\sum_{U\in\mathcal B}j(U)\ge0$.
		Take a proper ray from each boundary torus to $e_D$ in each $D$ . A useful fact is, the mod-$2$ dual of their locally finite sum evaluate to $1$ on
		each boundary torus and vanishes on spheres. In fact, this class is $w_2(V_D)$
		for a flat oriented $3$-plane bundle $V_D$ from Subsection~\ref{subsec:boundary-classes}. With the twist
		$(\mathbb R\oplus V_D)\otimes\mathbb C$, we deduce that each $U\subset\partial D$
		contributes $-j(U)$ by \eqref{eq:index-reverse}, since the outward
		normals of $D$ and $W$ are opposite. Summing the inequalities
		of Lemma~\ref{lem:complete-boundary-index} over $D$ we prove the claim.
		
		We take $2j(U)$ on all lifts over $\mathcal B$. We assign the
		larger index to the side whose outward normal agrees with the chosen
		normal and the smaller to the other side for each $T_i$. By \eqref{eq:index-reverse}
		and parity, we know that each pair of lifts contributes
		$\Delta_i:=|j(\widehat T_i)-2j(T_i)|\ge1$.
		
		The flat bundle $(p_*\mathcal V)|_T$ has complex rank $4d$.
		We apply the collar perturbation at $T$ with $|b_T|<1$ to make its
		shifted operator invertible, and write $I_T^{\mathrm{in}}$ for its
		inward index. Since each boundary copy over $\mathcal T$ has $d/4$
		lifts, Lemma~\ref{lem:complete-boundary-index} on $\widetilde Y$,
		\eqref{eq:index-reverse} and \eqref{eq:boundary-rank-bound} derive
		\begin{align*}
			r\le \sum_{i=1}^r\Delta_i + 2\sum_{U\in\mathcal B} j(U)
			\le \frac{4}{d} I_T^{\mathrm{in}}
			\le 16C(T,1+\|H_{T,g}\|_\infty),
		\end{align*}
		where $g$ denotes the original metric.
	\end{proof}
	
	\section{Meridian disks and knot exteriors}\label{sec:meridian}
	
	In this section, our main goal is proving Theorem~\ref{thm:relative-layers}. We write $T_i=\partial V_i$ and start the exhaustion with
	$K\subset\operatorname{int}V_0$.
	Proposition~\ref{prop:relative-meridians} will show that, for
	sufficient large $i$, a meridian disk of $V_{i+1}$ can be chosen
	to meet $T_i$ in exactly one circle. The annulus between this
	circle and the boundary of this disk determines a knot exterior
	in region between the two tori, will be described in
	Subsection~\ref{subsec:knot-exterior}.
	Finally, in Subsection~\ref{subsec:boundary-index-comparison},
	we apply
	Lemma~\ref{lem:complete-boundary-index} to compare the boundary
	indices of these regions and complete proof of Theorem~\ref{thm:relative-layers}.
	
	\subsection{Compression disks}
	
	We denote the complement in $X$ of the open balls in Theorem~\ref{thm:relative-layers} by $E$. By Van Kampen Theorem and
	Lemma~\ref{lem:cover-of-piece} (\ref{item:cover-of-piece-structure}),
	$\pi_1(X)=\pi_1(E)$ injects into the fundamental group of the
	ambient manifold. \cite[\S3.10.2(B)]{Gro23} therefore implies that $\pi_1(X)$
	contains no subgroup isomorphic to $\mathbb Z^2$.
	The loop theorem \cite[Corollary~3.3]{Hat3M} then derives a compression disk on one side of
	$T_i$.
	If there were an exterior compression disk, we could attach a
	2-handle to $V_i$ and obtain a compact domain with sphere
	boundary containing $K$, contrary to the assumption on $K$ in
	Theorem~\ref{thm:relative-layers}. Thus $T_i$ is incompressible in
	$X\setminus\operatorname{int}V_i$ and compresses in $V_i$.
	Since the boundary of an interior compression disk is
	nonseparating on $T_i$, we get a
	connected manifold with sphere boundary by cutting $V_i$ along such a disk. We cap this sphere with
	a ball to get a closed orientable manifold $P_i$ with
	\begin{align*}
		V_i\cong (S^1\times D^2)\#P_i .
	\end{align*}
	The kernel of $\pi_1(T_i)\to\pi_1(V_i)$ is generated by the
	boundary class of compression disk. We say its slope the
	\emph{meridian} of $T_i$. A \emph{longitude} is a simple closed curve
	on $T_i$ meeting a meridian such that algebraic intersection number is
	$\pm1$.
	
	For $i<j$, let $n_{ij}$ be the minimum number of intersection
	circles of $T_i$ with a properly embedded meridian disk of $V_j$
	transverse to $T_i$ and meeting it only in essential curves.
	We claim that such disks exist: if there are inessential intersection circles,
	we choose one that is innermost on $T_i$ and replace its subdisk
	in the meridian disk by a parallel copy of the disk it bounds
	on $T_i$. By repeating this operation, we remove all inessential
	circles. Moreover, $n_{ij}\ge1$. Indeed, cutting \(V_j\) along a meridian disk disjoint from \(V_i\) places \(V_i\), and hence K, inside a compact domain with spherical boundary. This also violates assumption on K in Theorem~\ref{thm:relative-layers}.

	\begin{lemma}\label{lem:relative-disk-count}
		For $h<i<j$, we have $n_{hj}\ge n_{hi}n_{ij}$.
		Let $c$ be a longitude on $T_h$. Every meridian disk of $V_i$
		meets $c$. Moreover, if an embedded disk $D\subset X$ has essential
		boundary on $T_j$ and is transverse to $T_i$ and to $T_j$ up to
		its boundary, then at least $n_{ij}$ components of
		$D\cap\operatorname{int}V_i$ meet $c$.
	\end{lemma}
	
	\begin{proof}
		We follow Schubert's disk argument
		\cite[\S9, Hilfssatz~5 and Satz~3]{Sch53}.
		Let $D_j$ be a meridian disk of $V_j$ whose intersection circles
		with $T_i$ are all essential on $T_i$.
		Since $T_i$ is incompressible in
		$X\setminus\operatorname{int}V_i$, each innermost
		intersection circle on $D_j$ bounds a disk inside $V_i$.
		Each such circle is a meridian of $T_i$, and hence so is every
		intersection circle.
		The outermost intersection circles on $D_j$ bound disjoint
		subdisks. We replace these subdisks by disjoint parallel meridian
		disks in $V_i$ with the same boundaries.
		Since the part of $D_j$ outside these subdisks lies outside $V_i$,
		the resulting meridian disk meets $T_i$ only in the original
		outermost circles. By the definition of $n_{ij}$, there are at
		least $n_{ij}$ such circles.
		Each outermost circle encloses an innermost disk, and the
		interiors of these disks are distinct components of
		$D_j\cap\operatorname{int}V_i$.
		
		To prove the inequality, we start with a meridian disk realizing
		$n_{hj}$. We remove its inessential intersection circles with
		$T_i$ using caps on $T_i$. Since these caps are disjoint from
		$T_h$, this operation does not increase the number of intersection
		circles with $T_h$.
		The preceding argument gives at least $n_{ij}$ innermost disks
		in $V_i$, each with at least $n_{hi}$ intersection circles on
		$T_h$. Thus $n_{hj}\ge n_{hi}n_{ij}$.
		If a meridian disk of $V_i$ was disjoint from $c$, we could
		remove its inessential intersection circles with $T_h$ without
		introducing intersections with $c$, since the disks bounded
		on $T_h$ are disjoint from the essential curve $c$.
		But the remaining meridians on $T_h$ must meet $c$, which is a
		contradiction. This proves the second assertion.
		
		Now we prove the last result. First we remove the intersection
		circles in the interior of $D$ that are inessential on $T_j$.
		An innermost essential circle on $D$, possibly $\partial D$,
		then bounds a meridian disk of $V_j$.
		Since the cap disks on $T_j$ are disjoint from $V_i$, passing
		to this disk does not increase the number of components inside
		$V_i$ that meet $c$.
		We next remove the inessential intersection circles with $T_i$.
		At each surgery, we push the cap to the side of $T_i$ containing
		the retained annular collar of the cutting circle.
		The cap misses $c$ and either misses $\operatorname{int}V_i$ or
		extends the single retained component incident to the collar.
		Similar to the argument in first paragraph, we derive the resulting disk has
		at least $n_{ij}$ innermost meridian disks in $V_i$.
		Each of these disks meets $c$ by the second assertion, which
		proves the last result.
	\end{proof}

	\subsection{Limits of meridian disks}
	
	\begin{proposition}\label{prop:relative-meridians}
		For all sufficient large $i$ and every $j>i$ one has $n_{ij}=1$.
	\end{proposition}
	
	\begin{proof}
		Recall that Lemma~\ref{lem:move-balls}, derives every $T_i$
		miss the balls removed from $X$.
		We then pass to the complete Riemannian cover corresponding to
		$\pi_1(E)$. In its distinguished copy of $E$, adjoining to $V_i\cap E$
		the complementary components incident to its sphere boundaries
		(Lemma~\ref{lem:cover-of-piece} (\ref{item:cover-of-piece-structure}))
		gets a closed domain $W_i$ whose boundary is $T_i$, and the interiors
		of these domains exhaust the cover.
		
		We record how to count intersections in the cover. For a compact embedded disk $D$ with boundary in $\operatorname{int}E$,
		we arrange transversality to the attaching spheres while keeping the
		disk fixed near the tori. After cutting along
		the spheres, component incident to $\partial D$ is retained and
		its other boundary circles are capped in the original balls of
		$X$. Moreover, nested circles are capped at different depths in a boundary
		collar. Thus, the resulting disk $D^*$ lies in $V_j$ whenever $D\subset W_j$. We claim that, for a longitude $c\subset T_h$
		with $h<i$, the number of components of $D^*\cap\operatorname{int}V_i$
		meeting $c$ is bounded above by corresponding number for
		$D\cap\operatorname{int}W_i$. Indeed, every retained point of $c$
		comes from $D$. In a path in $D\cap\operatorname{int}W_i$ between
		retained points, an excursion into a discarded subdisk can be
		replaced by an arc on its attaching circle. This circle lies
		entirely inside or outside $W_i$. Thus distinct components
		counted on $D^*$ came from distinct components on $D$. Similarly, we have the 
		comparison holds for parallel tori in collars missing the attaching
		spheres.
		
		A meridian disk in $V_j$ can be taken disjoint from finitely
		many removed balls in $V_j$ by Lemma~\ref{lem:move-balls} and we denote its
		boundary by $\gamma_j$. We choose a compact exhaustion
		$K_j$ of the cover with $K_j\subset\operatorname{int}W_j$, allowing
		repeated terms. A truncation of $W_j$ at a sufficient large regular
		level of a proper smooth function then includes $T_j$, $K_j$, the disk,
		and a compact connected set joining them. On the resulting compact
		component, boundary collars disjoint from $K_j$ support a conformal
		change from $g$ to $e^{2u}g$, with $u=0$ on the boundary. For the outward unit
		normal $\nu$ the new second fundamental form there is
		$\mathrm{II}_g+\nu(u)g_{\partial}$, which is positive definite if
		$\nu(u)$ is sufficient large. The curve $\gamma_j$ bounds the
		chosen meridian disk in this compact manifold with strictly
		mean-convex boundary. The Meeks--Yau theorem gives an embedded
		least-area disk $D_j$ with its interior in the interior of the
		manifold \cite[Theorems~1--2]{MY82}. Each fixed compact set lies
		in the interior of $K_j$ for all large $j$, so there $D_j$ is stable
		minimal for the original metric. Its boundary escapes every compact set.
		
		We claim that every $D_j$, $j>0$, meets a fixed longitude $c\subset T_0$. In fact,
		cutting $D_j$ along the attaching spheres and capping in the removed
		balls gives a meridian disk of $V_j$, which meets $c$ by
		Lemma~\ref{lem:relative-disk-count}; the caps are disjoint from $c$. Schoen's
		interior curvature estimate and lamination compactness therefore
		give, after passage to a subsequence, a nonempty minimal lamination
		$\mathcal L$ of the cover \cite[Theorem~3]{Sch83},
		\cite[Proposition~B.1]{CM04}, as in \cite[\S5]{Wan24a}.
		On individual graphical sheets the minimal surface equation gives
		smooth interior convergence. The leaves are complete. Indeed, a
		finite-length path has a limit in the complete ambient manifold.
		The support is closed, and the end of the path stays in one plaque
		of a lamination chart about that limit. For a leaf $L$, we let
		$\widehat L$ denote $L$ if it is 2-sided and its
		2-sided double cover otherwise. For a limit leaf or an isolated
		leaf of multiplicity greater than one, the local graphical argument
		in \cite[Lemma~4.1]{MPR16} derives stability of $\widehat L$.
		In the case of multiplicity one, each compact subdomain of an isolated leaf
		lifts graphically to the disks. We deduce that the leaf is orientable, since
		M\"obius band cannot embed in a disk, and stability passes to the
		limit.
		
		If $\widehat L$ is compact, we know $\chi(\widehat L)>0$ by the stability inequality with test function one and the Gauss equation.
		Then $L$ is a sphere or a projective plane. In a tubular neighborhood, we
		pass to the normal double cover in the latter case. In the product of the tube with
		$\{0\}\cup\{1/j:j\ge1\}$ we place the limiting lamination at height
		zero and the lifted disk pieces at height $1/j$. Notice that these pieces have
		no boundary in the tube for large $j$ and their union is a lamination
		near the central sphere. We take the graphical sheets over a small coordinate disk in
		$\widehat L$ as plaques, labelled by their value at the center and
		their height. By smooth convergence, we see that these charts remain
		continuous at height zero. Since $\widehat L\times{0}$ is a sphere
		with trivial holonomy, we apply Reeb stability
		\cite[Theorem~2.2]{AlBr22} to obtain a product neighborhood of
		spherical leaves. Some approximating sheet meets this neighborhood,
		so we find a spherical leaf $S_j$ at height $1/j$ and projection $S_j\to\operatorname{int}D_j$ is a local
		diffeomorphism. But its image is compact and open, hence all of
		$\operatorname{int}D_j$, which is not compact. We deduce that
		$\widehat L$ is noncompact. From \cite[Theorem~2, p.~211]{SY82} in Schoen and Yau's lecture note about stable surface
		theorem, we derive that $\widehat L$
		is conformally a plane. If the cover $\widehat L\to L$ were
		nontrivial, $\pi_1(L)$ would have order two, impossible for a
		noncompact surface. Thus $L=\widehat L$. By Wang's theorem
		\cite[Theorem~5.5 and Appendix~B]{Wan24b}, we obtain $L$ is properly embedded
		and
		\begin{equation}\label{eq:plane-area-bound}
			\int_L R_g\,dA\le4\pi .
		\end{equation}
		
		We take $r>0$ and a compact neighborhood
		$U\subset\operatorname{int}W_1$ of $c$ such that
		$B_g(p,2r)\subset U$ for every $p\in c$.
		For $k>1$, we take disjoint collars of $T_1$ and $T_k$
		that avoid $U$ and the attaching spheres.
		Suppose that a parallel $T'_k$ in the collar of $T_k$ meets a leaf $L$
		transversely, with an intersection circle $\gamma$ essential in $T'_k$.
		Since $L$ is a plane, $\gamma$ bounds a disk $D\subset L$.
		In the collar of $T_1$, we choose a parallel $T'1$ transverse to $D$.
		After cutting along the attaching spheres and capping in the removed
		balls, we apply Lemma~\ref{lem:relative-disk-count} with
		$(h,i,j)=(0,1,k)$, and thus we obtain at least $n_{1k}$ components of the
		original disk $D$ inside $T'1$ that meet $c$.
		For each such component $E$, we pick $p\in E\cap c$.
		Since $\partial E$ lies outside $U$, we deduce from local area
		monotonicity that $\operatorname{area}(E\cap B_g(p,r))\ge a$,
		where $a>0$ is independent of $k$ and $E$.
		By Summing over these disjoint components and 
		\eqref{eq:plane-area-bound}, we get 
		\[
		n_{1k}\cdot a\cdot \min_U R_g\le 4\pi.
		\]

		Suppose $n_{1k}\cdot a\cdot\min_U R_g>4\pi$.
		We then deduce from the preceding estimate that every transverse
		intersection circle between a leaf and a parallel of $T_k$ in its
		collar is inessential on that torus. Now we follow Wang's covering
		argument, see \cite[\S6.4]{Wan24a} and \cite[Lemma~7.2]{Wan24b}.
		We fix a compact torus collar $C$ inside the collar of $T_k$.
		For $p\in C\cap|\mathcal L|$, let $L_p$ be the leaf through $p$.
		By properness, we take a compact disk $A\subset L_p$ with
		$C\cap L_p\subset\operatorname{int}A$. Then a closed normal tube
		over $A$ whose fibers over $\partial A$ miss $C$.
		Now We apply Reeb stability \cite[Theorem~2.2]{AlBr22}
		on a slightly larger open disk containing $A$, whose holonomy is
		trivial to get a product neighborhood.
		We cover $A$
		by finitely many graphical disks in the larger disk and shrink
		the transversal at $p$ until the continued sheets stay in the tube
		over each disk, in order to represent its plaques as normal graphs over $A$.  We have the local graphs
		agree on overlaps because of trivial holonomy. Therefore, 
		we could pick a short closed normal interval $I$ about $p$
		whose intersection with $|\mathcal L|$ parametrizes graphs over $A$.
		This intersection is compact, so it has first and last points,
		whose graphs may coincide.
		Thus the region between these graphs over $A$
		contains a relative neighborhood of $p$ in $|\mathcal L|$.
		Moreover, the region lies in the normal tube, which is a ball and
		its lateral boundary over $\partial A$ misses $C$ by our choice
		of tube, so the frontier of the region within $C$ lies in the two graphs.
		
		Finitely many such regions cover $C\cap|\mathcal L|$, and obviously, we may take an interior
		parallel $T'$, which is transverse to their finitely many bounding
		leaves. By properness, these leaves meet $T'$ in finitely many circles,
		all inessential by our assumption and the area estimate. We remove the maximal closed disks bounded by these circles to obtain
		a connected surface $F\subset T'$ containing a longitude $\lambda$.
		Since the frontiers within $C$ lie on the bounding leaves,
		$F$ misses them.
		We claim that no ball contains $\lambda$. Otherwise, the ball lies
		in $\operatorname{int}W_m$ for some $m>k$, and we can isotope a disk
		$\Delta\subset W_m$ with meridional boundary on $T_m$ off the ball.
		The disk comparison, however, forces $\Delta$ to meet $\lambda$, which is
		a contradiction.
		If $F$ met a taken region, its connectedness and avoidance of the
		frontier would force $F$ into that region, placing $\lambda$ in a ball.
		Thus $F$ misses every taken region.
		Since these regions cover $C\cap|\mathcal L|$, we get that
		$\lambda$ misses the lamination.
		By local convergence, we deduce that $D_j\cap\lambda=\varnothing$
		for all large $j$ in the subsequence.
		We now cap $D_j$ across the attaching spheres and obtain a meridian
		disk of $V_j$ still disjoint from the longitude $\lambda\subset T'$, which
		contradicts to Lemma~\ref{lem:relative-disk-count}.
		
		Recall that the positive integers $n_{1k}$ are bounded and nondecreasing by
		Lemma~\ref{lem:relative-disk-count}. If $n_{1k}$ is constant, Lemma~\ref{lem:relative-disk-count} then also derives $n_{ij}=1$ for every pair of subsequent indices.
	\end{proof}
	
	\subsection{The knot exterior between two tori}\label{subsec:knot-exterior}
	
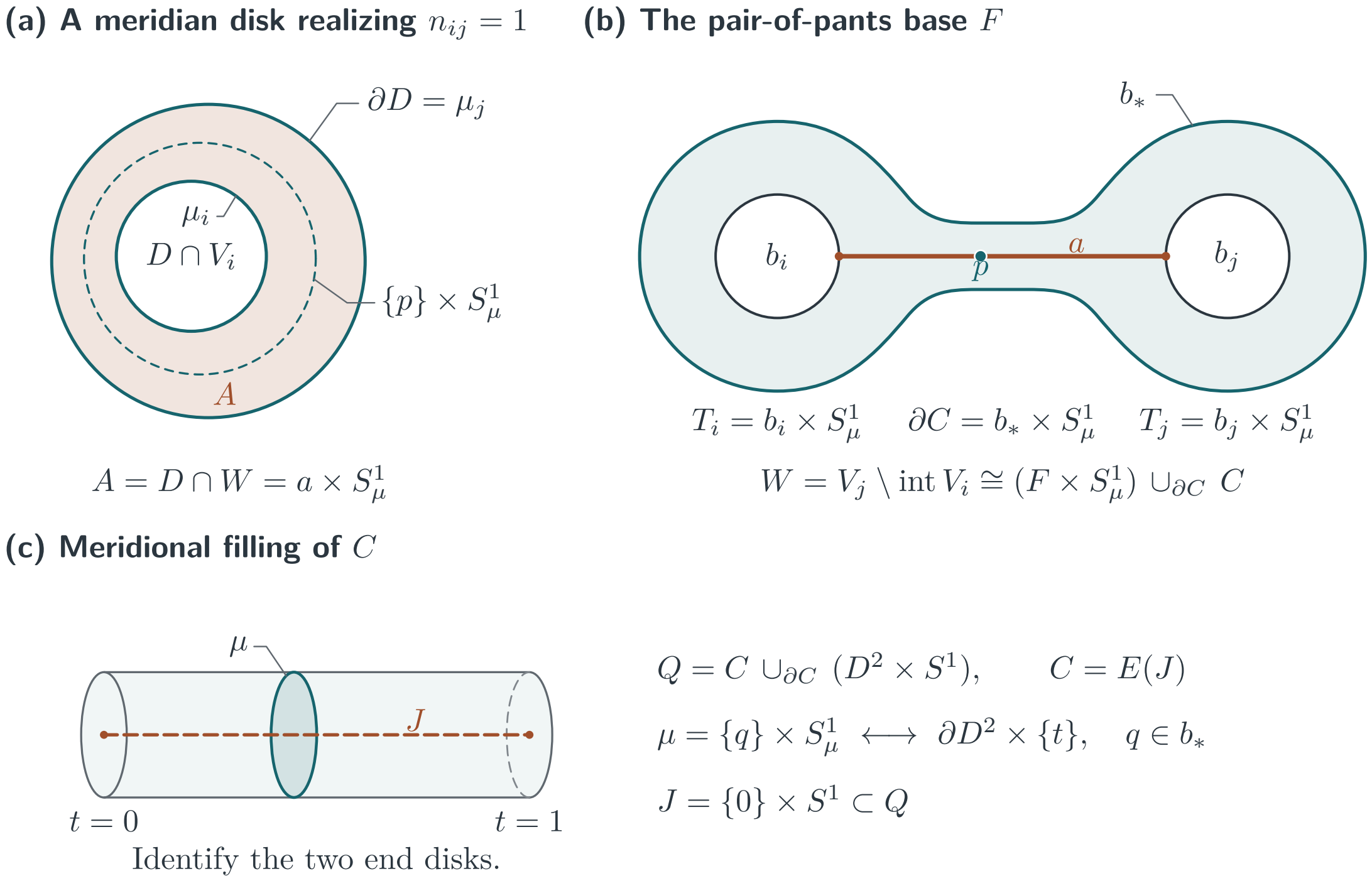
\begin{figure}[htbp]
		\centering
		\begin{tikzpicture}[
			x=1cm,y=1cm,line cap=round,line join=round,
			every node/.style={font=\fontsize{9.5}{11.5}\selectfont,
				text=knotInk,inner sep=1pt},
			panel/.style={font=\sffamily\bfseries\fontsize{9.5}{11.5}\selectfont,
				anchor=base west,inner sep=0pt},
			guide/.style={draw=knotInk!75,line width=.45pt}]
			\definecolor{knotInk}{RGB}{43,54,63}
			\definecolor{knotTeal}{RGB}{22,100,109}
			\definecolor{knotRust}{RGB}{160,79,43}
			\path (0,0) rectangle (14.90,5.14);
			
			\node[panel] at (.06,4.92) {(a) A meridian disk realizing $n_{ij}=1$};
			\node[panel] at (6.15,4.92) {(b) The pair-of-pants base $F$};
			
			% This is an intrinsic picture of D. Both marked circles are meridians.
			\filldraw[fill=knotRust!15,draw=knotTeal,line width=.95pt]
			(2.22,2.49) circle[radius=1.65];
			\filldraw[fill=white,draw=knotTeal,line width=.95pt]
			(2.04,2.54) circle[radius=.79];
			% One interior circle fiber over a marked point of the base arc.
			\draw[draw=knotTeal,dash pattern=on 2.5pt off 2pt,line width=.63pt]
			(2.13,2.515) circle[radius=1.22];
			\node at (2.04,2.54) {$D\cap V_i$};
			\node[text=knotRust] at (2.39,1.09) {$A$};
			\draw[guide] (3.28,3.75) -- (3.57,4.15) -- (3.80,4.15);
			\node[anchor=west] at (3.85,4.15) {$\partial D=\mu_j$};
			\draw[guide] (2.51,3.175) -- (2.38,2.96) -- (2.31,2.96);
			\node[anchor=east] at (2.29,2.96) {$\mu_i$};
			\draw[guide] (3.33,2.30) -- (3.68,2.05) -- (3.97,2.05);
			\node[anchor=west] at (3.99,2.05) {$\{p\}\times S^1_\mu$};
			\node at (2.55,.14) {$A=D\cap W=a\times S^1_{\mu}$};
			
			% Two collar annuli connected by a band. Their two inner rims are
			% b_i and b_j. The continuous outside rim is the NEW boundary b_*.
			\path[fill=knotTeal!10,draw=knotTeal,line width=.95pt]
			(6.76,2.54)
			.. controls (6.76,3.36) and (7.41,3.96) .. (8.21,3.96)
			.. controls (8.90,3.96) and (9.25,3.56) .. (9.58,3.17)
			.. controls (9.79,2.92) and (9.99,2.89) .. (10.31,2.89)
			-- (10.85,2.89)
			.. controls (11.17,2.89) and (11.37,2.92) .. (11.58,3.17)
			.. controls (11.91,3.56) and (12.26,3.96) .. (12.95,3.96)
			.. controls (13.75,3.96) and (14.40,3.36) .. (14.40,2.54)
			.. controls (14.40,1.72) and (13.75,1.12) .. (12.95,1.12)
			.. controls (12.26,1.12) and (11.91,1.52) .. (11.58,1.91)
			.. controls (11.37,2.16) and (11.17,2.19) .. (10.85,2.19)
			-- (10.31,2.19)
			.. controls (9.99,2.19) and (9.79,2.16) .. (9.58,1.91)
			.. controls (9.25,1.52) and (8.90,1.12) .. (8.21,1.12)
			.. controls (7.41,1.12) and (6.76,1.72) .. cycle;
			\foreach \xc/\rim in {8.21/i,12.95/j}{
				\filldraw[fill=white,draw=knotInk,line width=.75pt]
				(\xc,2.54) circle[radius=.65];
				\node at (\xc,2.54) {$b_{\rim}$};
				\node at (\xc,.78) {$T_{\rim}=b_{\rim}\times S^1_{\mu}$};
			}
			
			% The arc has one endpoint on each old rim. Its entire inverse
			% image under F x S^1 -> F is the marked meridional annulus A.
			\draw[draw=knotRust,line width=1.35pt] (8.86,2.54) -- (12.30,2.54);
			\fill[knotRust] (8.86,2.54) circle[radius=1.3pt];
			\fill[knotRust] (12.30,2.54) circle[radius=1.3pt];
			\node[text=knotRust,anchor=south] at (11.36,2.54) {$a$};
			\filldraw[fill=knotTeal,draw=white,line width=.5pt]
			(10.35,2.54) circle[radius=1.8pt];
			\node[text=knotTeal,anchor=north] at (10.35,2.53) {$p$};
			
			\draw[guide] (12.58,3.92) -- (12.37,4.24) -- (12.20,4.24);
			\node[anchor=east] at (12.15,4.24) {$b_*$};
			\node at (10.58,.78) {$\partial C=b_*\times S^1_{\mu}$};
			\node at (10.58,.14)
			{$W=V_j\setminus\operatorname{int}V_i
				\cong(F\times S^1_{\mu})\,\cup_{\partial C}\,C$};
			
			% A fundamental domain for the solid torus that is attached to C.
			% Its end disks are identified. Its lateral surface is the gluing torus.
			\begin{scope}[shift={(0,-3.87)}]
				\node[panel] at (.06,3.24) {(c) Meridional filling of $C$};
				\begin{scope}[shift={(.10,.02)}]
					\def\tubeLeft{1.02}
					\def\tubeRight{5.50}
					\def\tubeMid{3.02}
					\def\axisHeight{1.35}
					\def\tubeOutline{%
						(\tubeLeft,2.01) -- (\tubeRight,2.01)
						arc[start angle=90,end angle=-90,x radius=.24,y radius=.66]
						-- (\tubeLeft,.69)
						arc[start angle=270,end angle=90,x radius=.24,y radius=.66] -- cycle}
					\path[fill=knotTeal!6] \tubeOutline;
					\draw[draw=knotInk!75,line width=.62pt]
					(\tubeLeft,2.01) -- (\tubeRight,2.01)
					(\tubeLeft,.69) -- (\tubeRight,.69);
					\draw[draw=knotInk!75,line width=.62pt]
					(\tubeLeft,\axisHeight) ellipse[x radius=.24,y radius=.66];
					\draw[draw=knotInk!75,line width=.62pt]
					(\tubeRight,2.01)
					arc[start angle=90,end angle=-90,x radius=.24,y radius=.66];
					\draw[draw=knotInk!60,line width=.52pt,densely dashed]
					(\tubeRight,.69)
					arc[start angle=-90,end angle=-270,x radius=.24,y radius=.66];
					\filldraw[fill=knotTeal!19,draw=knotTeal,line width=.85pt]
					(\tubeMid,\axisHeight) ellipse[x radius=.24,y radius=.66];
					\draw[draw=knotRust,line width=1pt,dash pattern=on 4pt off 2pt]
					(\tubeLeft,\axisHeight) -- (\tubeRight,\axisHeight);
					\foreach \x in {\tubeLeft,\tubeRight}
					\fill[knotRust] (\x,\axisHeight) circle[radius=1.2pt];
					\draw[guide] (2.94,1.97) -- (2.73,2.28) -- (2.60,2.28);
					\node[anchor=east] at (2.58,2.28) {$\mu$};
					\node[text=knotRust,anchor=south] at (4.30,1.35) {$J$};
					\node at (\tubeLeft,.44) {$t=0$};
					\node at (\tubeRight,.44) {$t=1$};
					\node at (3.26,.02) {Identify the two end disks.};
				\end{scope}
				\node[anchor=west] at (6.90,2.06)
				{$Q=C\,\cup_{\partial C}\,(D^2\times S^1),\qquad C=E(J)$};
				\node[anchor=west] at (6.90,1.35)
				{$\mu=\{q\}\times S^1_\mu\ \longleftrightarrow\ \partial D^2\times\{t\},
					\quad q\in b_*$};
				\node[anchor=west] at (6.90,.66)
				{$J=\{0\}\times S^1\subset Q$};
			\end{scope}
			
		\end{tikzpicture}
		\caption{The dashed circle in $A$ is the fiber over $p\in a$, and the third boundary circle $b_*$ of the pair of pants has preimage $\partial C$.}
		\label{fig:meridian-knot-exterior}
	\end{figure}

	Suppose $n_{ij}=1$ and put $W=V_j\setminus\operatorname{int}V_i$.
	We pick a meridian disk attaining the minimum and its intersection
	with $W$ is an annulus joining the two meridians.
	We identify a regular neighborhood of this annulus and the two tori
	with $F\times S^1$, where $F$ is a pair of pants.
	In fact, we fiber the torus collars by meridians and extend the fibers
	across the annulus; the resulting oriented circle bundle over $F$
	is trivial. Let $\mu$ denote the fiber and $C$ the closure of
	the complement of this neighborhood in the region between the tori.
	The third boundary torus of $F\times S^1$ is the entire boundary
	of $C$, and $C$ is connected.
	We now fill $C$ along $\mu$ and obtain a closed orientable
	manifold $Q$ with a knot $J\subset Q$, which is the core of the filling solid
	torus. By construction, $C=E(J)$ is the knot exterior.
	Figure~\ref{fig:meridian-knot-exterior} shows how the meridian annulus projects to an arc in $F$ and how filling $C$ along $\mu$ produces the knot $J$.
	
	We fix a framing longitude $\ell$ on $\partial E(J)$.
	With suitable orientations and base paths, we deduce that
	\begin{equation}\label{eq:torus-region-group}
		\begin{aligned}
			\pi_1(W)&=\langle\pi_1(C),z\mid[z,\mu]=1\rangle,\\
			(\mu_j,\lambda_j)&=(\mu,z),&
			(\mu_i,\lambda_i)&=(\mu,\ell z),
		\end{aligned}
	\end{equation}
	where $(\mu_s,\lambda_s)$ is a meridian--longitude basis on $T_s$.
	If join two consecutive regions, we first isotope the annuli
	such that their common meridian boundaries agree.
	The part of the intermediate torus remaining in the combined knot
	exterior is then a separating annulus.
	Under meridional filling, we cap this annulus with two disks
	and obtain a sphere meeting the new core twice.
	This sphere exhibits the knot pair for the union as the connected
	sum of the original pairs.
	
	If $J$ bounds an embedded disk in $Q$, we enclose the disk
	in a ball containing $J$ as an unknot.
	The knot exterior is therefore the connected sum of a solid torus
	and $Q$. The meridian of the solid torus summand has intersection
	number $\pm1$ with $\mu$. Therefore
	we can fill the third boundary of $F\times S^1$ with
	this solid torus and extend the circle fibration over an annulus.
	We deduce that $W\cong(T^2\times[0,1])\# Q$.
	
	\begin{lemma}\label{lem:closed-form}
		A closed connected orientable 3-manifold with virtually free
		fundamental group is a finite connected sum of spherical space
		forms and copies of $S^2\times S^1$. In particular this holds if
		its fundamental group embeds in that of a complete oriented
		3-manifold of positive scalar curvature without boundary.
	\end{lemma}
	
	\begin{proof}
		It follow from transferring to a free subgroup of finite index that
		$H_3(\pi_1(P);\mathbb Q)=0$ for the closed manifold $P$. Applying
		the characterization of rationally inessential 3-manifolds
		\cite[Theorem~5]{Kotschick17}, we derive the first result. The last assertion follows from \cite[\S3.10.2(B)]{Gro23}.
	\end{proof}
	
	To apply the lemma to $Q$, glue $V_i$ to $W$ in
	\eqref{eq:torus-region-group}. This kills $\mu$ and identifies
	the solid-torus generator of $V_i$ with $\ell z$. It follows that
	\begin{align*}
		\pi_1(V_j)\cong\pi_1(P_i)*\pi_1(Q)*\langle z\rangle .
	\end{align*}
	The image of $\pi_1(T_j)$ is generated by $z$. Hence projection
	to $\pi_1(Q)$ extends over $X$ by the trivial homomorphism on the
	exterior of $V_j$. This exhibits $\pi_1(Q)$ as a retract of
	$\pi_1(X)$. We also record that $\mu$ has infinite order in
	$\pi_1(C)$, since its image in the exterior of $V_i$ is a meridian
	on the incompressible torus $T_i$.
	
	\subsection{Finite quotients of knot groups}
	
	Let $A$ be a link in a closed orientable 3-manifold $Q$, and
	write $E_A$ for its exterior. To assign order $4$ to the
	meridians, we pass to the quotient
	\[
	\pi_1^{\mathrm{orb}}(Q,A;4)
	=
	\pi_1(E_A)/
	\langle\!\langle\mu^4:\mu\text{ a meridian}\rangle\!\rangle.
	\]
	For a component $J$ of $A$, a normal framing determines
	a push-off of $J$ on $\partial\nu J$. We call such a curve
	a framing longitude of $J$. Then for this quotient group $\pi_1^{\mathrm{orb}}(Q,A;4)$, we claim the following properties:
	
	\begin{lemma}\label{lem:peripheral-quotient}
		Let $Q$ be connected, with each component of $A$ null-homotopic
		in $Q$. The group $\Gamma=\pi_1^{\mathrm{orb}}(Q,A;4)$ is
		residually finite, and its meridians have order exactly $4$. Moreover, a component $J$ bounds an embedded disk in
		$Q\setminus(A\setminus J)$ whenever the image of one of its
		framing longitudes in $\Gamma$ is a power of the meridian
		of $J$.
	\end{lemma}
	
	\begin{proof}
		For the empty link the assertion reduces to the residual
		finiteness of $\pi_1(Q)$
		\cite[\S3.2, (C.29)]{AFW15}.
		We take $A$ to be nonempty from now on and fix an orientation
		on each of its components.
		As $A$ is null-homologous, we can choose a Seifert surface
		for it. Intersection with this surface, taken modulo $4$,
		defines a homomorphism onto $\mathbb Z/4$ which sends
		each positive meridian to $1$. In particular, every meridian
		has order exactly $4$ in $\Gamma$.
		The corresponding cyclic branched cover is a manifold cover
		of the orbifold $\mathcal O=(Q,A;4)$.
		It follows from the residual finiteness of compact 3-manifold
		groups \cite[\S3.2, (C.29)]{AFW15} that the fundamental group
		of this cover is residually finite. By taking finite-index
		cores, we conclude that $\Gamma$ itself is residually finite.
		
		We first prove the assertion about the longitude under the
		assumption that $\mathcal O$ is irreducible.
		Write $\mu$ and $\ell$ for the meridian and the framing
		longitude of $J$, respectively, and put
		$C_4=\langle\mu\rangle$.
		In the universal orbifold cover, the stabilizer of a lift
		of $J$ is the peripheral image $P$ of
		$\langle\mu,\ell\rangle$. The covering of $J$ induced on
		this lift has deck group $P/C_4$.
		Now suppose that $\ell\in C_4$. Then $P=C_4$, and the
		lift in question is a circle mapping homeomorphically
		onto $J$. Moreover, $C_4$ fixes this circle pointwise.
		Were $\Gamma$ infinite, the universal orbifold cover
		would be a contractible manifold
		\cite[Corollary~3.22]{BMP03}.
		The fixed point set of the involution $\mu^2$ would then
		be a smooth one-dimensional manifold having the lifted
		circle as one of its components. But Smith theory requires
		this fixed point set to be mod-$2$ acyclic
		\cite[Ch.~III, Theorem~7.11]{Bredon}.
		This is impossible in the presence of a circle component.
		
		It remains, in the irreducible case, to consider a finite
		group $\Gamma$. Since $\pi_1(Q)$ is a quotient of $\Gamma$,
		it too is finite. We pass to the ordinary universal cover
		$S^3$ of $Q$ and write $A'$ for the inverse image of $A$.
		The orbifold group associated with $(S^3,A';4)$ is again
		finite, being a subgroup of $\Gamma$.
		Dunbar's classification \cite{Dunbar88}, as presented in
		\cite[Theorem~3.1 and Table~4]{HS17}, leaves three
		possibilities for $A'$, up to reflection: the unknot,
		the Hopf link and the trefoil.
		The peripheral image has order $16$ for the trefoil,
		whereas for either component of the Hopf link it is
		isomorphic to $(\mathbb Z/4)^2$; see
		\cite[Table~3]{HS17}.
		Recall that $J$ is null-homotopic in $Q$.
		Both its meridian and its longitude therefore lift unchanged
		to the peripheral curves of any lift of $J$.
		For such a lift, the peripheral image must have order $4$,
		since $\ell\in\langle\mu\rangle$.
		Of the three possibilities listed above, only the unknot
		has this property. On the other hand, the inverse image of
		$J$ has $|\pi_1(Q)|$ components. We must therefore have
		$\pi_1(Q)=1$ and $A=J$, so that $J$ is an unknot in $Q=S^3$.
		
		We now remove the irreducibility assumption.
		As $\mathcal O$ has a manifold cover, it contains no bad
		2-suborbifold. We apply the spherical decomposition theorem
		\cite[Theorem~3.2]{BMP03}, cutting $\mathcal O$ along a
		spherical system and capping the resulting boundary
		components to obtain irreducible orbifolds.
		All the cone orders are $4$; hence the underlying sphere of
		each cutting suborbifold meets $A$ in either zero or two
		points. In the latter case both points belong to the same
		component, and their intersection signs are opposite.
		Indeed, the algebraic intersection number of the sphere
		with each component of $A$ is zero.
		
		We check that the null-homotopy assumption is preserved
		under cutting and capping. Now we consider a cut through a
		component $J$, and denote by $J_1$ and $J_2$ the knots
		obtained by taking the two arcs with the trivial arcs
		in the capping balls.
		We suppose first that the sphere separates. The fundamental group of the uncut manifold is
		the free product of the fundamental groups of the two
		capped manifolds by Van Kampen's
		theorem. With base paths picked through the
		sphere, we could write $[J]=[J_1][J_2]$. If the sphere is nonseparating, we denote the capped
		manifold by $Q'$ and take $t$ to be the additional
		generator of $\pi_1(Q')*\langle t\rangle$. In this case
		the corresponding expression is
		\[
		[J]=t[J_1]t^{-1}[J_2].
		\]
		Recall that $[J]=1$. Inspection of these two words in
		their respective free products derives that
		$[J_1]=[J_2]=1$. As for a component disjoint from the
		sphere, its homotopy class lies, up to conjugacy, in one
		of the free factors and must already be trivial there.
		We may repeat the argument, one sphere at a time.
		In particular, the null-homotopy hypothesis of the lemma
		holds in every capped piece.
		
		We must also keep track of the longitude of $J$ during
		this process. The edge group associated with a cutting
		sphere is trivial if the sphere misses the link, and
		is cyclic of order $4$ otherwise. In the latter case
		the edge homomorphisms take its generator to meridians
		of order $4$, so both homomorphisms are injective.
		The vertex groups thus embed in the original orbifold
		group. This takes care of the peripheral relation
		when the cutting sphere is disjoint from $J$.
		
		For a sphere meeting $J$, we choose the base paths
		and the normal framings near the cutting sphere. The two expressions
		for the original longitude are $\ell_1\ell_2$ and $t\ell_1t^{-1}\ell_2$ Up to meridian powers. Our assumption on
		the longitude brings the corresponding word in the
		meridional edge group. Then the normal form
		theorem \cite[Ch.~I, \S5]{Serre80} derives that that both $\ell_1$
		and $\ell_2$ are powers of their respective meridians.
		We can now use the irreducible case in each of the
		capped pieces. Every knot into which $J$ has been
		split bounds an embedded disk disjoint from the remaining
		link components.
		
		In order to recover a disk bounded by $J$, we undo the cuts
		in the opposite order. There is a small point concerning
		the position of the spanning disks in the capping
		balls. First, if a capped piece contains several of
		these disks, we make them pairwise disjoint.
		Their boundaries are disjoint and miss the interiors
		of the other disks. Hence, after a perturbation, the
		only intersections to remove are circles, and we
		remove them by the usual innermost-circle surgery.
		
		Now we consider a capping ball containing a trivial arc
		belonging to the boundary of one of our disks.
		Choose a point in the interior of the arc. By an isotopy
		of pairs we may shrink the ball towards this point, arranging
		that its intersection with the disk is a half disk.
		The other disks can be avoided in doing so.
		For a marked ball belonging to a different link
		component, the situation is simpler. Actually, its arc is already
		disjoint from all the disks.
		We may shrink such a ball away from the disks, and move
		the unmarked balls off the disks as well.
		
		When the cut was made through $J$, removing the two
		cap balls leaves an arc on the boundary of each
		of the truncated disks, lying on the cutting sphere.
		We match these arcs by an isotopy of the sphere fixing
		their endpoints, and join the two disks along the
		identified arc. After smoothing the corners, we have
		an embedded spanning disk for the rejoined component.
		No new intersections with the other link components
		are introduced. Proceeding through all the cuts in
		this manner, we obtain a disk bounded by $J$ in
		$Q\setminus(A\setminus J)$, as desired.
	\end{proof}
	
	We apply Lemma \ref{lem:peripheral-quotient} to a knot $J\subset Q$ whose meridian is
	nontrivial in $\pi_1(E(J))$. Notice that a sphere meeting $J$ once would derive
	a meridian disk in the exterior, by removing a small open disk
	about that intersection. Thus we deduce that $(Q,J;4)$ has no bad 2-suborbifold.
	By \cite[Corollary~1.3]{BLP05} it has a finite manifold cover.
	Its group is residually finite and its meridian has order four.
	If $\ell\in\langle\mu\rangle$ in this group, meridional filling
	gives $[J]=1$ in $\pi_1(Q)$. 
	Then we obtain a spanning disk by Lemma~\ref{lem:peripheral-quotient}. Conversely, a spanning disk supplies
	a framing longitude trivial in the exterior group.
	
	We suppose a connected sum of such knots has exactly two summands
	which do not bound disks, then its orbifold group is an iterated
	amalgam along $C_4$. Obviously, the longitudes of summands bounding disks
	contribute only meridian powers, and the other two longitudes lie
	outside $C_4$ in distinct factors. Their product is cyclically
	reduced of length two, so we derive that no positive power of the composite
	longitude $\ell$ lies in $C_4$. This conclusion is unchanged by a
	change of framing, since $\ell$ commutes with $\mu$. The composite
	meridian has order four in the amalgam and in particular is
	nontrivial in the exterior. By the preceding paragraph the
	composite orbifold group is residually finite. For each $N$ it has
	a finite quotient in which $\mu$ still has order four and
	$\ell^k\notin C_4$ for $1\le k\le N$. 
	
	We shall also need a representation whose dimension is independent
	of the knot exterior.
	
	\begin{lemma}\label{lem:meridian-representation}
		Let $C$ be a compact connected orientable 3-manifold with one
		torus boundary component and no other boundary. If a primitive
		boundary curve $\mu$ has infinite order in $\pi_1(C)$, there is a $8$-dimensional
		unitary representation in which $\mu$ has all
		four fourth roots of unity as eigenvalues, each with multiplicity two.
	\end{lemma}
	
	\begin{proof}
		We take the prime summand $N$ containing $\partial C$ and use the
		trivial representation on the other summands. If $\partial N$
		compresses, $N$ is a solid torus. The class of $\mu$ is a nonzero
		power of a generator, so a unitary root of the specified diagonal
		matrix gives the required representation.
		
		Otherwise attach $F\times S^1$, for $F$ a once-punctured torus,
		to $N$, identifying the circle fiber with $\mu$. This is the
		closure used by Kronheimer and Mrowka
		\cite[Lemma~5.2 and Definition~7.13]{KM10}, also described in
		\cite[proof of Theorem~4.3]{SZ22}.
		The glued torus is incompressible on both sides. The resulting
		closed orientable manifold $Y$ is irreducible and contains a
		$\mathbb Z^2$ subgroup. Choose curves $a,b$ in the interior of
		$F$ meeting once. By \cite[Theorem~3]{KM04} there is a flat
		$\mathrm{SO}(3)$ bundle on $Y$ whose second Stiefel--Whitney class
		is Poincar\'e dual modulo two to $b\times\{1\}$. Its evaluation
		on $a\times S^1$ is one. Therefore lifts to $\mathrm{SU}(2)$ of
		the commuting holonomies along $a$ and the fiber anticommute.
		The lifted fiber holonomy is conjugate to its negative and hence
		has eigenvalues $i,-i$. The obstruction class restricts to zero
		on $N$ since the dual curve misses it, so the flat bundle lifts
		there to a flat $\mathrm{SU}(2)$ bundle. For the resulting
		2-dimensional representation $U$, take
		$\operatorname{End}(U)\oplus U\oplus U$. On $\operatorname{End}(U)$
		the eigenvalues are $1,1,-1,-1$, as required.
	\end{proof}
	
	\subsection{Comparison of the boundary indices}\label{subsec:boundary-index-comparison}
	
	\begin{proof}[Proof of Theorem~\ref{thm:relative-layers}]
		We may start with
		$n_{ij}=1$ for all $j>i$ thanks to Proposition~\ref{prop:relative-meridians}. First we write $J_j\subset Q_j$ for the knot
		between $T_j$ and $T_{j+1}$ and $G_j=\pi_1(E(J_j))$. In a
		meridian--longitude basis, we may wirte the inner and outer peripheral pairs in
		\eqref{eq:torus-region-group} as $(\mu,\ell_j z)$ and $(\mu,z)$, and obviously
		the annuli identify the successive meridian slopes.
		
		We work in the complete Riemannian cover of the ambient manifold
		corresponding to the subgroup $\pi_1(E)$, where $E\subset X$ is the
		complement of the removed open balls, as in
		Proposition~\ref{prop:relative-meridians} and we fix a spin structure on this cover.
		The map of Lemma~\ref{lem:cover-of-piece}(\ref{item:cover-of-piece-map})
		takes each region between
		two tori and each entire exterior to the corresponding subset of $X$.
		It is the identity near the tori, so representations of the regions
		in $X$ pull back with the same boundary holonomies.
		
		Use the normal out of $W_i$ and denote the index of
		Section~\ref{subsec:dirac-characters} on $T_i$ by $F_{i,r}(t)$
		for character coordinates $(r/4,t)$ relative to the odd spin
		structure, $0\le r<4$. Apply the collar perturbation from
		Subsection~\ref{subsec:dirac-characters} so that the shifted operators
		are invertible at the four real characters and almost everywhere on
		each character circle $\{(r/4,t):t\in\mathbb R/\mathbb Z\}$,
		$0\le r<4$. For a flat bundle on the region from $T_i$ to
		$T_j$, Lemma~\ref{lem:complete-boundary-index} bounds the sum of
		the outer boundary indices by the sum of the inner boundary
		indices, provided the boundary characters avoid the exceptional
		sets. Lemma~\ref{lem:complete-boundary-index}
		and the normal-reversal identity \eqref{eq:index-reverse} make the
		boundary-index sum nonnegative for the chosen normal out of $W_i$ if we apply them to the exterior of $W_i$.
		
		Let
		\begin{align*}
			S_i=\sum_{r=0}^3\operatorname*{ess\,sup}_{t}F_{i,r}(t),
			\qquad
			A_i=\sum_{r=0}^3\int F_{i,r}(t)\,dt,
			\qquad
			L_i=\sum_{r=0}^3\operatorname*{ess\,inf}_{t}F_{i,r}(t).
		\end{align*}
		Obviously, these numbers are finite, and a change of spin structure translates
		the characters by a half-period. Also notice that the change of peripheral basis
		preserving the meridian slope permutes the four circles and
		reparametrizes each by $t\mapsto\pm t+c_r$. Thus the sums are
		independent of both choices. On $r=0$ the indices near $t=0$ and
		$t=1/2$ have opposite parity by Section~\ref{subsec:dirac-characters}. We will dirive that $S_i-L_i\ge1$ in what follows.
		
		We first show that $L_i\ge0$. For every $j\ge i$, we derive
		a representation of $G_j$ whose meridian image can be conjugated to a
		fixed matrix $h$ thanks to Lemma~\ref{lem:meridian-representation}. For a desired inner longitude matrix $D$
		commuting with $h$, we set $\rho(z)=\rho(\ell_j)^{-1}D$, the resulting
		outer longitude matrix commutes with $h$. We then extend the representation
		inductively, expressing each new peripheral pair in the basis of
		the next region. A change of meridian orientation is accommodated
		by conjugating $h^{-1}$ to $h$.
		Van Kampen's theorem gives a representation on the entire exterior,
		whose only boundary is $T_i$. Here prescribe an arbitrary scalar
		independently on each of the
		four meridian eigenspaces for the initial longitude. Each eigenspace
		has dimension two. The exterior inequality gives
		$\sum_r F_{i,r}(t_r)\ge0$ for almost all independent phases $t_r$. In the end, we can deduce $L_i\ge0$ by taking the four essential infima.
		
		Then we suppose infinitely many of the knots fail to bound disks. Divide
		the sequence, after dropping finitely many terms if necessary,
		into consecutive finite intervals each containing exactly two of
		these knots. In any such interval $[i,j]$, where $T_i,T_j$ are
		its endpoints, we apply the finite-quotient construction following
		Lemma~\ref{lem:peripheral-quotient} to the connected sum
		of the knots in the interval. This operation constructs quotients $P$ in which the
		meridian $h$ has order four and the longitude $v$ satisfies
		\begin{align*}
			e=[\langle h,v\rangle:\langle h\rangle]\longrightarrow\infty
		\end{align*}
		along a sequence of quotients. We restrict the regular representation
		of $P$ to $\langle h,v\rangle$. This subgroup is abelian of order
		$4e$, and each of its characters occurs $|P|/(4e)$ times. For a
		fixed meridian eigenvalue the phases of $v$ are therefore equally
		distributed over a translate of
		$\{0,1/e,\ldots,(e-1)/e\}$.
		
		In \eqref{eq:torus-region-group}, we take $z=D$, with $D$ acting
		by an independently chosen scalar on each meridian eigenspace, this induces
		one outer longitude phase and $e$ equally spaced inner longitude
		phases on each eigenspace. Instead we take $z=v^{-1}D$, this could induce one
		inner phase and $e$ equally spaced outer phases. It is worthy to observe that Dividing each boundary
		inequality by $|P|/4$ turns the sums of indices over equally spaced
		phases into averages within each meridian eigenspace. The functions $F_{i,r}$ are
		bounded and locally constant off a closed null set, hence Riemann
		integrable. Their averages over $e$ equally spaced points converge
		to their integrals uniformly in the translation of the points.
		The union of the exceptional phase sets over the chosen sequence
		is null. Passing to the limit, we derive that $\sum_r F_{j,r}(t_r)\le A_i$
		and $A_j\le\sum_r F_{i,r}(t_r)$ for almost every choice of the
		four phases, after the peripheral changes of basis. We take the
		essential supremum and infimum over these independent phases, and obtain
		\begin{align*}
			S_j\le A_i,\qquad A_j\le L_i .
		\end{align*}
		If $T_k$ ends the next interval, then
		$S_k\le A_j\le L_i\le S_i-1$. Iteration contradicts $S_k\ge L_k\ge0$.
		
		So far we have deduced that $J_j$ bounds an embedded disk in $Q_j$ for all sufficiently
		large $j$. The disk bounded by $J_j$ makes $E(J_j)$ a solid torus
		connected summed with $Q_j$. If we attach that solid torus to the third
		boundary torus of the pair-of-pants circle bundle described before
		\eqref{eq:torus-region-group}, this can extend the fibration over an annulus, then we get
		$V_{j+1}\setminus\operatorname{int}V_j\cong(T^2\times[0,1])\#Q_j$.
		The retraction $\pi_1(X)\to\pi_1(Q_j)$ constructed from
		\eqref{eq:torus-region-group} makes $\pi_1(Q_j)$ a subgroup of
		$\pi_1(X)$. From lemma~\ref{lem:closed-form}, we can expresses $Q_j$
		as a finite connected sum of spherical space forms and copies of
		$S^2\times S^1$.
	\end{proof}
	
	\begin{proof}[Proof of Conjecture~\ref{conj:solid-tori}]
		Let $M=\bigcup_i V_i$ be a noncontractible increasing union of solid
		tori. We can select the orientations of the $V_i$ compatibly. Since every
		sphere lies in one solid torus and bounds a ball there, so $M$ is
		irreducible. Further, we have $H_j(M;A)=0$ for $j\geq2$ and every
		coefficient group $A$, by passage to the direct limit. If
		$\pi_1(M)$ were trivial, we derive that $M$ contractible by the Hurewicz and
		Whitehead theorems. We may fix a loop representing
		a nontrivial element. It lies in no compact domain with a single
		sphere boundary, since the compact side of such a sphere is a ball.
		
		If $M$ admits a complete metric of positive scalar curvature, we may apply
		Theorem~\ref{thm:relative-layers} with this loop as $K$, discarding
		finitely many $V_i$ to put it inside $V_0$. In each of the resulting
		layers the sphere separating the punctured closed summand from the
		torus product bounds a ball in $M$. Its other side is noncompact,
		so the punctured summand is the ball. All sufficiently distant layers
		are therefore torus products. Their union with the initial solid torus
		is diffeomorphic to $S^1\times\mathbb R^2$.
		
		For $R_g\geq0$, Kazdan's deformation theorem reduces the argument to
		the positive case or to a Ricci-flat, hence flat, metric
		\cite{Kaz82}, \cite[Proposition~5.2]{YouZ26}. In the flat case
		$M$ is diffeomorphic to the normal bundle of its soul
		\cite[Theorems~1.3--1.4]{CG72}. The soul cannot be a point by
		noncontractibility, or a closed surface since
		$H_2(M;\mathbb F_2)=0$. It is therefore a circle. Its
		normal plane bundle is oriented and hence trivial, giving
		$M\cong S^1\times\mathbb R^2$.
	\end{proof}
	
	\section{The ends of the complementary components}\label{sec:complementary-ends}

	\subsection{The component containing the boundary torus}
	
	Let $N$, $V$, and $E=N\setminus\operatorname{int}V$ be as in
	Proposition~\ref{prop:one-drilled-cover}. We write $T=\partial E$ and
	$\Pi=\pi_1(E)$. The group $\Pi$ is freely indecomposable and
	$\pi_1(T)\to\Pi$ is injective.
	
	\begin{proposition}\label{prop:drilled-boundary-piece}
		Let \(E\) be equipped with a positive scalar curvature metric which is complete up to its boundary. Then there is a locally finite collection of disjoint spheres in \(\operatorname{int}E\) such that, after cutting along them, the closed component \(P\) containing \(T\) has following properties.
		\begin{enumerate}
			\renewcommand{\theenumi}{\roman{enumi}}
			\item Every component attached to \(P\) intersects it in one sphere and is simply connected;
			\item Capping the spherical components of \(\partial P\) gets an irreducible manifold \(Z\) with finitely many ends;
			\item The inclusions induce isomorphisms
			\[
			\pi_1(Z)\cong \pi_1(E)\cong \pi_1(P).
			\]
		\end{enumerate}
	\end{proposition}
	
	\begin{proof}
		We use $\mathbb F_2$ coefficients. Since a nonseparating sphere would split
		a free cyclic factor off $\Pi$, we know every sphere separates $E$, and
		the side containing $T$ admits a copy of $\mathbb Z^2$. By van
		Kampen's theorem the other side is simply connected.
		
		We enlarge
		any prescribed compact set to a compact connected domain $K$ containing
		a collar of $T$ in order to verify the finite codimension hypothesis of
		Proposition~\ref{prop:local-spheres} for $E$ over $\mathbb F_2$. This can only decrease $B_K(\mathbb F_2)$.
		Let $Y$ range over the closures of the components of $E\setminus K$.
		For any finite collection of spheres, we take a larger compact
		connected domain $D$ containing $K$ and the spheres in its relative
		interior, and adjoin the relatively compact components of its complement. Then
		for a sphere $S$ in the collection, the part of $D$ on the side of $S$
		away from $T$ is a chain with boundary $S$ together with the
		frontiers of certain components of $E\setminus D$. It follows from  Proposition~\ref{prop:end-frontier-bound} that Within each $Y$ these frontier classes span, modulo
		spheres of $Y$, a space of dimension at most $C_Y$. The images of our finite collection in
		$S(E;\mathbb F_2)/B_K(\mathbb F_2)$ span a space of
		dimension at most $\sum_Y C_Y$, independently of the collection, since spheres in $Y$ could be
		pushed into $E\setminus K$. 
		
		We pick a locally finite disjoint system $\mathcal S$ spanning
		$S(E;\mathbb F_2)$. The dual graph is a
		tree, since every sphere separates. Each component attached to $P$ is the simply connected side
		of its attaching sphere away from $T$. This proves (i). By van Kampen's theorem, the inclusion
		$P\hookrightarrow E$ induces an isomorphism on fundamental
		groups. Note that capping spherical boundary components of $P$
		with balls does not change its fundamental group.
		This proves (iii). The map $r:E\to Z$ of
		Lemma~\ref{lem:cover-of-piece}(\ref{item:cover-of-piece-map})
		is the identity on $P$ and maps
		each attached component into its cap. Thus $r_*$ kills the classes of
		$\mathcal S$ and hence all sphere classes.
		
		By Lemma~\ref{lem:move-balls}, every embedded sphere in
		$\operatorname{int}Z$ can be isotoped into $\operatorname{int}P$. Thus its
		class in $Z$ is zero. It separates, since a nonseparating
		sphere has odd intersection with some loop. Its side away from $T$
		is compact, since otherwise a proper ray from $T$ would intersect
		it once. Here we use the intersection pairing between ordinary
		2-cycles and locally finite one-cycles relative to $T$. By van Kampen's theorem, the fundamental group of the compact
		side is a free factor of $\pi_1(Z)=\Pi$. Since the factor on the
		side containing $T$ contains $\mathbb Z^2$ and $\Pi$ is freely
		indecomposable, the compact side is simply connected.
		It follows from The Poincar\'e and smooth Schoenflies theorems that it is a
		ball \cite[Ch.~1]{AFW15}, \cite[Theorem~1.1]{Hat3M}.
		
		We take disjoint closed neighborhoods of $m$ distinct ends of $Z$,
		with smooth compact frontiers disjoint from $T$ and, by isotopy, from
		the caps. Replacing the caps in the neighborhoods by their attached
		components gives disjoint end neighborhoods in $E$ with the same
		frontiers. Their frontier classes are independent modulo
		$S(E;\mathbb F_2)$. Indeed, $r_*$ takes any relation to a relation
		among the corresponding frontiers in $Z$. Their intersection matrix
		with proper rays from $T$ to the chosen ends is the identity.
		Proposition~\ref{prop:end-frontier-bound} on $E$ gives $m\leq C_E$.
	\end{proof}
	
	\subsection{Torus neighborhoods of the ends}\label{subsec:drilled-ends}
	
	\begin{proposition}\label{prop:drilled-finite-type}
		Suppose $N$ admits a complete metric of positive scalar curvature,
		and equip $E$ with the induced metric. Then every end of $Z$ has a
		neighborhood diffeomorphic to $T^2\times[0,\infty)$. In particular,
		$H_2(\Pi;k)$ is finite-dimensional for every field $k$.
	\end{proposition}
	
	\begin{proof}
		Noting that $H_2(Z;k)\to H_2(\Pi;k)$ is onto,
		the result follows if $Z$ is compact. Suppose its ends are
		$e_1,\ldots,e_m$, $m\geq1$. Now we construct the separating tori in $E$, where the metric has positive
		scalar curvature. We start with a compact connected domain in $Z$
		containing $T$, with frontier disjoint from the caps and with one
		exterior component for each end. Replacing the caps in these exterior
		components by their attached components, we gets disjoint closed domains
		$D_d$ in $\operatorname{int}E$ with connected common complement.
		For each $d$, a proper ray $\gamma_d$ from $T$ to $e_d$ that misses
		the caps can be constructed in a sequence of nested end neighborhoods
		by rerouting each arc around the finitely many balls meeting that arc. It remains proper in $E$, since $P$ is closed there. Its
		intersection modulo two with every sphere of $E$ is zero, as it
		misses the spanning system $\mathcal S$.
		
		A sphere in the interior of $D_d$ separating $\partial D_d$ from
		the end represented by $\gamma_d$ would also separate $T$ from that
		end in $E$. It would have odd intersection with $\gamma_d$,
		contrary to the preceding paragraph. Applying
		Proposition~\ref{prop:end-separators} in the complete closed domain
		$D_d$ produces a finite union $F_{d,1}$ of tori, with arbitrarily
		small $\int H^2$, forming the common frontier of two connected
		regions in $E$. Each torus is incompressible in $E$. Indeed, a
		compression produces a sphere homologous to that torus modulo two.
		For a connected $F_{d,1}$ this contradicts the odd intersection
		with $\gamma_d$. If $F_{d,1}$ is disconnected, there is a loop
		crossing the chosen torus once and returning across another. Every
		sphere has zero intersection with this loop.
		
		In order to continue on the side containing the end of $\gamma_d$, we include
		at each step all components of the preceding surface and the portion
		of the next compact exhaustion set on this side in a compact
		connected domain there. We apply Proposition~\ref{prop:end-separators}
		in the closure of the remaining component containing the end of $\gamma_d$. Its complement
		is connected. The region between the old and new surfaces is
		connected as well. Each of its points can be joined to the old
		surface by following a path on the inner side of the new one up to
		its first contact with the old surface. The compact domain we just
		taken joins all components of the old surface. Thus we derive
		nested unions $F_{d,j}$ leaving every compact subset of $E$, with
		$\int_{F_{d,j}}H^2<\varepsilon$ in
		Proposition~\ref{prop:multiple-tori}.
		
		\smallskip
		\noindent\emph{Connectedness of the separating tori.}
		Let $W_n$ be the part of $E$ left after removing the open outer sides
		of the $F_{d,n}$ for all $d$. In the preceding construction, we gets
		connectedness of $W_n$. From each disconnected $F_{d,j}$, $j<n$,
		select one torus. Since another component of each $F_{d,j}$ still joins the adjacent
		regions, by cutting $W_n$ at these tori, we leave it connected. Also $\pi_1(W_n)\to\pi_1(E)$ is injective, by van Kampen
		and the normal form theorem applied to the incompressible boundary
		tori.
		
		We take a compact domain in $Z$
		containing $(\bigcup_d F_{d,n})\cap P$ and all caps meeting this set,
		with frontier off the caps and one exterior component per end for checking finite generation.
		Removing the caps from each exterior leaves it connected, disjoint
		from $\bigcup_d F_{d,n}$, and containing a subray of the appropriate
		$\gamma_d$. Hence $P\cap W_n$ is compact, so we can pick in $W_n$
		a compact connected neighborhood of $(P\cap W_n)\cup\partial W_n$
		with smooth frontier. Each
		of its complementary components lies in a simply connected component
		attached to $P$. Its loops contract in $E$ and therefore in $W_n$.
		By van Kampen, $\pi_1(W_n)$ is generated by the image of the
		fundamental group of the compact neighborhood and finitely many loops
		joining its frontier components. Proposition~\ref{prop:multiple-tori} bounds the number of
		selected tori by $C_T$, independently of $n$. Only finitely many
		$F_{d,j}$ are disconnected.
		
		\smallskip
		\noindent\emph{Passage to the capped manifold.}
		We put a connected $F=F_{d,j}$ transverse to the spherical components
		of $\partial P$. Incompressibility makes every intersection circle
		inessential in $F$, so cutting $F$ along the circles leaves one
		genus-one component. This component lies in $P$, becasue it carries
		generators of $\pi_1(F)$ and all the components attached to $P$ are
		simply connected. In the cap balls, disjoint disks ordered as in
		Lemma~\ref{lem:sphere-surgery} close up the components of $F\cap P$. The result
		consists of a torus $F'$ and spheres. The generators of $\pi_1(F)$
		carried by its genus-one component also generate $\pi_1(F')$;
		their images are unchanged under the identification
		$\pi_1(Z)=\pi_1(E)$ from Proposition~\ref{prop:drilled-boundary-piece}.
		Thus $F'$ is incompressible in $Z$. All the spheres bound balls in
		$\operatorname{int}Z$.
		
		Every loop in $Z$ can be moved into $\operatorname{int}P$, where its
		intersection with the capped surfaces agrees with its intersection
		with $F$. The same holds for the rays $\gamma_c$, whose initial
		points lie on $T$. The spheres contribute zero to these intersections.
		Thus every loop has even intersection with $F'$, while
		$\gamma_c\cdot F'=\delta_{cd}$ modulo two. It follows that $F'$
		separates $T$ from precisely $e_d$. For any compact connected domain
		$K\subset Z$ containing $T$ and the previously chosen tori, we may
		take $F$ disjoint from $K\cap P$ and from the boundaries of all caps
		meeting $K$. Its capping disks then miss $K$. Increasing $K$ along
		an exhaustion gives nested, cofinal sequences of incompressible tori
		in $Z$, one sequence for each end.
		Figure~\ref{fig:capping-end-torus} illustrates how capping $F\cap P$ gets a torus $F'$ that still separates $T$ from $e_d$.
		
		\begin{figure}[htbp]
			\centering
			\begin{tikzpicture}[x=1cm,y=1cm,line join=round,line cap=round,
				every node/.style={font=\fontsize{9.5}{11.5}\selectfont,
					text=capInk,inner sep=1.3pt}]
				\definecolor{capInk}{RGB}{42,55,63}
				\definecolor{capKeep}{RGB}{22,100,109}
				\definecolor{capAdd}{RGB}{160,79,43}
				\definecolor{capAway}{RGB}{198,203,200}
				\tikzset{
					cap edge/.style={draw=capInk,line width=.72pt},
					cap patch/.style={draw=capAdd,line width=.72pt},
					cap hatch/.style={draw=capAdd!60,line width=.32pt},
					cap title/.style={anchor=base west,inner sep=0pt,
						font=\sffamily\bfseries\fontsize{9.5}{11.5}\selectfont}
				}
				\path (0,-.11) rectangle (14.90,4.55);
				% Draw one torus as a surface in perspective. The central hole and
				% the contractible circles on its near face are separate contours.
				\def\capsSilhouette{%
					(-2,0) .. controls (-2,.65) and (-1.14,1.08) .. (0,1.08)
					.. controls (1.14,1.08) and (2,.65) .. (2,0)
					.. controls (2,-.65) and (1.14,-1.08) .. (0,-1.08)
					.. controls (-1.14,-1.08) and (-2,-.65) .. cycle}
				\def\capsTorus{%
					\path[fill=capKeep!15,even odd rule] \capsSilhouette
					(-.73,.30) .. controls (-.47,.59) and (.47,.59) .. (.73,.30)
					.. controls (.38,.07) and (-.38,.07) .. cycle;
					\draw[cap edge] \capsSilhouette;
					\draw[cap edge]
					(-.73,.30) .. controls (-.47,.59) and (.47,.59) .. (.73,.30);
					\draw[cap edge]
					(-.96,.54) .. controls (-.88,.43) and (-.82,.36) .. (-.73,.30)
					.. controls (-.38,.07) and (.38,.07) .. (.73,.30)
					.. controls (.82,.36) and (.88,.43) .. (.96,.54);
				}
				% The same small oval patch is used on both tori.
				\def\capsOuter{(0,0) ellipse [x radius=.88,y radius=.36]}
				\def\capsInner{(0,0) ellipse [x radius=.35,y radius=.165]}
				\def\capsHatch{%
					\foreach \i in {-10,...,12}{%
						\draw[cap hatch] (.16*\i-1.15,-1.15) -- (.16*\i+1.15,1.15);
					}%
				}
				
				\node[cap title] at (.06,4.32) {(a) The torus $F=F_{d,j}$ in $E$};
				\node[cap title] at (7.00,4.32) {(b) The capped surfaces in $Z$};
				
				% Two nested circles in a disk on F. The gray annulus lies on the
				% attached side; the one-holed torus G and the inner disk D lie in P.
				\begin{scope}[shift={(2.98,2.46)},scale=1.30]
					\capsTorus
					\begin{scope}[shift={(.21,-.50)},rotate=-8]
						\path[fill=capAway,draw=capInk,line width=.65pt] \capsOuter;
						\path[fill=capKeep!15,draw=capInk,line width=.65pt] \capsInner;
						\node[text=capInk] at (0,0) {$D$};
						\node[text=capInk] at (.60,0) {$A$};
					\end{scope}
					\node[text=capKeep] at (-1.25,-.16) {$G$};
				\end{scope}
				\node[text=capInk] at (2.98,.57) {$G,D\subset P,\qquad F\cap S=\partial A$};
				\node[text=capInk] at (2.98,.12) {$A$ lies in the attached component.};
				
				\draw[->,draw=capInk,line width=.75pt] (5.91,2.46) -- (6.80,2.46);
				
				% The cap disk replaces the entire missing disk-shaped patch of G.
				\begin{scope}[shift={(9.29,2.46)},scale=1.02]
					\capsTorus
					\begin{scope}[shift={(.21,-.50)},rotate=-8]
						\path[fill=capAdd!14] \capsOuter;
						\begin{scope}
							\clip \capsOuter;
							\capsHatch
						\end{scope}
						\draw[cap patch] \capsOuter;
						\node[fill=capAdd!14,inner sep=.4pt,text=capInk] at (0,0) {$\Delta_1$};
					\end{scope}
					\node[text=capKeep] at (-1.25,-.16) {$G$};
				\end{scope}
				\node[text=capInk] at (9.29,.57) {$F'=G\cup\Delta_1$};
				
				\node[text=capInk] at (11.79,2.46) {$\sqcup$};
				% The other cap closes the retained disk D to a sphere.
				\begin{scope}[shift={(13.23,2.46)},scale=.90]
					\def\capsDome{(-1,0) arc[start angle=180,end angle=0,radius=1]
						.. controls (.71,-.36) and (-.71,-.36) .. cycle}
					\fill[capKeep!15] (0,0) circle[radius=1];
					\fill[capAdd!14] \capsDome;
					\begin{scope}
						\clip \capsDome;
						\capsHatch
					\end{scope}
					\draw[cap edge] (0,0) circle[radius=1];
					\draw[cap patch] (-1,0) .. controls (-.71,-.36) and (.71,-.36) .. (1,0);
					\draw[draw=capAdd!75,densely dashed,line width=.48pt]
					(-1,0) .. controls (-.71,.36) and (.71,.36) .. (1,0);
					\node[fill=capAdd!14,inner sep=.4pt,text=capInk] at (0,.55) {$\Delta_2$};
					\node[text=capKeep] at (0,-.61) {$D$};
				\end{scope}
				\node[text=capInk] at (13.23,.57) {$S^2=D\cup\Delta_2$};
				
				% A local section through the two concentric curves. Each pair of
				% endpoints on the horizontal line belongs to one intersection circle.
				\begin{scope}[shift={(0,-4.13)}]
					\node[cap title] at (.06,3.70) {(c) A section through the cap ball};
					\fill[capAdd!5] (.50,1.63) rectangle (6.53,3.13);
					\fill[capKeep!7] (.50,.61) rectangle (6.53,1.63);
					\draw[draw=capInk!65,dash pattern=on 3pt off 2pt,line width=.65pt]
					(.50,1.63) -- (6.53,1.63);
					\node[anchor=west] at (.58,2.86) {Cap ball};
					\node[anchor=west] at (.58,.82) {$P$};
					\node[anchor=west] at (.58,1.85) {$S$};
					% The arcs above S are sections of two disjoint capping disks.
					\draw[cap patch,line width=1.05pt]
					(1.55,1.63) .. controls (1.95,3.07) and (4.99,3.07) .. (5.39,1.63);
					\draw[cap patch,line width=1.05pt]
					(2.64,1.63) .. controls (2.83,2.24) and (4.11,2.24) .. (4.30,1.63);
					\node[anchor=south,text=capAdd] at (3.47,2.74) {$\Delta_1$};
					\node[anchor=south,text=capAdd] at (3.47,2.12) {$\Delta_2$};
					% Below S, the two outer arcs belong to G, and the central arc to D.
					\draw[draw=capKeep,line width=.95pt]
					(.70,1.11) .. controls (1.12,1.18) and (1.42,1.32) .. (1.55,1.63)
					(5.39,1.63) .. controls (5.52,1.32) and (5.82,1.18) .. (6.24,1.11)
					(2.64,1.63) .. controls (2.91,.93) and (4.03,.93) .. (4.30,1.63);
					\foreach \x in {1.55,2.64,4.30,5.39}
					\fill[capInk] (\x,1.63) circle[radius=1.17pt];
					\node[text=capKeep] at (1.55,1.04) {$G$};
					\node[text=capKeep] at (3.47,.89) {$D$};
					\node[text=capKeep] at (5.39,1.04) {$G$};
					\node at (3.47,.19) {$S\subset\partial P$ is the attaching sphere.};
				\end{scope}
				
				% The two sides of F' are depicted schematically. The ray drawings
				% encode intersection parity, not the number of crossings of a fixed ray.
				\begin{scope}[shift={(7.00,-4.13)}]
					\node[cap title] at (0,3.70) {(d) The end separated by $F'$};
					\def\boundaryT{(.52,.61) .. controls (.80,1.45) and (.80,2.29) .. (.52,3.13)}
					\fill[capInk!4] \boundaryT -- (4.32,3.13) -- (4.32,.61) -- cycle;
					\fill[capKeep!9] (4.32,.61) rectangle (7.76,3.13);
					\draw[draw=capKeep,line width=1.25pt] (4.32,.61) -- (4.32,3.13);
					\node[anchor=south west,text=capKeep] at (4.40,2.64) {$F'$};
					% T is the boundary torus of Z. Both rays start on T.
					\draw[draw=capInk,line width=1pt] \boundaryT
					coordinate[pos=.32] (capTargetRay) coordinate[pos=.48] (capOtherRay);
					\node[anchor=east] at (.59,1.56) {$T$};
					\draw[->,>=stealth,draw=capInk,line width=.80pt]
					(capTargetRay) .. controls (2.47,1.20) and (4.62,1.30) .. (6.91,1.46);
					\node[anchor=west] at (6.95,1.46) {$e_d$};
					\node[anchor=south] at (2.70,1.34) {$\gamma_d$};
					\draw[->,>=stealth,draw=capInk!84,dash pattern=on 4pt off 2pt,line width=.75pt]
					(capOtherRay) .. controls (1.37,1.82) and (1.97,2.18) .. (2.49,2.66);
					\node[anchor=west] at (2.50,2.67) {$e_c\ (c\ne d)$};
					\node[anchor=south] at (1.45,2.05) {$\gamma_c$};
					\node at (4.04,.19) {$\gamma_c\!\cdot F'=\delta_{cd}\pmod 2$};
				\end{scope}
				
			\end{tikzpicture}
			\caption{In this 2-circle example, the disjoint cap disks close $G$ and $D$ to a torus and a sphere, respectively. The ray intersections in (d) are taken modulo two.}
			\label{fig:capping-end-torus}
		\end{figure}
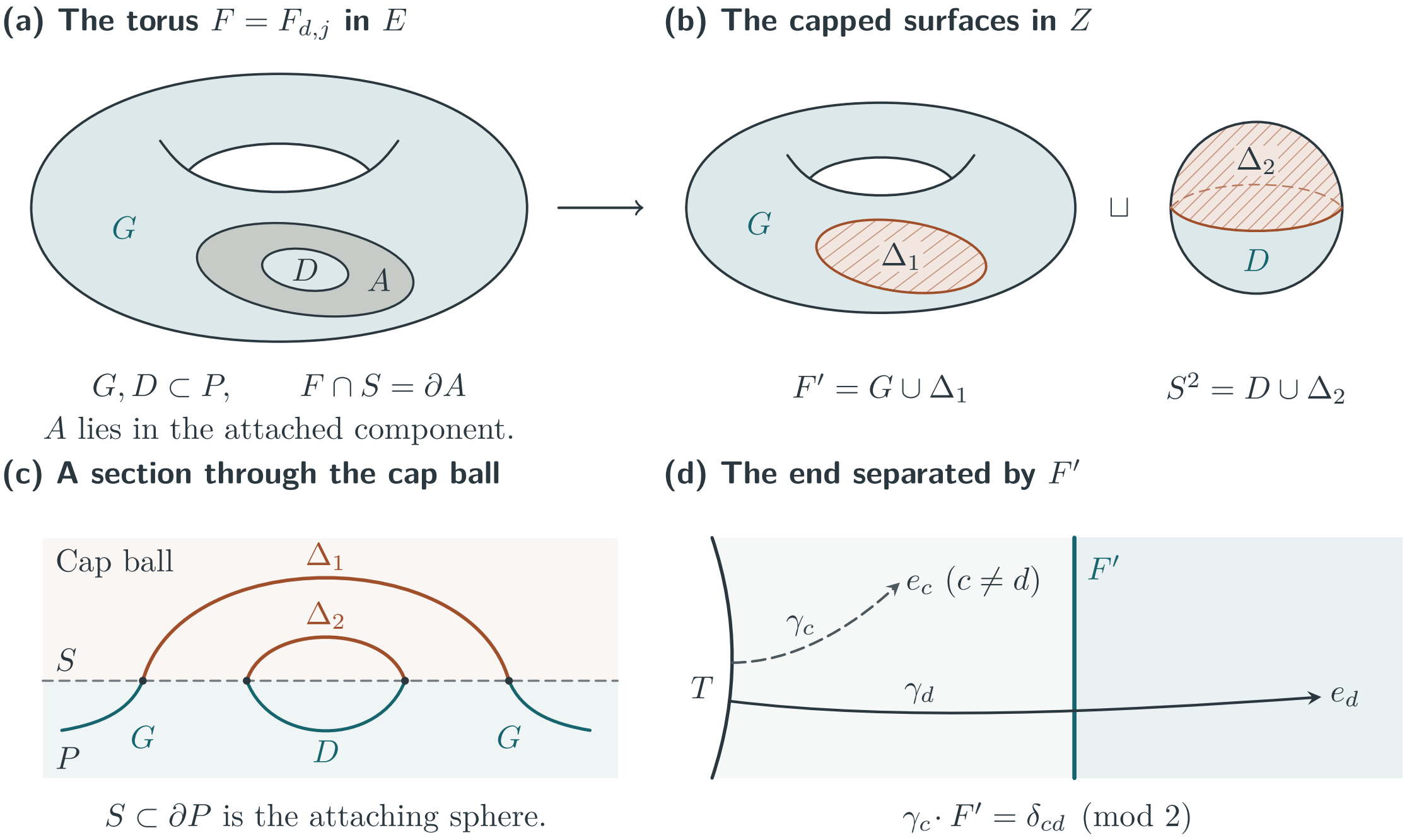
		
		\smallskip
		\noindent\emph{The product collars.}
		Filling $T$ in $Z$ with $V$ using its original attaching map gives
		a manifold $X$ with $\pi_1(X)=\pi_1(N)$, by van Kampen and
		Proposition~\ref{prop:drilled-boundary-piece}. This group contains
		no $\mathbb Z^2$ by \cite[\S3.10.2(B)]{Gro23}. For one of the tori
		$F'$, we write $U$ for its closed side containing $e_d$.
		The loop theorem gives a compression disk in $X$
		\cite[Corollary~3.3]{Hat3M}, and the disk lies on the side opposite
		$U$ because $F'$ is incompressible in $Z$. A collar of $F'$ on this
		side together with a regular neighborhood of the disk is a solid
		torus minus an open ball; attaching this punctured solid torus to $U$
		and capping its sphere gives $X_d=V_0\cup_{F'} U$, where $V_0$ is a
		solid torus.
		
		The hypotheses of Theorem~\ref{thm:relative-layers} hold for $X_d$.
		Indeed, deleting the interiors of the old caps from $X$ gives a
		closed domain in $N$. By Lemma~\ref{lem:move-balls}, we isotope the old caps
		off the new splitting sphere; the inverse isotopy then embeds the
		complement of their interiors properly in $N$.
		Restricting the inverse isotopy to the closed side of the splitting
		sphere containing $U$
		therefore gives an embedding of $X_d$ with the interiors of the new
		cap and the old caps on that side deleted. Moreover, a compact
		domain with one spherical boundary containing $V_0$ would have,
		after a small enlargement, boundary $S\subset\operatorname{int}U$.
		The sphere $S$ bounds a ball in $Z$. The ball cannot contain the
		incompressible torus $F'$, so lies in $U$. In $X_d$ the other side
		of $S$ contains both $V_0$ and the end, a contradiction.
		
		The subsequent tori bound a compact exhaustion of $X_d$ since $U$
		contains just one end and the tori are cofinal there. By
		Theorem~\ref{thm:relative-layers}, the regions between successive
		tori are eventually products up to connected sum with closed
		manifolds. Irreducibility of $Z$ rules out every nontrivial closed
		summand. Choosing each product parametrization to agree at its inner
		boundary with the preceding one gives a product neighborhood of
		$e_d$. Truncating the finitely many product ends gives a compact
		manifold homotopy equivalent to $Z$, so the surjection
		$H_2(Z;k)\to H_2(\Pi;k)$ proves that $H_2(\Pi;k)$ is finite-dimensional.
	\end{proof}
	
	\subsection{The capped components}
	
	Let $P$ be a component obtained by cutting a connected orientable
	open 3-manifold $M$ along a locally finite family of disjoint
	spheres, and let $X$ be the result of capping its boundary spheres.
	
	\begin{lemma}\label{lem:vertex-cover}
		Suppose $X$ is open and $H_2(X;\mathbb Q)=0$.
		Let $M_P\to M$ be the connected cover corresponding to
		$\pi_1(P)$, and identify $P$ with its distinguished lift in $M_P$.
		Then
		\begin{enumerate}
			\renewcommand{\labelenumi}{\textup{(\roman{enumi})}}
			\renewcommand{\theenumi}{\roman{enumi}}
			
			\item\label{item:vertex-cover-ends}
			The manifold $X$ has exactly one end, and the proper rays in $P$
			tending to this end determine a single end $\omega$ of $M_P$.
			Moreover, every closed connected orientable surface embedded in
			$M_P$ separates $M_P$.
			
			\item\label{item:vertex-cover-genus}
			Let $C\subset X$ be a compact connected domain with connected
			boundary and connected exterior, with $\partial C$ disjoint from
			the caps. If a closed connected orientable surface
			$L\subset M_P$ on the exterior side of $\partial C$ separates
			$\partial C$ from $\omega$, then $C$ is contained in a compact
			connected domain in $X$ whose boundary is a connected surface
			of genus at most that of $L$.
			
		\end{enumerate}
	\end{lemma}
	
	\begin{proof}
		We first prove \textup{(\ref{item:vertex-cover-ends})}.
		If $X$ had two distinct ends, a proper line joining them
		would have nonzero algebraic intersection with the oriented
		compact frontier of a neighborhood of one of the ends,
		contradicting $H_2(X;\mathbb Q)=0$.
		Thus $X$ has exactly one end.
		
		We exhaust $X$ by compact connected domains with connected
		exterior and frontier disjoint from the caps.
		Removing the interiors of the caps from each exterior preserves
		connectedness. Since $P$ is closed in $M_P$, these punctured
		exteriors eventually avoid every compact subset of $M_P$.
		Consequently, all proper rays in $P$ tending to the unique
		end of $X$ determine the same end $\omega$ of $M_P$.
		
		By Lemma~\ref{lem:cover-of-piece}
		\textup{(\ref{item:cover-of-piece-structure})},
		every loop in $M_P$ can be homotoped into $\operatorname{int}P$.
		Given a closed connected orientable surface $S\subset M_P$,
		we make it transverse to the boundary spheres of $P$.
		Cutting $S$ along these spheres and capping the portions in $P$
		by disjoint oriented disks in the cap balls, we obtain a finite
		disjoint union of closed orientable surfaces in $X$.
		Their union has the same algebraic intersection with loops in
		$\operatorname{int}P$ as $S$ has in $M_P$.
		Since $H_2(X;\mathbb Q)=0$, all such intersection numbers vanish.
		A nonseparating closed connected orientable surface would have
		nonzero algebraic intersection with some loop.
		Hence $S$ separates $M_P$.
		
		We now prove \textup{(\ref{item:vertex-cover-genus})}.
		Applying the above cutting and capping construction to $L$,
		we obtain pairwise disjoint closed connected orientable
		surfaces $L_1,\ldots,L_m$ in $X$ satisfying
		\begin{align*}
			\sum_{j=1}^m g(L_j)\leq g(L).
		\end{align*}
		Since $\partial C$ is disjoint from the caps and each component
		attached to $P$ in $M_P$ meets $P$ in exactly one sphere,
		the surfaces $L_j$ are all disjoint from $C$.
		
		We take a proper ray in $P$ starting at $\partial C$ on its
		exterior side and tending to $\omega$.
		Since $L$ separates $\partial C$ from $\omega$, the mod-$2$
		intersection number of this ray with $L$ is one.
		The cutting and capping construction preserves this intersection
		number. Thus the ray has odd intersection number with at least
		one of the surfaces $L_j$.
		
		Thus we know that this surface $L_j$ separates $C$ from the unique
		end of $X$. The closure of the component of $X\setminus L_j$
		containing $C$ is therefore compact, and its boundary is $L_j$.
		Since $g(L_j)\leq g(L)$, this derives
		\textup{(\ref{item:vertex-cover-genus})}.
	\end{proof}
	
	\begin{proposition}\label{prop:capped-vertices}
		Let $X$ be a connected orientable open 3-manifold with
		$H_2(X;\mathbb Q)=0$. Suppose that deleting the interiors of a
		locally finite collection of disjoint balls gives a properly embedded
		closed domain in a complete orientable 3-manifold without
		boundary of positive scalar curvature. Then $X$ is obtained from
		$\mathbb R^3$ or $S^1\times\mathbb R^2$ by replacing a locally
		finite collection of closed balls by spherical space forms with
		the interior of a ball removed.
	\end{proposition}
	
	\begin{proof}
		We cut the ambient manifold along the boundary spheres of the given
		domain $P$ and pass to the cover $M_P$ of Lemma~\ref{lem:vertex-cover}.
		As $X$ has one end, we deduce that every compact set is contained in a compact
		connected domain $C$ with connected exterior and frontier off the
		caps, and its boundary is connected. Otherwise a loop passing between
		the two sides through different boundary components would meet one
		of them exactly once. In $M_P$ each component attached in place of
		a cap meets $P$ in a single sphere by
		Lemma~\ref{lem:cover-of-piece}(\ref{item:cover-of-piece-structure}).
		Thus $\partial C$ still has two
		connected sides. We now apply Proposition~\ref{prop:end-separators} in its
		closed exterior, with ambient manifold $M_P$ and prescribed end
		$\omega$. This gets a sphere or a torus to which
		Lemma~\ref{lem:vertex-cover} applies. Consequently, every compact
		set in $X$ lies inside a compact connected domain bounded by one
		sphere or one torus.
		
		If every compact subset of $X$ lies in a compact connected domain
		bounded by one sphere, we pick a nested exhaustion by these domains. Cap the first domain and both boundaries of each successive
		region. The resulting closed manifolds have fundamental groups
		embedding in $\pi_1(X)$ and in the ambient group, by van Kampen Theorem
		along the splitting spheres. Lemma~\ref{lem:closed-form} identifies
		them as connected sums of spherical space forms and copies of
		$S^2\times S^1$. A sphere fiber in the latter would give a
		nonseparating sphere in $X$, contrary to $H_2(X;\mathbb Q)=0$.
		The initial domain is thus a ball and each successive region is a
		spherical shell, in each case with finitely many balls replaced by
		punctured spherical space forms. Gluing the shells, we derives the
		asserted description with open factor
		$\mathbb R^3$.
		
		Otherwise there is a compact set contained in no compact connected
		domain with a single sphere as boundary. By the enclosures obtained from
		Proposition~\ref{prop:end-separators} and Lemma~\ref{lem:vertex-cover}, we obtain a nested exhaustion by compact domains bounded by tori and
		containing this set in their interiors. Theorem~\ref{thm:relative-layers}
		implies, from some index onward, product regions $T^2\times[0,1]$ up
		to connected sum with closed manifolds. The compression-disk argument
		at the start of Section~\ref{sec:meridian} gives a disk inside the domain
		bounded by the first of these tori. Cutting along this disk leaves a
		compact manifold with sphere boundary, so the domain is a solid torus
		summed with a closed manifold. Again
		the closed factors embed on fundamental groups in the ambient
		manifold, and no $S^2\times S^1$ factor is possible. Extending the
		parametrization of the initial solid torus along the successive
		product regions gives the description with open factor
		$S^1\times\mathbb R^2$. The added spherical summands form a locally
		finite family because each lies in a compact exhaustion region and
		each such region contributes only finitely many.
	\end{proof}
	
	\begin{corollary}\label{cor:capped-irreducible}
		Let $X$ be an irreducible capped component obtained by cutting a
		complete orientable 3-manifold of positive scalar curvature,
		without boundary, along a locally finite family of disjoint spheres.
		Then $X$ is a spherical space form, $\mathbb R^3$, or
		$S^1\times\mathbb R^2$.
	\end{corollary}
	
	\begin{proof}
		The group $\pi_1(X)$ embeds in the ambient group by
		Lemma~\ref{lem:cover-of-piece}(\ref{item:cover-of-piece-structure}).
		For closed $X$,
		Lemma~\ref{lem:closed-form} and irreducibility give a spherical space
		form. Suppose $X$ is open. The finitely generated subgroups of
		$\pi_1(X)$ are virtually free
		\cite[\S3.10.2(B)]{Gro23}. Thus $H_2(\pi_1(X);\mathbb Q)=0$ by
		transfer and passage to directed unions, as in
		Section~\ref{sec:general-spheres}. Every embedded sphere bounds
		a ball in $X$, so \eqref{eq:hopf-spheres} gives $H_2(X;\mathbb Q)=0$.
		Apply Proposition~\ref{prop:capped-vertices}. A
		nontrivial spherical summand would give a splitting sphere with
		a non-simply-connected compact side and a noncompact side. This
		leaves precisely the two asserted open possibilities.
	\end{proof}
	
	\subsection{Complete metrics on connected sums}
	
	\begin{proposition}\label{prop:models}
		Let a connected 3-manifold be given as a connected sum along a
		countable graph, with a locally finite family of attaching balls in
		each summand. If each summand admits a complete metric of positive
		scalar curvature, so does the connected sum, for either choice of
		gluing orientation at each sphere.
	\end{proposition}
	
	\begin{proof}
		Each vertex manifold $X_v$ is equipped with a complete metric $g_v$
		of positive scalar curvature. For each attaching ball, we choose a
		point $p$ and a normal ball $B(p,2r_p)$ inside it, with
		$\sum_p4r_p<1$ on each $X_v$. Isotopies supported in slightly
		larger balls shrink the attaching balls to their normal balls, and
		their supports are locally finite, as in \cite[Lemma~2.2]{BBMM}.
		In $B(p,r_p)$ the local Gromov--Lawson construction uses common
		parameters at the two ends of each edge \cite{GL80},
		\cite[Proposition~2.5]{BBMM}, so the two round ends have the same
		radius. After truncation, a round product cylinder joins the ends,
		and an isometry realizes either isotopy class of sphere identification
		\cite[\S2.1]{BBMM}.
		
		To choose cylinder lengths that ensure completeness, we assign distinct
		positive integers $n_v$ to the vertices and write $d_v$ for the
		distance to a base point of $(X_v,g_v)$. On $X_v$ we define
		\begin{align*}
			I_v&=\bigcup_p[d_v(p)-2r_p,d_v(p)+2r_p],&
			h_v(x)&=n_v+\bigl|[0,d_v(x)]\setminus I_v\bigr|,
		\end{align*}
		where the bars denote length. Then $h_v$ is $1$-Lipschitz and
		$n_v+d_v-1\le h_v\le n_v+d_v$. It is constant on every
		$B(p,2r_p)$ and extends with this value over the surgery there.
		Join endpoint values $a,b$ by linear interpolation on a cylinder
		of length $1+|a-b|$. The resulting function $h$ on the sum is
		locally $1$-Lipschitz. A sublevel $h\le A$ meets only the vertex
		pieces with $n_v\le A$. Within each, the unmodified part lies in a compact
		$g_v$-ball, and only the finitely many truncated surgery regions
		with $d_v(p)\le A-n_v+1$ can meet the sublevel. Every cylinder meeting the
		sublevel has an endpoint in
		it, so there are also only finitely many such cylinders. Thus $h$
		is proper. Any Cauchy sequence stays in a compact sublevel and
		converges.
	\end{proof}
	
	\section{The classification}\label{sec:classification}
	
	\subsection{Orientable manifolds}
	
	\begin{proof}[Proof of Theorem~\ref{thm:main}]
		Recall that, for the classification of a closed orientable 3-manifold with nonnegative scalar curvature, it is a
		classical result recorded in \cite[Theorem~5]{Kotschick17}. Let $M$ be a open manifold and admit a complete metric of positive scalar
		curvature. By \eqref{eq:hopf-spheres} and \cite[\S3.10.2(B)]{Gro23},
		embedded spheres span $H_2(M;\mathbb Q)$. Proposition~\ref{prop:one-drilled-cover}(\ref{item:one-drilled-homology})
		and Proposition~\ref{prop:drilled-finite-type} show that
		$B_K(\mathbb Q)$ has finite codimension in $S(M;\mathbb Q)$ for every
		compact $K\subset M$. Therefore, we derive a locally finite sphere system spanning $H_2(M;\mathbb Q)$ by Proposition~\ref{prop:local-spheres}.
		We cut $M$ along this system.  Note that each capped component $X$ satisfies
		$H_2(X;\mathbb Q)=0$ by \eqref{eq:capping-homology}.
		
		If $X$ is closed, its fundamental group embeds in $\pi_1(M)$ by
		van Kampen Theorem, and Lemma~\ref{lem:closed-form} concludes its
		connected-sum decomposition. If $X$ is open, we deduce that
		it could be expressed as
		$\mathbb R^3$ or $S^1\times\mathbb R^2$ summed with a locally
		finite family of spherical space forms by Proposition~\ref{prop:capped-vertices}. In each $X$, we use  Lemma~\ref{lem:move-balls}
		to move the new splitting spheres off the capping balls.
		The original sphere system is locally finite, so a compact
		$K\subset M$ has compact preimage in finitely many cut components. It follows from Local finiteness in each $X$ that $K$ meets finitely many new spheres. Restoring the spherical collars, we get a connected-sum
		decomposition with summands in \eqref{eq:models}.
		
		Conversely, We use the round metric on each spherical space form and
		the product metric on $S^2\times S^1$. For $m=2,3$ the metric
		\begin{equation}\label{eq:radial-model}
			dr^2+\tanh^2(r)\,g_{S^{m-1}}
		\end{equation}
		extends smoothly across the origin of $\mathbb R^m$, is complete,
		and has positive sectional curvature.
		For $m=2$ take its product with a circle. All the summands now have
		complete metrics of positive scalar curvature, and
		Proposition~\ref{prop:models} applies.
	\end{proof}
	
	\subsection{Spheres in the orientation double cover}
	
	Let $p:N\to M$ be the orientation double cover of a connected
	nonorientable 3-manifold, and $\tau$ be its deck involution.
	For an open $M$ we need a locally finite family of
	cutting spheres upstairs which descends to spheres and 2-sided
	projective planes in $M$.
	
	\begin{lemma}\label{lem:invariant-spheres}
		If a locally finite system of disjoint spheres generates $\pi_2(N)$
		as a $\mathbb Z[\pi_1(N)]$-module, then there is a $\tau$-invariant locally finite
		system of disjoint spheres with the same property.
	\end{lemma}
	
	\begin{proof}
		We first notice that the images of given spheres form a locally finite family in $M$
		because $p$ is proper. We take a compact exhaustion
		$\varnothing=K_0\subset K_1\subset\operatorname{int}K_2\subset
		\cdots$ such that each image meeting $K_i$ lies in
		$\operatorname{int}K_{i+1}$. The finitely many images meeting $K_i$
		and missing $K_{i-1}$ lie in the interior of a smooth compact
		submanifold $C_i\subset\operatorname{int}K_{i+1}\setminus K_{i-1}$.
		
		On $p^{-1}(C_i)$ with its deck involution and a lifted triangulation
		of $C_i$, we may derive an invariant disjoint family of
		spheres and projective planes whose spherical parametrizations
		generate $\pi_2$ over the fundamental group on each component thanks to \cite[Theorem~4.2]{Dunwoody}.
		For exchanged components, the taken spheres and projective planes
		on one component are transferred to the other by the deck involution, an isotopy in a lifted boundary collar then pushes the family into
		the interior. Every projective plane upstairs is one-sided, and
		the free involution exchanges it with another since its Euler
		characteristic is odd. We replace each by the boundary sphere of its
		normal interval bundle, taking the bundles disjointly and
		equivariantly. The boundary projects doubly onto the zero section.
		Finitely many orbits of the resulting spheres suffice to generate
		the classes of the original spheres whose images meet $K_i$ and
		miss $K_{i-1}$, together with their translates. Project these orbits to
		$\operatorname{int}C_i$. Their images are 2-sided spheres or 2-sided
		projective planes. Indeed, on a preserved sphere the involution
		reverses orientation and thus preserves its two sides in $N$.
		
		The even indices define one system $\mathcal A$ in $M$, and the odd
		indices define a second system $\mathcal B$. Within each system the
		surfaces are disjoint and locally finite; we arrange the two systems
		transversely for the disk surgeries. An intersection circle in a
		member of $\mathcal A$ is 2-sided there, since the member of
		$\mathcal B$ is cooriented. In a projective plane the circle bounds
		a unique disk, while in a sphere we choose the disk missing a fixed
		point off the intersection circles. The disks on any one surface
		are disjoint or nested, so we keep $\mathcal A$ fixed and perform
		the disk surgeries of Lemma~\ref{lem:sphere-surgery} on $\mathcal B$
		in disjoint bicollars of $\mathcal A$. Upstairs these are surgeries of spheres
		along disks. In the universal cover the old class is the sum of the
		new classes in $H_2$, and hence in $\pi_2$ by Hurewicz. The
		construction downstairs makes the resulting system upstairs invariant.
		The bicollars are locally finite and each meets only finitely many
		surgery circles, so the new system is locally finite.
	\end{proof}
	
	When $N$ is open and has a complete metric of positive scalar
	curvature, we use the presentation from Theorem~\ref{thm:main} and cut
	along all attaching spheres and a fiber of each $S^2\times S^1$
	summand. Lemma~\ref{lem:move-balls} allows the fibers to miss the
	attaching balls. Each capped component is irreducible, so the cutting
	spheres generate $\pi_2(N)$ by Maillot's criterion
	\cite[Proposition~2.1]{Maillot07}. Lemma~\ref{lem:invariant-spheres}
	therefore supplies an invariant sphere system; after cutting along
	invariant bicollars of the new spheres, Maillot's criterion gives
	irreducibility of the new capped components.
	His criterion uses spheres bounding compact contractible
	3-manifolds, which are balls by the Poincar\'e theorem.
	Before capping, each component is a closed domain in $N$.
	Corollary~\ref{cor:capped-irreducible} identifies its cap $X$ as
	a spherical space form, $\mathbb R^3$, or $S^1\times\mathbb R^2$.
	
	For closed $M$ with positive scalar curvature on $N$, the decomposition
	of \cite[Proposition~5.3 and proof of Theorem~5.1]{LiZhang} already
	gives spheres and 2-sided projective planes whose lifts have
	spherical space forms for capped components.
	
	\subsection{Quotients of the capped components}
	
	On a preserved cutting sphere, $\tau$ acts freely and hence is
	conjugate to the antipodal map. Since the action reverses both ambient
	and sphere orientation, it preserves the two sides; its extension
	to the capping balls uses central inversion at a preserved boundary
	sphere and exchange at paired boundary spheres. On a preserved capped
	component $X$, the fixed points are therefore exactly the centers of
	its invariant caps. After temporarily filling all exchanged caps and
	removing the interiors of the invariant caps, we denote the quotient
	by $Y$. All identifications below are up to diffeomorphism,
	using uniqueness of smoothing in dimension three
	\cite[\S1.1]{AFW15}.
	
	\begin{lemma}\label{lem:quotient-pieces}
		With $I=[-1,1]$ and with the notation of \eqref{eq:projective}, the
		possibilities for a preserved component are
		\begin{center}
			\begin{tabular}{ccl}
				$X$ & Number of fixed points & $Y$ \\
				\hline
				$S^3$ & $2$ & $\RP^2\times I$ \\
				$\mathbb R^3$ & $1$ & $\RP^2\times[0,\infty)$ \\
				$S^1\times\mathbb R^2$ & $0$ & $V^-$ \\
				$S^1\times\mathbb R^2$ & $2$ &
				$(\RP^2\times I)\setminus(\ell\times\{0\})$. \\
			\end{tabular}
		\end{center}
	\end{lemma}
	
	\begin{proof}
		If $X$ is spherical, it is a rational homology sphere and $\tau$ has
		Lefschetz number two. Each fixed point has index one, so $Y$ has
		two projective-plane boundary components. Its orientation double
		cover is $X$ with two open balls removed, so $\pi_1(Y)$ is finite.
		Epstein's theorem gives $\pi_1(Y)=\mathbb Z/2$
		\cite{Epstein61}, \cite[proof of Theorem~1.1]{GGuijarro15}.
		Thus $X$ is simply connected and hence is $S^3$. The orientation
		cover of $Y$ is $S^2\times I$, and its free involution preserves
		each boundary component. Livesay's theorem as stated in
		\cite[Lemma~3.1]{LS} gives $Y\cong\RP^2\times I$.
		
		An involution of $\mathbb R^3$ with discrete fixed set has exactly one
		fixed point by Smith theory \cite[Ch.~III, Theorem~7.11]{Bredon}.
		On $S^1\times\mathbb R^2$, if a fixed point exists, let $s$ be
		the lift to $\mathbb R^3$ fixing a point above it, and let $a$ generate
		the deck transformations. Then $s^2=1$ and $s$ has one fixed point.
		If $s$ commuted with $a$, this point would be fixed by $a$. Thus
		$sas^{-1}=a^{-1}$. Every lift $a^js$ is now an involution with one
		fixed point. Conjugation by $a$ adds two to $j$, and distinct lifts
		cannot fix the same point. The fixed points in $X$ therefore correspond
		to the two parity classes of $j$.
		
		After we delete the finite fixed set of either open $X$, the original
		end has a product neighborhood and finitely covers an end of the free
		quotient. Agol's finite covering lemma \cite[Lemma~14.3]{Agol04}
		gives a collar of that quotient end. A smooth cross-section of the
		collar, chosen up to isotopy, lifts to a truncation surface; restoring
		the deleted fixed points after truncation then gives a compact
		orientable manifold $V$ with connected boundary and an involution
		that recovers the action on $X$ by adjoining an open collar. For $X=\mathbb R^3$ the boundary is a sphere
		($\chi(\partial V)=2\chi(V)=2$), so $V$ is a ball by Schoenflies.
		For $X=S^1\times\mathbb R^2$, the boundary is a torus and
		$\pi_1(V)=\mathbb Z$. Irreducibility and the loop theorem make $V$
		a solid torus.
		
		Luft and Sjerve classify involutions of the ball and solid torus
		with empty or isolated fixed set
		\cite[Lemma~3.1, Theorems~3.2--3.3 and Corollary~3.4]{LS}.
		The actions are piecewise linear up to conjugacy, as one sees by
		triangulating the free quotient off small linear balls, lifting the
		triangulation, and coning across the balls. The ball involution is
		central inversion. In the coordinates $(w,z)\in S^1\times D^2$ the
		two orientation-reversing solid-torus involutions are
		\begin{align*}
			(w,z)&\longmapsto(-w,\overline z) &&\text{in the free case},\\
			(w,z)&\longmapsto(\overline w,-z) &&\text{in the case of two fixed points}.
		\end{align*}
		Between two nested invariant balls about the same fixed point the
		free action on $S^2\times I$ has quotient $\RP^2\times I$
		\cite[Lemma~3.1]{LS}. Therefore we use sufficient small
		linear ball to truncate a fixed point. For 
		solid-torus involution of the fixed point free, the quotient of the interior is $V^-$,
		the interior of the disk bundle with reflection monodromy.
		
		For the involution $(w,z)\mapsto(\overline w,-z)$ with two fixed
		points, we write $S^3$ as the unit sphere in $\mathbb C^2$.
		Removing $\{u=0\}$, we identify it with
		$S^1\times\operatorname{int}D^2$ by $(u,v)\mapsto(u/|u|,v)$.
		The involution extends to $(u,v)\mapsto(\overline u,-v)$.
		Its fixed points are the poles of the height function
		$\operatorname{Re}u$. Each intermediate level is a sphere with
		antipodal action, and the circle removed is an equator of the middle
		level. Truncating the poles gets the indicated quotient.
	\end{proof}
	
	\begin{proof}[Proof of Corollaries~\ref{cor:nonorientable} and \ref{cor:cover}]
		A complete metric of positive scalar curvature on $M$ pulls back
		to one on $N$. Suppose now that such a metric is given on $N$.
		When $N$ is open, we cut $N$ along the $\tau$-invariant sphere
		system supplied by Lemma~\ref{lem:invariant-spheres}. In the case of
		closed manifold we use the lifted decomposition of
		\cite[Proposition~5.3 and proof of Theorem~5.1]{LiZhang}.
		If $\tau$ interchanges two components, their quotient gets an
		orientable piece whose boundary consists of spheres. Consider
		next a component preserved by $\tau$. Each invariant boundary
		sphere descends to a projective plane, while the other boundary
		spheres are interchanged in pairs, each pair giving a sphere
		in the quotient.
		
		We cap off the spherical boundary components and carry out the
		gluings along projective planes first.
		It follows from Lemma~\ref{lem:quotient-pieces} that each piece
		with projective-plane boundary is a product over an interval,
		possibly with a projective line deleted from one interior fiber.
		The intervals are joined end to end, with every finite endpoint
		used exactly once. Thus each connected component of the base
		is either a line or a circle. Since the mapping class group of
		$\RP^2$ is trivial \cite[\S8]{Korkmaz02}, we absorb the
		gluing maps into collars taken away from the punctured fibers.
		There are only finitely many constituent intervals in the
		circle case. In the line case we identify the base with
		$\mathbb R$ such that each compact subinterval meets only finitely
		many of them. Therefore We have deduced manifolds of the
		form $P(J,D)$, where $D$ is closed and discrete in $J$.
		Putting back the spherical attachments, we derive the graph
		presentation in Corollary~\ref{cor:nonorientable}.
		Local finiteness of the attaching balls is inherited from that
		in the original pieces. Either sign is allowed in the spherical
		gluings. Note also that the twisted $S^2$-bundle over $S^1$
		can be obtained by removing two balls from $S^3$ and joining
		their boundary spheres with an appropriate gluing.
		
		We turn to the construction of metrics.
		For the twisted $S^2$-bundle, we take the mapping torus of a
		reflection of the round sphere. The resulting metric is locally
		isometric to $S^2\times\mathbb R$.
		Picking the product of the metric \eqref{eq:radial-model} for
		$m=2$ with a circle, we get a metric invariant under both
		solid-torus involutions described in
		Lemma~\ref{lem:quotient-pieces}.
		Passing to the quotient by the free involution, we derive a complete
		metric of positive scalar curvature on $V^-$.
		For the other involution, we apply the equivariant local
		Gromov--Lawson construction at its two fixed points, see
		\cite{GL80} and \cite[proof of Theorem~2]{Hanke}.
		Since these points have isometric neighborhoods, we can arrange
		that the two round cylindrical ends have the same radius.
		After truncating the cylindrical ends and passing to the free
		quotient, we get a metric of positive scalar curvature on
		$(\RP^2\times I)\setminus(\ell\times\{0\})$.
		This metric is complete as a metric on a manifold with boundary,
		and is a product near its two isometric projective-plane
		boundary components.
		
		If $D=\varnothing$, we put the product metric on $P(J,D)$.
		Otherwise, at each level indexed by $D$ we insert a copy of
		$(\RP^2\times I)\setminus(\ell\times\{0\})$ with the metric
		just constructed. We join successive pieces by round product
		cylinders and use half-cylinders on the unbounded complementary
		intervals having a finite endpoint.
		We choose the length of each connecting cylinder to be at
		least one.
		
		We fix a point $p$ and consider the closed
		metric ball of radius $r$ about $p$ 
		for checking completeness.  By our choice of cylinder
		lengths, this ball meets only finitely many pieces and cylinders.
		For any point $x$ in the ball, we pick a path from $p$ to $x$
		of length less than $r+1$. If the path enters the piece
		containing $x$ from another piece, we retain only the portion
		after its last entry. The intrinsic distance from $x$ to the
		gluing boundary of that piece is then less than $r+1$.
		If the path lies entirely in the piece containing $p$, the
		same bound holds for the intrinsic distance from $x$ to $p$.
		Now the gluing boundaries are compact, and each piece is
		complete for its intrinsic distance. By Hopf--Rinow
		Theorem, the closed neighborhoods are compact. The original
		closed ball is compact as well,
		since only finitely many pieces are involved.
		
		Finally, it follows from Proposition~\ref{prop:models} that
		we can restore all the spherical attachments while retaining
		a complete metric of positive scalar curvature.
	\end{proof}
	
	\begin{corollary}\label{cor:irreducible-open}
		An irreducible open 3-manifold admits a complete metric of
		positive scalar curvature if and only if it is diffeomorphic to
		$\mathbb R^3$, $S^1\times\mathbb R^2$, $V^-$, or a noncompact
		member of the family $P(J,D)$ in \eqref{eq:projective}.
	\end{corollary}
	
	\begin{proof}
		Corollary~\ref{cor:capped-irreducible} implies the orientable case.
		The manifold $V^-$ is irreducible since its universal cover is
		$\mathbb R^3$ \cite[Proposition~1.6]{Hat3M}. The manifold
		$\RP^2\times S^1$ is irreducible \cite[p.~63]{Hat3M}. Removing a
		fiber, we get $\RP^2\times\mathbb R$. A sphere disjoint from that
		fiber bounds a ball disjoint from it, since the fiber contains a loop which is reverse
		orientation. As in
		\cite[proof of Lemma~2.1]{Negami}, the similar argument applies to 
		deleted projective line in \eqref{eq:projective}. Thus models we listed are irreducible and admit positive scalar curvature metrics.
		
		Conversely, we let $M$ be irreducible and nonorientable, with a
		complete metric of positive scalar curvature. In
		Corollary~\ref{cor:nonorientable} the graph is a
		tree, since any cycle gets a nonseparating sphere. Some vertex is
		nonorientable, since orientations on orientable vertices would be
		matched along a tree. We take an orientation-reversing loop in this
		punctured vertex manifold. It lies on the vertex side of each
		incident attaching sphere. Hence the other
		side is a ball. Restoring these locally finite balls, we deduce that
		$M$ is the vertex manifold itself, which must be open.
	\end{proof}
	
	\subsection{Nonnegative scalar curvature}
	
	\begin{proof}[Proof of Corollary~\ref{cor:nonnegative}]
		Let $g$ be a complete metric with $R_g\geq0$. Kazdan's deformation
		theorem implies that, if $\operatorname{Ric}_g$ is nonzero somewhere,
		then $M$ admits a complete metric of strictly positive scalar curvature.
		In fact the new metric may be taken uniformly equivalent to $g$, see
		\cite{Kaz82} or \cite[Proposition~5.2]{YouZ26}. Thus it suffices to
		identify the diffeomorphism types occurring when
		$\operatorname{Ric}_g\equiv0$. In dimension 3, Ricci tensor
		determines the full curvature tensor, so $g$ is flat.
		
		If $M$ is closed, the extra possibilities are precisely the closed
		flat 3-manifolds. There are six orientable and four nonorientable
		diffeomorphism types. By Bieberbach's theorem each has a finite cover
		by a flat 3-torus \cite[\S\S3.2--3.5]{Wolf11}. Since $T^3$ admits
		no metric of positive scalar curvature, see for example \cite{SY79}, none of these
		manifolds does.
		
		If $M$ is open. It follows from the soul theorem
		\cite[Theorems~1.3--1.4]{CG72} that $M$ is diffeomorphic to the normal
		bundle of a compact connected totally geodesic submanifold $S$ without
		boundary. A point soul gets $\mathbb R^3$ and A circle soul gets a
		real plane bundle over $S^1$, either $S^1\times\mathbb R^2$ or $V^-$.
		All 3-manifolds already occur in Theorem~\ref{thm:main} and
		Corollary~\ref{cor:nonorientable}. If
		$\dim S=2$, induced metric on $S$ is flat,
		so $S$ is a torus or a Klein bottle, and its normal bundle is a real
		line bundle.
		
		Conversely, real line bundle $L$ over either flat surface $S$
		admits a complete flat metric. We give $L$ a fiber metric and write
		$\rho:\pi_1(S)\to\{\pm1\}$ for the sign character of its transition
		functions. Then the total space of $L$ is the quotient of
		$\widetilde S\times\mathbb R$ by the free isometric action
		\begin{align*}
			\gamma(x,t)=(\gamma x,\rho(\gamma)t).
		\end{align*}
		Passing to a finite torus cover of $S$ on which $\rho$ is trivial, we derive
		that $L$ is finitely covered by $T^2\times\mathbb R$. The latter
		has fundamental group $\mathbb Z^2$, which \cite[\S3.10.2\,(B)]{Gro23}
		excludes on a complete orientable open 3-manifold of positive
		scalar curvature. Thus none of these
		line bundles admits such a metric. Its total space is orientable
		precisely when $w_1(L)=w_1(TS)$, by restricting its tangent bundle to
		the zero section. In the orientable case this leaves $T^2\times\mathbb R$
		and the orientation line bundle of the Klein bottle.
	\end{proof}
	
	\subsection*{Acknowledgment}
	We greatly appreciate Professor Otis Chodosh for bringing Conjecture \ref{conj:solid-tori} to our attention, noting its importance for the classification of PSC 3-manifolds, and suggesting that the idea developed in our work \cite{YouZ26} may resolve it. We also thank him for many helpful comments and discussions. We are likewise grateful to Professor Shing-Tung Yau for his valuable discussions and encouragement, and for inviting us to Tsinghua University to present the relevant problems.
	
	\subsection*{Declaration of competing interest}
	The author declares that they have no known competing financial interests in this paper.

	\subsection*{Data availability}
	No data were used for the research described in the article.
	
	\subsection*{On the use of AI}
	ChatGPT 6 was used to discuss potential ideas. In particular, ChatGPT 6 brought  our attention to an intriguing Dirac method and orbifold peripheral subgroups. We also employed ChatGPT 6 to find relevant references, refine grammar, correct spelling, and suggest wording for section and lemma headings.

\end{document}